\documentclass[final,notitlepage,12pt,reqno]{amsart}

\usepackage[table]{xcolor}
\usepackage{etoolbox,mathtools}
\makeatletter
\patchcmd{\@makefnmark}{\fontsize}{\check@mathfonts\fontsize}{}{}
\makeatother

\UseRawInputEncoding
\usepackage{graphicx,extarrows}
\usepackage{calc}
\usepackage{url}
\newlength{\depthofsumsign}
\newcommand{\nsum}[1][1.0]{
   \mathop{%
        \raisebox
            {-#1\depthofsumsign+1\depthofsumsign}
            {\scalebox
                {#1}
                {$\displaystyle\sum$}%
            }
    }
}

\makeatletter
\let\I\@undefined
\makeatother

\usepackage{geometry}
\usepackage{indentfirst}
\usepackage[normalem]{ulem}
\usepackage{float}
\usepackage{amsthm}

\usepackage{enumitem}[2011/09/28]
\setenumerate{align=left, leftmargin=0pt,labelsep=.5em, labelindent=0\parindent,listparindent=\parindent,itemindent=*}
\usepackage{array}
\usepackage[all]{xy}

\usepackage{exscale,relsize}
\usepackage{multirow}

\usepackage{caption}[2012/02/19]

\usepackage{longtable,lscape}

\usepackage{colonequals}

\usepackage{amssymb,bm,amsmath}
\usepackage{amsfonts}

\usepackage[T1]{fontenc}
\usepackage[utf8x]{inputenc}
\usepackage[russian,french,german,english]{babel}
\usepackage{appendix}

\DeclareMathOperator{\Span}{span}

\DeclareMathOperator{\disc}{disc}

\DeclareMathOperator{\Li}{Li}

\DeclareMathOperator{\D}{d}
\DeclareMathOperator{\I}{Im}
\DeclareMathOperator{\RE}{Re}

\def\eor{\hfill$ \square$}

\newcolumntype{L}{>{$}l<{$}}
\newcolumntype{C}{>{$}c<{$}}
\newcolumntype{R}{>{$}r<{$}}

\theoremstyle{plain}
\newtheorem{theorem}{Theorem}[section]
\newtheorem{proposition}[theorem]{Proposition}
\newtheorem{lemma}[theorem]{Lemma}
\newtheorem{corollary}[theorem]{Corollary}

\newenvironment{remark}[1][Remark]{\begin{trivlist}
\item[\hskip \labelsep {\bfseries #1}]}{\end{trivlist}}

\theoremstyle{definition}

\numberwithin{equation}{section}

\usepackage{Baskervaldx}
\usepackage[baskervaldx]{newtxmath}
\usepackage[cal=cm,scr=rsfs,frak=euler]{mathalfa}

\usepackage[scr=rsfs]{mathalfa}
\DeclareMathAlphabet{\mathsf}{OT1}{\sfdefault}{m}{n}
\SetMathAlphabet{\mathsf}{bold}{OT1}{\sfdefault}{m}{n}
\DeclareSymbolFontAlphabet{\mathbb}{AMSb}
\DeclareRobustCommand{\cyrins}[1]{%
  \begingroup\fontfamily{erewhon-TLF}%
  \foreignlanguage{russian}{#1}%
  \endgroup
}

\usepackage{color}

\providecommand{\No}{No.}

\def\pmod #1{\ ({\rm{mod}}\ #1)}
\def\Z{\mathbb Z}

\def\Q{\mathbb Q}

\def\C{\mathbb C}

\def\r{\right}
\def\bg{\bigg}
\def\({\bg(}
\def\){\bg)}

\def\mo{{\rm{mod}\ }}
\def\pmod#1{\ (\mo\ #1)}

\DeclareMathOperator{\CH}{CH}
\DeclareMathOperator{\AJ}{AJ}
\newcommand{\Pcal}{\mathfrak P}

\begin{document}

\pagenumbering{roman}
\selectlanguage{english}
\title{Frobenius deformations of Ramanujan's $\frac1\pi $-series}\author{Henri Cohen}\address[H. Cohen]{Universit\'e de Bordeaux, LFANT, IMB, U.M.R. 5251 du C.N.R.S,
351 Cours de la Lib\'eration, 33405 Talence Cedex, France}\email{cohen@math.u-bordeaux1.fr}
\author{Zhi-Wei Sun}\address[Z.-W.\ Sun]{School of Mathematics, Nanjing
University, Nanjing 210093, People's Republic of China}
\email{{\tt zwsun@nju.edu.cn}
\newline\indent
{\it Homepage}: {\tt http://maths.nju.edu.cn/\lower0.5ex\hbox{\~{}}zwsun}}
 \author{Yajun Zhou}
\address[Y. Zhou]{Program in Applied and Computational Mathematics (PACM), Princeton University, Princeton, NJ 08544} \email{yajunz@math.princeton.edu}\curraddr{\textrm{} \textsc{Academy of Advanced Interdisciplinary Studies (AAIS), Peking University, Beijing 100871, P. R. China}}\email{yajun.zhou.1982@pku.edu.cn}
\date{\today}\thanks{\textit{Keywords}:  Legendre functions, modular forms, Epstein zeta functions, special $L$-values\\\indent\textit{MSC 2020}: 11B65, 11F67, 11M06; 05A19\\\indent * Z.-W. Sun was supported by the Natural Science Foundation of China (grant no.\ 12371004). Y. Zhou was supported in part  by the Applied Mathematics Program within the Department of Energy
(DOE) Office of Advanced Scientific Computing Research (ASCR) as part of the Collaboratory on
Mathematics for Mesoscopic Modeling of Materials (CM4)}

\dedicatory{To the memory of Jes\'us Guillera (1955--2026), a master of $\pi$}
\begin{abstract}
We evaluate the zeroth-, second-, and third-order  Frobenius deformations of
the 36 Ramanujan-type series for $\frac1\pi$ tabulated by Cohen and Guillera.
We handle the series at Hecke levels 2, 3, and 4 with the Guillera--Rogers method and
the Epstein zeta functions. For Hecke level 1, we construct a cubic WZ transfer and
identify the resulting period on the branched cover $Y^2=E_4$ with the
regulator of a toric $K3$ surface. An integral denominator theorem for the
CM specialization, together with  tame-kernel bounds and rational
interval calculations, settle all eleven cases at Hecke level 1, including the corrected
value $a_3=\frac1{1156}$ for the third-order deformation of the Chudnovsky--Chudnovsky series. We also study higher-order Frobenius
deformations via Guillera's WZ identities and cyclotomic multiple zeta
values, presenting some conjectures  and provable  formulae.
\end{abstract}

\maketitle
\pagenumbering{arabic}

\section{Introduction}

In a survey \cite{CohenGuillera2021} conducted by one of us (H. Cohen) and the late  Jes\'us Guillera, one may find tabulated values for the  coefficients $ a_0,a_2,a_3$ that appear in  $36$ expansions \big(properly termed as the Frobenius deformations of Ramanujan's $\frac1\pi $-series\big) in the following form:\begin{align}
\begin{split}&\sum_{k=0}^{\infty}\left[\frac{t(1-t)}{|t(1-t)|}\right]^{k}\frac{\big(\frac12\big)_{k+x}(-\nu)_{k+x}(1+\nu)_{k+x}}{(1)_{k+x}^3}[A(k+x)+B]|4t(1-t)|^{k+x}\\={}&a_{0}|D|\left[ \frac{\sqrt{-D}}{\pi} -a_{2}|D|L_{D}(1)x^{2}+a_{3}D^{2}L_{D}(2)x^{3}+O\big(x^{4}\big)\right],
\end{split}\label{eq:GuilleraTaylor}
\end{align}where $ \nu\in\left\{ -\frac{1}{6} ,-\frac{1}{4},-\frac{1}{3},-\frac12\right\}$,  $ A,B,D\in\mathbb Z$, the Pochhammer symbol  $ (a)_k\colonequals \frac{\Gamma(a+k)}{\Gamma(a)}$ is defined through Euler's gamma function,\footnote{Throughout this article, Euler's gamma function $ \Gamma(s),s\in\mathbb C\smallsetminus\mathbb Z_{\leq0}$ is defined as the unique analytic continuation of $ \Gamma(s)\colonequals \int_0^\infty e^{-t}t^{s-1}\D t$ for $ \RE s>0$.} and  the Dirichlet $ L$-values $ L_d(s)\colonequals \sum_{n=1}^\infty \left(\frac{d}{n}\right)\frac{1}{n^s}$ are derived from the Kronecker symbol $\big(\frac d{\cdot}\big)$.\footnote{In this work, we write $d$ for a non-vanishing integer, while reserving the capital $D$ for a negative integer satisfying $ D\equiv0$ or $1\pmod4$. We identify the Riemann zeta function $ \zeta(s)$ with $ L_1(s)$.} We paraphrase the corresponding entries of \cite[p.~7 and p.~12]{CohenGuillera2021}
into Table \ref{tab:Rama36}, where $ N=4\sin^2(\nu\pi)\in\{1,2,3,4\}$.
Note that the coefficients  $ a_0$ are related to Ramanujan's celebrated series for $ \frac1\pi$  (see \cite[(44)]{Ramanujan1914} or Entry 23 of Table \ref{tab:Rama36}): \begin{align}
\sum_{k=0}^\infty\frac{(4k)!}{(k!)^{4}}\frac{26390k+1103}{(396)^{4k}}=\frac{9801}{2\sqrt{2}\pi},
\end{align}as well as a formula due to Chudnovsky--Chudnovsky (see \cite[(1.5)]{ChudnovskyChudnovsky1988} or Entry 7 of Table \ref{tab:Rama36}):\begin{align}
\begin{split}&\sum_{k=0}^\infty\frac{(6k)!}{(3k)!(k!)^{3}} \frac{2\cdot3^2\cdot 7\cdot11\cdot19\cdot127\cdot163k+13\cdot 1045493}{(-2^{18} \cdot3^3 \cdot5^3 \cdot23^3 \cdot29^3)^{k}}=\frac{2^7 \sqrt{3\cdot5^3 \cdot23^3 \cdot29^3}}{\pi }.
\end{split}
\end{align} Guillera  \cite[\S3]{Guillera2013}  explicitly evaluated the  coefficients $ a_0$, $ a_2$, and $a_3$ for Entries $12$, $33$, $35$, and $36$ of Table \ref{tab:Rama36}, using a variation on the Wilf--Zeilberger (WZ) method \cite{WZ1990}.
\begin{table}[t]\caption{(Adapted from \cite[p.~7 and p.~12]{CohenGuillera2021}, with a correction to $ a_3$ for  Entry 7) Guillera's leading-order deformations of Ramanujan's $ \frac1\pi$-series\label{tab:Rama36}}

{\footnotesize\begin{tabular}{c|C|CC|C|C|CCc}\hline\hline
\text{\No} & N & A & B &4t(1-t) &D& a_0 & a_2 & $a_3$ \\\hline
1 & \vphantom{\frac\int1}1 & 63 & 8 & -\frac{2^{6}}{5^{3}} & -15 & \frac{1}{3}&\frac{3}{4}&{$\frac{1}{2}$} \\[3pt]
2 & 1 & 154 & 15 & -\frac{3^3}{2^9} & -8 & 2&\frac{7}{2}&$4$ \\[3pt]3 & 1{} & 342 & 25 & -\frac{1}{2^9} & -24 & \frac{2}{3}&\frac{15}{4}&{$2$ }\\[3pt]4 & 1 & 506 & 31 & -\frac{3^2}{2^9\cdot5^3} & -120 & \frac{2}{27}&\frac{23}{8}&{$\frac{1}{3}$} \\[3pt]5 & 1 & 5418 & 263 & -\frac{1}{2^{12}\cdot5^3} & -15 & \frac{128}{9}&\frac{39}{4}&{$12$} \\[3pt]6 & 1{} & 261702 & 10177 & -\frac{1}{2^{9}\cdot5^3\cdot11^3} & -1320 & \frac{2}{3}&\frac{63}{16}&{$\frac{1}{26}$ }\\[3pt]7 & 1 & 545140134 & 13591409 & -\frac{1}{2^{12}\cdot5^3\cdot23^3\cdot29^3} & -40020 & \frac{16}{3}&\frac{159}{128}&{$\frac{1}{1156}$} \\[3pt]8 & 1 & 28 & 3 & \frac{3^3}{5^3} & -20 & \frac{1}{8}&1&{$\frac{1}{2} $}\\[3pt]9 & 1 & 11 & 1 & \frac{2^{2}}{5^3} & -15 & \frac{1}{18}&2&{$\frac{3}{2} $}\\[3pt]10 & {1} & 63 & 5 & \frac{2^3}{11^3} & -132 & \frac{1}{96}&\frac{3}{2}&{$\frac{1}{8}$} \\[3pt]11 & 1 & 13
3 & 8 & \frac{2^6}{5^3\cdot17^3} & -255 & \frac{1}{162}&1&{$\frac{1}{12} $}\\[2pt]\hline
12 &\vphantom{\frac\int1} 2 & 20 & 3 & -\frac{1}{2^{2}} & -4 & 1&3&$4 $\\[3pt]13 & 2 & 65 & 8 & -\frac{2^{8}}{3^{4}\cdot7^2} & -7 & \frac{9}{7}&\frac{5}{2}&$\frac{5}{2}$ \\[3pt]14 & 2 & 28 & 3 & -\frac{1}{2^4\cdot3} & -3 & \frac{16}{9}&
\frac{21}{2}&
$20$ \\[3pt]15 & 2 & 260 & 23 & -\frac{1}{2^2\cdot3^4} & -4 & 9&
11&
$20 $\\[3pt]16 & 2 & 644 & 41 & -\frac{1}{2^6\cdot3^4\cdot5} & -20 & \frac{36}{25}&\frac{23}{4}&$4$\\[3pt]17 & 2 & 21460 & 1123 & -\frac{1}{2^2\cdot3^4\cdot7^4} & -4 & 441&35&$100$ \\[3pt]18 & 2 & 7 & 1 & \frac{2^5}{3^4} & -4 & \frac{9}{16}&2&$\frac{5}{2}$ \\[3pt]19 & 2 & 8 & 1 & \frac{1}{3^2} & -3 & \frac{2}{3}&6&$10$ \\[3pt]20 & 2 & 10 & 1 & \frac{1}{3^4} & -8 & \frac{9}{64}&4&$4$ \\[3pt]21 & 2 & 40 & 3 & \frac{1}{7^4} & -3 & \frac{49}{27}&24&$60$ \\[3pt]22 & 2 & 280 & 19 & \frac{1}{3^4\cdot11^2} & -11 & \frac{18}{11}&10&$10$ \\[3pt]23 & 2& 26390 & 1103 & \frac{1}{3^8\cdot11^4} & -8 & \frac{9801}{64}&28&$60$ \\[2pt]\hline
24 & \vphantom{\frac\int1}3 & 5 & 1 & -\frac{3^2}{2^4} & -3 & \frac{4}{9}&\frac{5}{2}&$\frac{10}{3}$ \\[3pt]25 & 3 & 51 & 7 & -\frac{1}{2^4} & -3 & 4&\frac{13}{2}&$10$ \\[3pt]26 & 3 & 9 & 1 & -\frac{1}{2^4\cdot5} & -15 & \frac{4}{75}&\frac{7}{4}&$1$ \\[3pt]27 & 3 & 615 & 53 & -\frac{1}{2^{10}} & -3 & 32&\frac{37}{2}&$40$ \\[3pt]28 & 3 & 165 & 13 & -\frac{1}{2^{4}\cdot3^3\cdot7} & -7 & \frac{108}{49}&\frac{15}{2}&$10$ \\[3pt]29 & 3 & 14151 & 827 & -\frac{1}{2^{4}\cdot5^6} & -3 & 500&\frac{85}{2}&$130$ \\[3pt]30 & 3 & 6 & 1 & \frac12 & -3 & 1&2&$\frac{5}{2}$ \\[3pt]31 & 3 & 15 & 2 & \frac{2}{3^3} & -4 & \frac{27}{32}&4&$5$ \\[3pt]32 & 3 & 33 & 4 & \frac{2^{2}}{5^{3}} & -3 & \frac{5}{2}&8&$13$ \\[2pt]\hline
33 &\vphantom{\frac\int1} 4 & 4 & 1 & -1 & -4 & \frac{1}{4}&1&$1$ \\[3pt]34 & 4 & 6 & 1 & -\frac{1}{2^{3}} & -8 & \frac{1}{8}&\frac{3}{2}&$1$ \\[3pt]35 & 4 & 6 & 1 & \frac{1}{2^{2}} & -4 & \frac{1}{2}&2&$2$ \\[3pt]36 & 4 & 42 & 5 & \frac{1}{2^6} & -4 & 2&
6&
$8$ \\\hline\hline
\end{tabular}}\end{table}

In a recent post on MathOverflow \cite{MOpost2}, one of us (Z.-W.\ Sun) proposed empirical evaluations for many instances of \begin{align}
\sum_{k=0}^{\infty}\left.\!\frac{\partial^n}{\partial x^n} \left\{\frac{\big(\frac12\big)_{k+x}(-\nu)_{k+x}(1+\nu)_{k+x}}{(1)_{k+x}^3}[A(k+x)+B][4t(1-t)]^{k+x}\right\}\right|_{x=0}\label{eq:conjSun}
\end{align}with $ n\in\{2,3\}$, in terms of  the  generalized binomial coefficients $ \binom{n}{k}\colonequals \frac{\Gamma (n+1)}{\Gamma (k+1) \Gamma (n-k+1)}$:\begin{align}
\frac{\big(\frac12\big)_{k+x}(-\nu)_{k+x}(1+\nu)_{k+x}}{(1)_{k+x}^3}=\begin{cases}\frac{\binom{2 (k+x)}{k+x}^3}{2^{6( k+x)}} & \text{if }\nu=-\frac{1}{2}, \\[3pt]
\frac{\binom{2( k+x)}{ k+x}^2 \binom{3( k+x)}{k+x}}{2^{2 ( k+x)} 3^{3 ( k+x)}} & \text{if }\nu=-\frac{1}{3}, \\[3pt]
\frac{\binom{2 ( k+x)}{k+x}^2 \binom{4 ( k+x)}{2 ( k+x)}}{2^{8 ( k+x)}} & \text{if }\nu=-\frac{1}{4}, \\[3pt]
\frac{\binom{2  ( k+x)}{k+x} \binom{3 ( k+x)}{k+x} \binom{6  ( k+x)}{3 ( k+x)}}{2^{6 ( k+x)} 3^{3  ( k+x)}} & \text{if }\nu=-\frac{1}{6}. \\
\end{cases}
\end{align} When $ 4t(1-t)>0$, the posted evaluations are equivalent to some entries of Table \ref{tab:Rama36}; when $ 4t(1-t)<0$, an extra imaginary part [see Theorem \ref{thm:N234a0a2a3}(c) below] will accompany \eqref{eq:conjSun}.

We devote   \S\ref{sec:GR} of this work to verifying the last three columns of Table \ref{tab:Rama36}  (except the coefficients $a_3$ appearing in Entries 1--11, which will be treated in \S\S\ref{sec:GuilleraWZ}--\ref{sec:CMregulator}). In particular, we will follow the Guillera--Rogers method \cite{GuilleraRogers2014} closely, using hypergeometric and modular tools  summarized in  the next theorem.  \begin{theorem}\label{thm:N234a0a2a3}Define the Legendre function of degree $ \nu\in(-1,0)$ by the following integral on the unit interval: \begin{align}
P_\nu(1-2t)\colonequals-\frac{\sin(\nu\pi)}{\pi}\int_0^{1}\left[ \frac{X(1-tX)}{1-X} \right]^\nu\frac{\D X}{1-X}.\label{eq:P_nu_int_repn}
\end{align}Recall the Legendre--Ramanujan function $ R_\nu$ from \cite[(2.2.11)]{AGF_PartI}: \begin{align}\begin{split}
R_{\nu}( \xi):={}&\frac{1-\xi^{2}}{P_{\nu}(\xi)}\frac{\D P_{\nu}(\xi)}{\D \xi}+\frac{1-\xi^{2}}{P_{\nu}(-\xi)}\frac{\D P_{\nu}(-\xi)}{\D \xi}\\{}&-\frac{\sin(\nu\pi)}{\pi}\left\{\frac{1}{ [P_{\nu}(\xi)]^{2}\I \frac{iP_{\nu}(-\xi)}{P_{\nu}(\xi)}}-\frac{1}{[P_{\nu}(-\xi)]^{2}\I \frac{iP_{\nu}(\xi)}{P_{\nu}(-\xi)}}\right\},\label{eq:R_nu_defn}\end{split}
\end{align}which is well-defined for  $\xi\in(\mathbb C\smallsetminus\mathbb R)\cup(-1,1)$, $P_\nu(\xi)\neq0$, and  $P_\nu(-\xi)\neq0$.  For brevity, we write\begin{align}
f(\nu,k,t,A,B)\colonequals\frac{\big(\frac12\big)_{k}(-\nu)_{k}(1+\nu)_{k}}{(1)_{k}^3}(Ak+B)[4t(1-t)]^{k}.\label{eq:f5var_defn}
\end{align} \begin{enumerate}[leftmargin=*,  label=\emph{(\alph*)},ref=(\alph*),
widest=d, align=left] \item
If we have $ \nu\in(-1,0)$, $0<|4t(1-t)|<1$, $\RE t<\frac12$, $ P_\nu(1-2t)\neq0$, and $ P_\nu(2t-1)\neq0$,  then{\allowdisplaybreaks
\begin{align}
\sum_{k=0}^{\infty}f(\nu,k,t,2(1-2t),R_{\nu}(1-2t))
={}&-\frac{2\sin(\nu\pi)}{\pi\I \frac{iP_{\nu}(2t-1)}{P_{\nu}(1-2t)}},\label{eq:f_sum}\\\sum_{k=0}^{\infty}\left.\!\frac{\partial f(\nu,k+x,t,2(1-2t),R_{\nu}(1-2t))}{\partial x} \right|_{x=0}
={}&\frac{2i\RE \frac{iP_{\nu}(2t-1)}{P_{\nu}(1-2t)}}{\I \frac{iP_{\nu}(2t-1)}{P_{\nu}(1-2t)}},\label{eq:f'_sum}\\
\sum_{k=0}^{\infty}\left.\!\frac{\partial^2f(\nu,k+x,t,2(1-2t),R_{\nu}(1-2t))}{\partial x^2} \right|_{x=0}
={}&\frac{2\pi\left(  \left\vert \frac{iP_{\nu}(2t-1)}{P_{\nu}(1-2t)} \right\vert^{2}-1\right)}{\sin(\nu\pi)\I \frac{iP_{\nu}(2t-1)}{P_{\nu}(1-2t)}}.\label{eq:f''_sum}
\end{align}
}

\item
 With the   Dedekind eta function $ \eta(z)\colonequals e^{\pi iz/12}\prod_{n=1}^\infty(1-e^{2\pi inz}),z\in\mathfrak H\colonequals \{w\in\mathbb C|\I w>0\}$, we define modular invariants\begin{align}
\alpha_N(z)\colonequals{}&
\left\{1+\frac{1}{N^{6/(N-1)}}\left[ \frac{\eta(z)}{\eta(Nz)} \right]^{24/(N-1)}\right\}^{-1}=1-\alpha_N\left( -\frac{1}{N z} \right)
\end{align}for  $ N\in\{2,3,4\}$.  We normalize the Epstein zeta function as\begin{align}
E(z,2)\colonequals \frac{45}{\pi^{4}}\sum_{\substack{m,n\in\mathbb Z\\m^2+n^2\neq0}}\frac{(\I z)^2}{|mz+n|^{4}}=E(z+1,2)=E\left( -\frac{1}{z} ,2\right).
\end{align}
With  $ \nu\in\left\{ -\frac{1}{4},-\frac{1}{3},-\frac12\right\}$ corresponding to  $ N=4\sin^2(\nu\pi)\in\{2,3,4\}$, as well as the inequality constraints  $ |4\alpha_{N}(z)[1-\alpha_{N}(z)]|\leq1$ and $ |\RE \alpha_{N}(z)|\leq\frac{1}{2}$, we have\begin{align}
\begin{split}&\RE\sum_{k=0}^{\infty}\left.\!\frac{\partial^3 f(\nu,k+x,\alpha_{N}(z),2[1-2\alpha_{N}(z)],R_{\nu}(1-2\alpha_{N}(z)))}{\partial x^3} \right|_{x=0}\\
={}&\frac{16\pi^{2}}{N^2-1}[E(Nz,2)-E(z,2)].
\end{split}\label{eq:Ref'''_sum}
\end{align} \item If we have  $ \nu\in(-1,0)$, $ 4t(1-t)\in(-1,0)$,  $ t<0$, $ P_\nu(1-2t)\neq0$, and $ P_\nu(2t-1)\neq0$, then \begin{align}
&\I\sum_{k=0}^{\infty}\left.\!\frac{\partial^3 f(\nu,k+x,t,2(1-2t),R_{\nu}(1-2t))}{\partial x^3} \right|_{x=0}= \frac{6\pi^{2}\left(  \left\vert \frac{iP_{\nu}(2t-1)}{P_{\nu}(1-2t)} \right\vert^{2}-1\right)}{\sin(\nu\pi)\I \frac{iP_{\nu}(2t-1)}{P_{\nu}(1-2t)}}-\frac{4\pi^{2}\sin(\nu\pi)}{\I \frac{iP_{\nu}(2t-1)}{P_{\nu}(1-2t)}}.\label{eq:Imf'''_sum}
\end{align}\end{enumerate}
\end{theorem}\begin{remark}With the Klein $j$-invariant\begin{align}
j(z)\colonequals{}&\frac{2^{8}\{1-\alpha_{4}(z/2)+[\alpha_{4}(z/2)]^{2}\}^{3}}{[\alpha_{4}(z/2)]^{2}[1-\alpha_{4}(z/2)]^2}=j\left(- \frac{1}{z} \right)\label{eq:Klein_j}
\end{align} and the Eisenstein series  \begin{align}
\begin{cases}E_2(z)\colonequals\displaystyle \smash[t]{1-{\frac{3}{\pi\I z}-24\sum_{n=1}^\infty\frac{ne^{2\pi inz}}{1-e^{2\pi inz}} }},\\
E_4(z)\colonequals \displaystyle 1+240\nsum\limits_{n=1}^\infty\dfrac{n^3e^{2\pi inz}}{1-e^{2\pi inz}},\\
E_6(z)\colonequals \displaystyle \smash[b]{1-{504\nsum\limits_{n=1}^\infty\dfrac{n^5e^{2\pi inz}}{1-e^{2\pi inz}}}},\\
\end{cases}\label{eq:E2E4E6}\\[-12pt]\notag
\end{align}one may write  \cite[(2.2.20)]{AGF_PartI}\begin{align}
R_{-1/6}\left( \sqrt{1-\frac{1728}{j(z)}}
\right)\sqrt{1-\frac{1728}{j(z)}}={}&-\frac{E_{6}(z)}{3[E_{4}(z)]^{2}}\left[ E_2(z)-\frac{ E_6(z)}{E_4(z)} \right]
\end{align}and  \cite[(2.2.21)]{AGF_PartI}
\begin{align}
R_{\nu}(1-2\alpha_N(z))={}&-\frac{N-1}{6}\frac{N^{2}[E_{2}(Nz)]^2-N^{2}E_{4}(N z)-[E_{2}(z)]^2+E_{4}(z)}{[NE_{2}(Nz)-E_{2}(z)]^{2}}\label{eq:LegendreRamanujan_E}
\end{align}for $ \nu\in\left\{-\frac14,-\frac13,-\frac12\right\}$ corresponding to $ N=4\sin^2(\nu\pi)\in\{2,3,4\}$. These substitutions will make the statements in the theorem above closer to the notation system in the Cohen--Guillera survey  \cite[\S2]{CohenGuillera2021}.
\eor\end{remark} \begin{remark}We say that \begin{align}
z_{t,N}\colonequals\lim_{\varepsilon\to0^+}\frac{iP_\nu(2(t+i\varepsilon)-1)}{\sqrt{N}P_\nu(1-2(t+i\varepsilon))}\label{eq:z_N_lim'}
\end{align} defines a CM\ point for a certain $ \nu\in\left\{-\frac16,-\frac14,-\frac13,-\frac12\right\}$ corresponding to  $ N=4\sin^2(\nu\pi)\in\{1,2,3,4\}$, if $ \I z_{t,N}>0$ and $ [\mathbb Q(z_{t,N}):\mathbb Q]=2$. For a CM\ point  $ z_{t,N}$ [where $ N=4\sin^2(\nu\pi)\in\{2,3,4\}$], we may pick $ t=\alpha_N(z_{t,N})$ in Theorem \ref{thm:N234a0a2a3}(a), so that the coefficients $ 2(1-2t)$ and $ R_{\nu}(1-2t)$ are  algebraic numbers  explicitly solvable in radical forms \cite[Proposition 2.2.2]{AGF_PartI}; for a CM point $ z_{t,1}$, we may pick  [cf.\ \eqref{eq:Klein_j} for the Klein $j$-invariant]\begin{align}
t=\frac{1}{2}-\frac{1}{2}\sqrt{1-\frac{1728}{j(z_{t,1})}}
\end{align}in Theorem \ref{thm:N234a0a2a3}(a),  so that the coefficients  $ 2(1-2t)$ and $ R_{-1/6}(1-2t)$ are  algebraic numbers  explicitly solvable in radical forms \cite[Proposition 2.2.2]{AGF_PartI}. All these claims about solvable algebraic numbers hinge on  Ramanujan's elliptic function theories to alternative bases \cite[Chapter 33]{RN5} along with  the characterizations of $ E_2(z)$, $E_4(z)$, and $E_6(z)$ at CM points $z$ \cite[\S6]{Zagier2008Mod123}.

Note that for any CM point $ z_{t,N}$ [where $ N=4\sin^2(\nu\pi)\in\{1,2,3,4\}$], the ratio \eqref{eq:f''_sum}$:$\eqref{eq:f_sum} is a rational multiple of $ \pi^2$. This rational number comes directly from the squared modulus of a CM point [cf.\  Tables \ref{tab:N=1a0a2}--\ref{tab:N=4a0a2}, where \eqref{eq:z_N_lim'} is used to simplify the right-hand side of \eqref{eq:f_sum} and \eqref{eq:f''_sum}, thereby producing the last two columns in each of these tables], without necessarily invoking any special Dirichlet $L$-values [as suggested by the occurrences of   $ L_D(1)$ in \eqref{eq:GuilleraTaylor}].  \eor\end{remark}\begin{remark}For  $ \nu\in\left\{-\frac14,-\frac13,-\frac12\right\}$ corresponding to  $ N=4\sin^2(\nu\pi)\in\{2,3,4\}$, we have \begin{align}
z=\frac{i P_{\nu}(2\alpha_N(z)-1)}{\sqrt{N}P_{\nu}(1-2\alpha_N(z))}
\end{align}when
\begin{align}
\I z>0,\quad |\RE z|<\frac{1}{2},\quad \left\vert z+\frac{1}{N} \right\vert>\frac{1}{N},\quad \left\vert z-\frac{1}{N} \right\vert>\frac{1}{N}.\label{eq:D234}
\end{align}Meanwhile, retroactively defining (cf.\ \cite[(1.1.8)]{AGF2})  \begin{align}
\alpha_1(z):=\frac{1}{2}-\frac{4[1-2\alpha_{4}(z/2)][2-\alpha_{4}(z/2)][1+\alpha_{4}(z/2)]}{\sqrt{j(z)}\alpha_{4}(z/2)[1-\alpha_{4}(z/2)]}=1-\alpha_{1}\left( -\frac{1}{ z} \right)\label{eq:alpha_1_defn}
\end{align}via the principal branch of the square root function,\footnote{Despite the appearance of $ \sqrt{j(z)}$ in \eqref{eq:alpha_1_defn}, the function $ \alpha_1(z)$ remains holomorphic for $ z$ satisfying the inequality constraints in \eqref{eq:D1}. The boundary of the open set specified by \eqref{eq:D1} coincides with the branch cut of  $ \sqrt{j(z)}$. }  we have\begin{align}
z=\frac{i P_{-1/6}\left( 2\alpha_1(z)-1 \right)}{P_{-1/6}\left( 1-2\alpha_1 (z)\right)}
\end{align} when\begin{align}
\I z>0,\quad |\RE z|<\frac{1}{2},\quad |z+1|>1,\quad |z-1|>1.\label{eq:D1}
\end{align}Thus, for $z$ in the ranges specified by \eqref{eq:D234} and \eqref{eq:D1}, Theorem \ref{thm:N234a0a2a3}(a) boils down to the following expansions \big(see\ the last two columns of Tables \ref{tab:N=1a0a2}--\ref{tab:N=4a0a2} for some special cases, with continuous extensions to $ \RE z=\frac12$\big):\begin{align}
\begin{split}&
\sum_{k=0}^{\infty}f(\nu,k+\varepsilon,\alpha_N(z),2[1-2\alpha_N(z)],R_{\nu}(1-2\alpha_N(z)))
\\={}&\frac{1}{\pi\I z}\left[ 1+2\pi i(\RE z)\varepsilon-2\pi^2\left( |z|^2-\frac{1}{N} \right)\varepsilon^{2} +O\big( \varepsilon^{3} \big) \right],\end{split}
\end{align} with $ \nu\in\left\{-\frac{1}{6},-\frac14,-\frac13,-\frac12\right\}$ corresponding to $N=4\sin^2(\nu\pi)\in\{1,2,3,4\}$.
\eor\end{remark}\begin{table}[ht]\caption{(Adapted from \cite[p.~7 and p.~12]{CohenGuillera2021}) Zeroth- and second-order Frobenius deformations of Ramanujan's $ \frac1\pi$-series at level 1\label{tab:N=1a0a2}}{\footnotesize\begin{align*}\begin{array}{c|c|c|cc|cc}\hline\hline \text{\No}&z&\frac{1728}{j(z)}&\frac1{\I z}\sqrt{\frac{j(z)-1728}{j(z)}}&\frac{R_{-1/6}\left(\sqrt{[j(z)-1728]/j(z)}\right)}{2\sqrt{[j(z)-1728]/j(z)}}&\frac{1}{\pi\I z}&-\frac{4\pi\left( |z|^2-1 \right)}{\I z}\\\hline \vphantom{\frac\int1}1&\frac{1+\sqrt{7}i}2&-\frac{2^{6}}{5^{3}}&\frac{6}{5}\sqrt{\frac{3}{5}}&\frac8{63}&\frac{2}{\sqrt{7} \pi }&-\frac{8 \pi }{\sqrt{7}}
\\[3pt]2&\frac{1+\sqrt{11}i}2&-\frac{3^3}{2^9}&\frac{7}{8 \sqrt{2}}&\frac{15}{154}&\frac{2}{\sqrt{11} \pi }&-\frac{16 \pi }{\sqrt{11}}
\\[3pt]3&\frac{1+\sqrt{19}i}2&-\frac{1}{2^9}&\frac{3}{8} \sqrt{\frac{3}{2}}&\frac{25}{342}&\frac{2}{\sqrt{19} \pi }&-\frac{32 \pi }{\sqrt{19}}
\\[3pt]4&\frac{1+3\sqrt{3}i}2&-\frac{3^2}{2^9\cdot5^3}&\frac{253}{120 \sqrt{30}}&\frac{31}{506}&\frac{2}{3 \sqrt{3} \pi }&-\frac{16 \pi }{\sqrt{3}}
\\[3pt]5&\frac{1+\sqrt{43}i}2&-\frac{1}{2^{12}\cdot5^3}&\frac{63}{160} \sqrt{\frac{3}{5}}&\frac{263}{5418}&\frac{2}{\sqrt{43} \pi }&-\frac{80 \pi }{\sqrt{43}}
\\[3pt]6&\frac{1+\sqrt{67}i}2&-\frac{1}{2^{9}\cdot5^3\cdot11^3}&\frac{651}{440} \sqrt{\frac{3}{110}}&\frac{10177}{261702}&\frac{2}{\sqrt{67} \pi }&-\frac{128 \pi }{\sqrt{67}}
\\[3pt]7&\frac{1+\sqrt{163}i}2&-\frac{1}{2^{12}\cdot5^3\cdot23^3\cdot29^3}&\frac{557403}{106720} \sqrt{\frac{3}{3335}}&\frac{13591409}{545140134}&\frac{2}{\sqrt{163} \pi}&-\frac{320 \pi }{\sqrt{163}}
\\[3pt]8&\sqrt{2}i&\frac{3^3}{5^3}&\frac{7}{5 \sqrt{5}}&\frac{3}{28}&\frac{1}{\sqrt{2} \pi }&-2 \sqrt{2} \pi
\\[3pt]9&\sqrt{3}i&\frac{2^{2}}{5^3}&\frac{11}{5 \sqrt{15}}&\frac{1}{11}&\frac{1}{\sqrt{3} \pi }&-\frac{8 \pi }{\sqrt{3}}
\\[3pt]10&2i&\frac{2^3}{11^3}&\frac{21}{22} \sqrt{\frac{3}{11}}&\frac{5}{63}&\frac{1}{2\pi}&-6 \pi
\\[3pt]11&\sqrt{7}i&\frac{2^6}{5^3\cdot17^3}&\frac{171}{85} \sqrt{\frac{3}{85}}&\frac{8}{133}&\frac{1}{\sqrt{7} \pi }&-\frac{24 \pi }{\sqrt{7}}\\\hline\hline\end{array}\end{align*}}\end{table}\begin{table}[ht]\caption{(Adapted from \cite[p.~7 and p.~12]{CohenGuillera2021}) Zeroth- and second-order Frobenius deformations of Ramanujan's $ \frac1\pi$-series at level 2\label{tab:N=2a0a2}}{\footnotesize\begin{align*}\begin{array}{c|c|c|cc|cc}\hline\hline \text{\No}&z&4\alpha_2(z)[1-\alpha_2(z)]&\frac{1-2\alpha_2(z)}{\I z}&\frac{R_{-1/4}(1-2\alpha_2(z))}{2[1-2\alpha_2(z)]}&\frac{1}{\pi\I z}&-\frac{4\pi\left( |z|^2-\frac{1}{2} \right)}{\I z}\\\hline \vphantom{\frac\int1}12&\frac{1+\sqrt{5}i}2&-\frac{1}{2^{2}}&1&\frac3{20}&\frac{2}{\sqrt{5}\pi}&-\frac{8 \pi }{\sqrt{5}}\\[3pt]13&\frac{1+\sqrt{7}i}{2}&-\frac{2^{8}}{3^{4}\cdot7^2}&\frac{130}{63 \sqrt{7}}&\frac{8}{65}&\frac{2}{\sqrt{7} \pi }&-\frac{12 \pi }{\sqrt{7}}
\\[3pt]14&\frac{1+3i}{2}&-\frac{1}{2^4\cdot3}&\frac{7}{6 \sqrt{3}}&\frac{3}{28}&\frac{2}{3 \pi }&-\frac{16 \pi}{3}
\\[3pt]15&\frac{1+\sqrt{13}i}{2}&-\frac{1}{2^2\cdot3^4}&\frac{5}{9}&\frac{23}{260}&\frac{2}{\sqrt{13} \pi }&-\frac{24 \pi }{\sqrt{13}}
\\[3pt]16&\frac{1+3i}{2}&-\frac{1}{2^6\cdot3^4\cdot5}&\frac{161}{180 \sqrt{5}}&\frac{41}{644}&\frac{2}{5 \pi }&-\frac{48 \pi }{5}
\\[3pt]17&\frac{1+\sqrt{37}i}{2}&-\frac{1}{2^2\cdot3^4\cdot7^4}&\frac{145}{441}&\frac{1123}{21460}&\frac{2}{\sqrt{37} \pi }&-\frac{72 \pi }{\sqrt{37}}
\\[3pt]18&i&\frac{2^5}{3^4}&\frac79&\frac17&\frac1\pi&-2\pi
\\[3pt]19&\frac{\sqrt{6}i}{2}&\frac{1}{3^2}&\frac{4}{3 \sqrt{3}}&\frac18&\frac1\pi\sqrt{\frac{2}{3}}&-4\sqrt{\frac{2}{3}}\pi
\\[3pt]20&\frac{\sqrt{10}i}{2}&\frac{1}{3^4}&\frac{4 \sqrt{2}}{9}&\frac1{10}&\frac1\pi\sqrt{\frac{2}{5}}&-8\sqrt{\frac{2}{5}}\pi
\\[3pt]21&\frac{3\sqrt{2}i}{2}&\frac{1}{7^4}&\frac{40}{49 \sqrt{3}}&\frac{3}{40}&\frac{\sqrt{2}}{3 \pi }&-\frac{16 \sqrt{2} \pi }{3}
\\[3pt]22&\frac{\sqrt{22}i}{2}&\frac{1}{3^4\cdot11^2}&\frac{140}{99 \sqrt{11}}&\frac{19}{280}&\frac1\pi\sqrt{\frac{2}{11}}&-20 \sqrt{\frac{2}{11}} \pi
\\[3pt]23&\frac{\sqrt{58}i}{2}&\frac{1}{3^8\cdot11^4}&\frac{1820 \sqrt{2}}{9801}&\frac{1103}{26390}&\frac{1}{\pi }\sqrt{\frac{2}{29}}&-56 \sqrt{\frac{2}{29}} \pi\\\hline\hline\end{array}\end{align*}}\end{table}\begin{table}[ht]\caption{(Adapted from \cite[p.~7 and p.~12]{CohenGuillera2021}) Zeroth- and second-order Frobenius deformations of Ramanujan's $ \frac1\pi$-series at level 3\label{tab:N=3a0a2}}{\footnotesize\begin{align*}\begin{array}{c|c|c|cc|cc}\hline\hline \text{\No}&z&4\alpha_3(z)[1-\alpha_3(z)]&\frac{1-2\alpha_3(z)}{\I z}&\frac{R_{-1/3}(1-2\alpha_3(z))}{2[1-2\alpha_3(z)]}&\frac{1}{\pi\I z}&-\frac{4\pi\left(|z|^2-\frac13 \right)}{\I z}\\\hline \vphantom{\frac\int1}24&\frac{1+\sqrt{3}i}2&-\frac{3^2}{2^4}&\frac{5}{2\sqrt{3}}&\frac15&\frac{2}{\sqrt{3} \pi }&-\frac{16 \pi }{3 \sqrt{3}}\\[3pt]25&\frac{3+\sqrt{51}i}{6}&-\frac{1}{2^4}&\frac{\sqrt{3}}{2}&\frac{7}{51}&\frac{2}{\pi } \sqrt{\frac{3}{17}}&-\frac{32 \pi }{\sqrt{51}}
\\[3pt]26&\frac{3+5\sqrt{3}i}{6}&-\frac{1}{2^4\cdot5}&\frac{9 }{10}\sqrt{\frac{3}{5}}&\frac{1}{9}&\frac{2 \sqrt{3}}{5 \pi }&-\frac{16 \sqrt{3} \pi}{5}
\\[3pt]27&\frac{3+\sqrt{123}i}{6}&-\frac{1}{2^{10}}&\frac{5 \sqrt{3}}{16}&\frac{53}{615}&\frac{2}{\pi } \sqrt{\frac{3}{41}}&-\frac{80 \pi }{\sqrt{123}}
\\[3pt]28&\frac{3+7\sqrt{3}i}{6}&-\frac{1}{2^{4}\cdot3^3\cdot7}&\frac{55}{42 \sqrt{7}}&\frac{13}{165}&\frac{2 \sqrt{3}}{7 \pi }&-\frac{32 \sqrt{3} \pi}{7}
\\[3pt]29&\frac{3+\sqrt{267}i}{6}&-\frac{1}{2^{4}\cdot5^6}&\frac{53 \sqrt{3}}{250}&\frac{827}{14151}&\frac{2}{\pi } \sqrt{\frac{3}{89}}&-\frac{176 \pi }{\sqrt{267}}
\\[3pt]30&\frac{\sqrt{6}i}{3}&\frac12&\frac{\sqrt{3}}{2}&\frac16&\frac{1}{\pi }\sqrt{\frac{3}{2}}&-2 \sqrt{\frac{2}{3}} \pi
\\[3pt]31&\frac{2\sqrt{3}i}{3}&\frac{2}{3^3}&\frac{5}{6}&\frac{2}{15}&\frac{\sqrt{3}}{2 \pi }&-2 \sqrt{3} \pi
\\[3pt]32&\frac{\sqrt{15}i}{3}&\frac{2^{2}}{5^{3}}&\frac{11 \sqrt{3}}{25}&\frac{4}{33}&\frac{1}{\pi }\sqrt{\frac{3}{5}}&-\frac{16 \pi }{\sqrt{15}}
\\\hline\hline
\end{array}\end{align*}}\end{table}\begin{table}[ht]\caption{(Adapted from \cite[p.~7 and p.~12]{CohenGuillera2021}, as well as \cite[Table 1]{SunZhou2026H2H3}) Zeroth- and second-order Frobenius deformations of Ramanujan's $ \frac1\pi$-series at level 4\label{tab:N=4a0a2}}{\footnotesize\begin{align*}\begin{array}{c|c|c|cc|cc}\hline\hline \text{\No}&z&4\alpha_4(z)[1-\alpha_4(z)]&\frac{1-2\alpha_4(z)}{\I z}&\frac{R_{-1/2}(1-2\alpha_4(z))}{2[1-2\alpha_4(z)]}&\frac{1}{\pi\I z}&-\frac{4\pi\left( |z|^2-\frac{1}{4} \right)}{\I z}\\\hline \vphantom{\frac\int1}33&\frac{1+\sqrt{2}i}{2}&-1&2&\frac14&\frac{\sqrt{2}}{\pi}&-2\sqrt{2}\pi\\[3pt]34&\frac{1+2i}{2}&-\frac{1}{2^{3}}&\frac{3}{2\sqrt{2}}&\frac16&\frac1\pi&-4\pi\\[3pt]35&\frac{\sqrt{3}i}{2}&\frac{1}{2^{2}}&1&\frac{1}{6}&\frac{2}{\sqrt{3} \pi }&-\frac{4 \pi }{\sqrt{3}}\\[3pt]36&\frac{\sqrt{7}i}{2}&\frac{1}{2^6}&\frac{3}{4}&\frac{5}{42}&\frac{2}{\sqrt{7} \pi }&-\frac{12 \pi }{\sqrt{7}}\\\hline\hline\end{array}\end{align*}}\end{table}\begin{remark}For a CM point $z$, we write $ \disc(z)$ for the discriminant of its minimal polynomial. When  $ j(z_1),\dots,j(z_h)$ are distinct algebraic numbers sharing the same minimal polynomial of degree $h$,  and $\disc(z_{1})=\dots=\disc(z_h)\notin\{-3,-4\}$ is a fundamental discriminant that  factorizes into the product of two fundamental discriminants  $ d_1$ and $d_2$, then Kronecker's theorem \cite[Theorem 4]{Siegel1980} brings us  (cf.\ \cite[(2.3)]{ZuckerRobertson1984})\begin{align}
\sum_{n=1}^h\chi _{d_{1},d_2}(z_n)E(z_{n},2)={}&-\frac{45d_{1}d_2}{2\pi^{4}} L_{d_1}(2)L_{d_2}(2),
\end{align} where the character $\chi _{d_{1},d_2}(z_n)$ can be  expressed in terms of the Kronecker symbol. Applications of this theorem and its generalizations (to non-fundamental discriminants) give rise to many explicit formulae of $ E(z,2)$ for CM points $z$ \cite{GlasserZucker1980,ZuckerRobertson1984}. In \S\ref{subseec:E(z,2)}, we will exploit tabulated values of $ E(z,2)$ as well as various applications of Kronecker's theorem, to verify the $ a_3$ coefficients for Entries 12--36 in Table \ref{tab:Rama36}.
\eor\end{remark}

In \S\ref{sec:GuilleraWZ}, we revisit  and expand Guillera's contributions to the WZ method, in three subtasks: (1)~relating the $a_3$ coefficients for Entry 2 and Entry 34 by a WZ pair due to Guillera \cite{GuilleraWZslides}; (2)~evaluating the  $ a_n$ coefficients (with $ n\in\mathbb Z_{>3}$) for Entries 12, 33, 35, and  36, based on four WZ identies of Guillera \cite{Guillera2013}; (3)  generating a  WZ system with cubic transfer of Guillera-type, in preparation for a unified treatment of the  $a_3$ coefficients for Entries 1--11 in \S\ref{sec:CMregulator}.

 A regulator argument in \S\ref{sec:CMregulator}, which goes beyond Guillera's work,  completes the verification of Table \ref{tab:Rama36}.
The two larger imaginary quadratic discriminants are handled by  finite computations.

In \S\ref{sec:anCMZV}, we return to Guillera's legacy for higher-order Frobenius deformations, in terms of cyclotomic multiple zeta values (CMZVs). We present both provable and conjectural CMZV evaluations that extend certain entries of Table \ref{tab:Rama36} beyond third-order deformations.
\section{Frobenius deformations according to  Guillera--Rogers\label{sec:GR}}With the Pochhammer symbol  $ (a)_k\colonequals \frac{\Gamma(a+k)}{\Gamma(a)}$, one may define the generalized hypergeometric series  as\footnote{By convention, when a convergent $ _pF_q$ series is analytically continued to a generalized hypergeometric function, it is written in the same way as the left-hand side of \eqref{eq:defn_pFq}.}
\begin{align}{_pF_q}\left(\begin{array}{@{}c@{}}
a_{1},\dots,a_p \\[4pt]
b_{1},\dots,b_q \\
\end{array}\middle| t\right):=\sum_{k=0}^\infty\frac{\prod_{\ell=1}^p(a_{\ell})_k}{\prod_{m=1}^q(b_m)_k }\frac{t^k}{k!}.\label{eq:defn_pFq}
\end{align}For $ |t|<1$, the Legendre function $ P_\nu(1-2t)$ of degree $ \nu\in(-1,0)$  [see \eqref{eq:P_nu_int_repn} for an integral representation] is equal to a convergent $_2F_1 $ series:\begin{align}
P_\nu(1-2t)={_2}F_1\left(  \begin{array}{@{}c@{}}
-\nu,\nu+1 \\
1 \\
\end{array}\middle| t\right).
\end{align} In \cite{SunZhou2026H2H3,Zhou2025NotesBHS}, ``hypergeometric deformations'' refer to various kinds of partial derivatives with respect to the parameters  $ a_{1},\dots,a_p$ and $ b_{1},\dots,b_q$. Among these derivatives, the special ones with  simultaneous perturbations to all the parameters [together with the factor $ k!=\Gamma(k+1)$] in the same direction and magnitude, namely\begin{align}
\left.\!\frac{\partial^n}{\partial\varepsilon^n}\sum_{k=0}^\infty\frac{\prod_{\ell=1}^p(a_{\ell}+\varepsilon)_k}{\prod_{m=1}^q(b_m+\varepsilon)_k }\frac{t^k}{\Gamma(k+1+\varepsilon)}\right|_{\varepsilon=0}
\end{align}are known as the ``Frobenius deformations'', since they appear in the so-called Frobenius process \cite[(1.3.8)]{Slater}  of hypergeometric differential equations.

  In \S\ref{subsec:Thm1.1pf}, we prove Theorem \ref{thm:N234a0a2a3}, while paying homage to   the  Guillera--Rogers framework  \cite{GuilleraRogers2014}. The proof will draw on both the hypergeometric and modular aspects of the Frobenius deformations. In \S\ref{subseec:E(z,2)}, we verify Entries 12--36 in the last column of Table \ref{tab:Rama36}, case by case. This will involve detailed dissections  of the Epstein zeta function $ E(z,2)$ at special CM points $z$.\subsection{Frobenius deformations up to order 3\label{subsec:Thm1.1pf}}

We will evaluate low-order Frobenius deformations directly   (in \S\ref{subsubsec:dir}) by the modular Picard--Fuchs equation,  in comparison with another approach (in \S\ref{subsubsec:recip}) based on
the reciprocal hypergeometric series  of Guillera--Rogers
\cite[Lemma 1 and Theorem 1]{GuilleraRogers2014}.
\subsubsection{Direct approach\label{subsubsec:dir}}
Now we prove all the claims in Theorem \ref{thm:N234a0a2a3}, while introducing some handy notations that will apply to the rest of this article.\begin{proof}[Proof of Theorem \ref{thm:N234a0a2a3}(a)]
Set $a=-\nu$, $b=1+\nu$, $q=4t(1-t)$, $\xi=1-2t$, and write
$P=P_\nu(\xi)$, $Q=P_\nu(-\xi)$, $u=iQ/P$ and
$\Theta_q=q\D /\mathrm dq$. Put
\begin{align}
 \Phi(q,x)=\sum_{k=0}^{\infty}
 \frac{(1/2)_{k+x}(a)_{k+x}(b)_{k+x}}{(1)_{k+x}^3}q^{k+x}.
\end{align}
Writing $C(x)=(1/2)_x(a)_x(b)_x/(1)_x^3$ and
$L=\Theta_q^3-q(\Theta_q+1/2)(\Theta_q+a)(\Theta_q+b)$,
the term ratio gives $L\Phi=x^3 C(x)q^x$. In particular all
three coefficients $[x^j]\Phi$ for $0\le j\le2$ solve the
homogeneous equation. Direct substitution of $q=4t(1-t)$ into
this differential equation gives the symmetric square of the Legendre
equation; its solutions are $P^2,PQ,Q^2$, whose  linear independence descends from the
Legendre Wro\'nskian. Clausen's identity and the zero-balanced
hypergeometric expansion at $t=0$ give\footnote{Euler's polygamma functions  are defined as  $ \psi^{(n)}(s)\colonequals \frac{\D^{n+1}}{\D s^{n+1}}\log\Gamma(s)$ for $s\in\mathbb C\smallsetminus\mathbb Z_{\leq0}$ and $ n\in\mathbb Z_{\geq0}$.  }
\begin{align}
 P={}&1+O(t),\quad Q=\frac{\sin(\nu\pi)}{\pi}\ell
       +O(t(1+|\log t|)),\intertext{where}
 \ell={}&\log t+\psi^{(0)}(a)+\psi^{(0)}(b)-2\psi^{(0)}(1).
\end{align}
From the $k=0$ term of $\Phi$, the coefficients of orders $0,1,2$
respectively are asymptotic to $1,\ell,
(\ell^2+\pi^2/\sin^2(\nu\pi))/2$, with errors tending to zero.
Here we used $\psi^{(0)}(1/2)-\psi^{(0)}(1)=-2\log2$ and the reflection and
duplication identities for the trigamma function.
Comparison of the resulting polynomials in $\ell$ in the homogeneous
solution space, followed by analytic continuation, yields
\begin{align}
 [x^0]\Phi&=P^2,\qquad
 [x^1]\Phi=\frac{\pi}{\sin(\nu\pi)}PQ,\qquad
 [x^2]\Phi=\frac{\pi^2}{2\sin^2(\nu\pi)}(P^2+Q^2).
\end{align}
These identities apply on the branch specified in (a), since
$\xi=\sqrt{1-q}$ there.

By the definition of $R_\nu$ and the Legendre Wro\'nskian
\cite[(3.24)--(3.25)]{Zhou2025NotesBHS},
\begin{align}
\frac{\pi\I \frac{iP_{\nu}(-\xi)}{P_{\nu}(\xi)}}{2\sin(\nu\pi)}\left[\big(1-\xi^{2}\big)\frac{\D }{\D \xi}-R_\nu(\xi)\right]\begin{pmatrix}[P_\nu(\xi)]^2 \\
P_\nu(\xi)P_\nu(-\xi) \\
[P_\nu(-\xi)]^2 \\
\end{pmatrix}=\begin{pmatrix}1 \\
-i\RE \frac{iP_{\nu}(-\xi)}{P_{\nu}(\xi)} \\[5pt]
-\left\vert \frac{iP_{\nu}(-\xi)}{P_{\nu}(\xi)} \right\vert^{2} \\
\end{pmatrix}\label{eq:Rnu_canc}
\end{align}
The operator $2(1-2t)\Theta_q+R_\nu(1-2t)$ equals
$-(1-\xi^2)\mathrm d/\mathrm d\xi+R_\nu(\xi)$.
Applying it to the three coefficients above proves
\eqref{eq:f_sum}--\eqref{eq:f''_sum}.
\end{proof}

\begin{proof}[Proof of Theorem \ref{thm:N234a0a2a3}(b)]
Write $z\in\mathfrak H$, $y=\I z$, $t=\alpha_N(z)$,
$q=4t(1-t)$, $Y=P_\nu(1-2t)^2$, and $Q_z=e^{2\pi iz}$.
On the branch at the cusp we have
\begin{align}
 \frac{\mathrm dt}{\mathrm dz}&=2\pi i t(1-t)Y,\qquad
 (1-2t)Y^2=K_N(z),\\
 K_N(z)&=\frac{N^2 E_4(Nz)-E_4(z)}{N^2-1}.
 \label{eq:modularK}
\end{align}
These are the modular identities in
\cite[(4.46)--(4.47)]{Zhou2025NotesBHS}. In the domain
\eqref{eq:D234} the Legendre ratio is $u=\sqrt N z$.
The three homogeneous solutions are therefore $Y,zY,z^2Y$.
Since $\mathrm d\log q/\mathrm dz=2\pi i(1-2t)Y$,
comparison of the leading coefficients of the third-order operator
gives, for holomorphic $v$,
\begin{align}
 L(Yv)=\frac{1}{(2\pi i)^3(1-2t)Y^2}\frac{\mathrm d^3v}{\mathrm dz^3}.
\end{align}
For $r_j(z)=[x^j]\Phi(q,x)/Y$, the inhomogeneous equation gives
$r_3'''=(2\pi i)^3 K_N$. Write
$K_N=1+\sum_{n=1}^{\infty}k_n Q_z^n$. The integration constants are
fixed by the cusp expansion:
\begin{align}
 r_3=\frac{(2\pi iz)^3}{6}
 +\frac{\pi^2}{2\sin^2(\nu\pi)}(2\pi iz)
 -F_\nu^{(3)}+\sum_{n=1}^{\infty}\frac{k_n}{n^3}Q_z^n.
\end{align}
Indeed $q\sim c_NQ_z$, with $c_N=4N^{6/(N-1)}$, and the
logarithm of $C(x)$ has first coefficient $-\log c_N$,
second coefficient $\frac{\pi^2}{2\sin^2(\nu\pi)}$, and third
coefficient $-F_\nu^{(3)}=\frac{\psi^{(2)}(-\nu)+\psi^{(2)}(1+\nu)}{6}-\frac{4\zeta(3)}{3}$.\footnote{The numbers $ F_\nu^{(3)}$ are known as the Frobenius constants. The special case $ F_{-1/6}^{(3)}=62\zeta(3)$ appeared in the work of  Golyshev and Zagier \cite[Table 12 and p.~45]{GolyshevZagier2016}, which settled the gamma conjecture  in the $N=1$ case.} These follow from the multiplication
and reflection formulae for the gamma function [or from the
cusp expansions of the coefficients in part (a)].
The identity extends from the cusp by the modular uniformization;
the boundary $q<0$ is approached on the appropriate side.

Put $T_0=(2(1-2t)\Theta_q+R_\nu(1-2t))Y=1/(\pi y)$.
The first-order identity in (a), together with $r_1=2\pi iz$,
gives $2(1-2t)Y\Theta_q z/T_0=-iy$. Thus the left-hand side
of \eqref{eq:Ref'''_sum} divided by $6T_0$ is
\begin{align}
 \RE(r_3-iyr_3')={}&\frac{8\pi^3y^3}{3}-F_\nu^{(3)}
 +\RE\sum_{n=1}^{\infty}\frac{k_n(1+2\pi ny)}{n^3}Q_z^n .
 \label{eq:epsteinperiod}
\end{align}
Poisson summation in the second lattice index gives
\begin{align}
 E(z,2)={}&y^2+\frac{45\zeta(3)}{\pi^3 y}
 +\frac{90}{\pi^3 y}\RE\sum_{n=1}^{\infty}
 \frac{\sigma_3(n)}{n^3}(1+2\pi ny)Q_z^n,
 \label{eq:epsteinFourier}
\end{align}
where $\sigma_3(n)=\sum_{d\mid n}d^3$. For instance the Fourier
transform of $(v^2+b^2)^{-2}$ at the integer frequency $m$ is
$\pi(1+2\pi b|m|)e^{-2\pi b|m|}/(2b^3)$.
Using the expansion of $E_4$ and
$F_\nu^{(3)}=\frac{120\zeta(3)}{N(N+1)}$ for $N\in\{2,3,4\}$,
one may equate \eqref{eq:epsteinperiod} with
$8\pi^3y\,[E(Nz,2)-E(z,2)]/[3(N^2-1)]$.
This proves (b). Limits give the identity at the CM boundary
points in Tables \ref{tab:N=2a0a2}--\ref{tab:N=4a0a2},
including the Abel limit in Entry 33.
\end{proof}

\begin{proof}[Proof of Theorem \ref{thm:N234a0a2a3}(c)]
For $t<0$, the operator has real-valued coefficients: this follows
from the first component of \eqref{eq:Rnu_canc}, since $P$ is
real-valued there. The analytic deformation uses
$q^{k+x}=(-1)^k|q|^{k+x}e^{i\pi x}$ on the prescribed boundary.
Let $S(x)$ denote the real-logarithm deformation. Then
$\I(e^{i\pi x}S(x))'''|_{x=0}=3\pi S''(0)-\pi^3S(0)$,
while $\RE(e^{i\pi x}S(x))''|_{x=0}=S''(0)-\pi^2S(0)$.
Part (a) therefore gives (c) directly.
\end{proof}
\subsubsection{Reciprocal approach\label{subsubsec:recip}}
A key observation of Guillera--Rogers \cite[Lemma 1]{GuilleraRogers2014} can be formulated as a functional equation\begin{align}\begin{split}&
{_4F_3}\left(\left. \begin{array}{@{}c@{}}
1, 1-\varepsilon,1-\varepsilon,1-\varepsilon \\
\frac{3}{2}-\varepsilon,1-\nu-\varepsilon,2+\nu-\varepsilon \\
\end{array} \right| \frac{1}{q}\right){}\\={}&-\frac{(1-2\varepsilon ) (\nu +\varepsilon) (1+\nu -\varepsilon )q }{2\varepsilon ^3}{_4F_3}\left(\left. \begin{array}{@{}c@{}}
1, -\nu+\varepsilon,1+\nu+\varepsilon,\frac{1}{2}+\varepsilon \\
1+\varepsilon,1+\varepsilon,1+\varepsilon \\
\end{array} \right| q\right)\\&{}+\frac{ (-T)^{1-\varepsilon }  \pi \sqrt{\pi }\Gamma \big(\frac{3}{2}-\varepsilon \big) \Gamma (1-\nu-\varepsilon) \Gamma (2+\nu-\varepsilon)}{2 [\Gamma (1-\varepsilon )]^3\sin (\varepsilon \pi  )}\left\{ \left[\frac{1}{\sin(\nu\pi)}-\frac{2\sin (\nu \pi  )}{\tan^2(\varepsilon\pi)}\right. \right.\\{}&\left.{}+\frac{2i\sin (\nu \pi  )}{\tan(\varepsilon\pi)}\frac{\I q}{|\I q|}\right]\big[P_{\nu}\big(\sqrt{1-q}\big)\big]^{2}-\frac{\big[P_{\nu}\big(\!-\!\sqrt{1-q}\big)\big]^{2}}{\sin (\nu \pi  )}
\\{}&\left.{}-2\left[\frac{ 1}{\tan(\varepsilon\pi)} -\frac{i\I q}{|\I q|}\right]P_{\nu}\big(\sqrt{1-q}\big)P_{\nu}\big(\!-\!\sqrt{1-q}\big)\right\}\end{split}\label{eq:GRrecip}\end{align}for $\nu\in(-1,0)$,  $ \varepsilon\in(0,1)$, $|q|=1 $ and $\I q\neq0$. As pointed out in the derivation of \cite[(4.24)]{SunZhou2026H2H3}, the functional equation above is a result of the residue calculus for  \begin{align}
\frac{ \Gamma \big(\frac{3}{2}-\varepsilon \big) [\Gamma (1-s-\varepsilon )]^3 \Gamma (1 -\nu-\varepsilon ) \Gamma (2 +\nu -\varepsilon)}{[\Gamma (1-\varepsilon )]^3 \Gamma \big(\frac{3}{2}-s-\varepsilon \big) \Gamma (1-s-\nu-\varepsilon  ) \Gamma (2-s +\nu -\varepsilon)}\frac{\pi(-q)^{s}}{\sin(s\pi)}
\end{align} in the complex $s$-plane, along with some infinite series identities presented in \cite[Lemma 3.2]{Zhou2025NotesBHS}.
\begin{proof} [Proof of Theorem \ref{thm:N234a0a2a3}(a)]With the notation in \eqref{eq:f5var_defn}, we have\begin{align}
\begin{split}&\sum_{k=0}^{\infty}f(\nu,k+\varepsilon,t,0,1)\\={}&-\frac{(1-2 \varepsilon ) (\nu +\varepsilon ) (1+\nu -\varepsilon )\sin (\nu \pi  ) [4 t (1-t)]^{\varepsilon } \sin ^4(\varepsilon\pi   )[ \Gamma (1-\varepsilon )]^3}{\varepsilon ^3 \pi  \sqrt{\pi } \Gamma \big(\frac{3}{2}-\varepsilon \big) \Gamma (1-\nu-\varepsilon) \Gamma (2+\nu-\varepsilon)\sin (2\varepsilon \pi   ) \sin ((\varepsilon -\nu )\pi  ) \sin (  (\varepsilon+\nu )\pi)}\\&{}\times{_4F_3}\left(\left. \begin{array}{@{}c@{}}
1, -\nu+\varepsilon,1+\nu+\varepsilon,\frac{1}{2}+\varepsilon \\
1+\varepsilon,1+\varepsilon,1+\varepsilon \\
\end{array} \right| 4t(1-t)\right)
\end{split}\label{eq:Frob4F3}
\end{align}for $ |4t(1-t)|\leq1$. Setting $ q=4t(1-t)$ in \eqref{eq:GRrecip}, before multiplying both sides by\begin{align}
-\frac{2\sin (\nu \pi  ) [4 t (1-t)]^{\varepsilon-1 } \sin ^4(\varepsilon\pi   )[ \Gamma (1-\varepsilon )]^3}{ \pi  \sqrt{\pi } \Gamma \big(\frac{3}{2}-\varepsilon \big) \Gamma (1-\nu-\varepsilon) \Gamma (2+\nu-\varepsilon)\sin (2\varepsilon \pi   ) \sin ((\varepsilon -\nu )\pi  ) \sin (  (\varepsilon+\nu )\pi)}
\end{align}and extracting the Taylor coefficients up to the $ O(\varepsilon^2)$ term, we may get rid of the left-hand side of \eqref{eq:GRrecip}, and analytically continue the expressions for the Frobenius deformations \begin{align}
\sum_{k=0}^{\infty}\left.\frac{\partial ^{n}f(\nu,k+ x,t,0,1)}{\partial x^{n}}\right|_{x=0}\quad (\text{where }n\in\{0,1,2\})
\end{align} to   $ |4t(1-t)|\leq1$ and $ \I(t(1-t))\neq0$.

To verify the right-hand sides of  \eqref{eq:f_sum}--\eqref{eq:f''_sum}, appeal to \eqref{eq:Rnu_canc}.
   \end{proof}
\begin{proof}[Proof of Theorem \ref{thm:N234a0a2a3}(b)]For the third-order Frobenius deformation, the left-hand side of \eqref{eq:GRrecip} comes into play, as in the original setting of Guillera--Rogers \cite[Theorem 1]{GuilleraRogers2014}.

As pointed out by one of us (Y. Zhou) in \cite[Proposition 4.8]{Zhou2025NotesBHS}, the Guillera--Rogers procedures can be streamlined as follows:\begin{itemize}
\item
For $\nu\in(-1,0)$, $ |4t(t-1)|\geq1$, and $ t\neq\frac12$,  we have (cf.\ \cite[(4.37)]{Zhou2025NotesBHS})\begin{align}
-\frac{\, _4F_3\left(\begin{smallmatrix}1,1,1,1\\\frac{3}{2},1-\nu ,2+\nu \end{smallmatrix}\middle|\frac{1}{4 t(1-t)}\right)}{2 \nu  (\nu +1)  t(1-t)}=\frac{\pi^2}{2\sin^2(\nu\pi)}\int_0^1[P_\nu(1-2s)]^2\left( \frac{1}{s-t}+ \frac{1}{s-1+t}\right)\D s.\label{eq:4F3int_repn}
\end{align}\item For $ \nu\in\left\{ -\frac{1}{4},-\frac{1}{3},-\frac12\right\}$ corresponding to  $ N=4\sin^2(\nu\pi)\in\{2,3,4\}$, we have (cf.\ \cite[(4.15) and (4.44)]{Zhou2025NotesBHS})\begin{align}
\begin{split}&\frac{E(Nz,2)-E(z,2)}{N^{2}-1}\\={}&\frac{3\RE\left\{\left.\left[ 2t(1-t)\frac{\D}{\D t}+R_\nu(1-2t) \right]\int_0^1[P_\nu(1-2s)]^2\left( \frac{1}{s-t}+ \frac{1}{s-1+t}\right)\D s\right|_{t=\alpha_N(z)}\right\}}{16\sin^2(\nu\pi)}.
\end{split}
\end{align}
\end{itemize}    This explains \eqref{eq:Ref'''_sum} in full.
\end{proof}\begin{proof}[Proof of Theorem \ref{thm:N234a0a2a3}(c)]By slightly modifying the arguments in parts (a) and (b), we may put down\begin{align}\begin{split}&\frac{4\pi^{2}i\sin(\nu\pi)}{\I \frac{iP_{\nu}(2t-1)}{P_{\nu}(1-2t)}}-\frac{6\pi^{2}i\left(  \left\vert \frac{iP_{\nu}(2t-1)}{P_{\nu}(1-2t)} \right\vert^{2}-1\right)}{\sin(\nu\pi)\I \frac{iP_{\nu}(2t-1)}{P_{\nu}(1-2t)}}+\sum_{k=0}^{\infty}\left.\!\frac{\partial^3 f(\nu,k+x,t,2(1-2t),R_{\nu}(1-2t))}{\partial x^3} \right|_{x=0}\\={}&-\frac{3}{\sin^2(\nu\pi)}\left[ 2t(1-t)\frac{\D}{\D t}+R_\nu(1-2t) \right]\int_0^1[P_\nu(1-2s)]^2\left( \frac{1}{s-t}+ \frac{1}{s-1+t}\right)\D s,
\end{split}\end{align}
when $\nu$ and $t$ satisfy the constraints stated in Theorem \ref{thm:N234a0a2a3}(c). Now that $ t<0$, $ P_\nu(1-2t)\neq0$, and $ P_\nu(2t-1)\neq0$, the right-hand side of the last displayed equation is a well-defined real number, which proves \eqref{eq:Imf'''_sum}. \end{proof}
\begin{remark}
The modular identities used above have a level-1 analogue
 \cite[(4.46), (4.57)]{Zhou2025NotesBHS}\begin{align}
 \frac{\D\alpha_1(z)}{\D z}
   ={}&2\pi i\alpha_1(z)[1-\alpha_1(z)][P_{-1/6}(1-2\alpha_1(z))]^2,
 \\
    \frac{E_6(z)}{\sqrt{E_4(z)}}={}& [1-2\alpha_1(z)][P_{-1/6}(1-2\alpha_1(z))]^4.
\end{align}
Unlike $K_N$
for $N>1$, this last function has a branch at the elliptic point
where $E_4$ vanishes. It is necessary to specify a branch before
writing a period integral. The normalized integral needed here is
proved in Theorem~\ref{thm:CM-period-residual}, with the branch,
endpoint, and constants of integration explicitly determined.
For $N>1$, the Epstein difference in \eqref{eq:epsteinperiod}
divided by $y$ is smooth on $\mathfrak H$ and changes sign
under $z\mapsto-1/(Nz)$, by modular invariance of $E(z,2)$.
\eor
\end{remark}
\begin{remark}On several occasions (see \cite[\S7]{CohenGuillera2021}, \cite[\S6]{Guillera2025}, and \cite[\S3.2]{Guillera2026}), Guillera observed numerical correlations between certain  series with rational summands evaluating to $\sqrt{|D|}/\pi^m $ and their dual series\footnote{When $m=1$, the zeroth- and third-order Frobenius deformations of Ramanujan's $ \frac1\pi$-series with  rational summands (namely, those listed in Table \ref{tab:Rama36}) satisfy Guillera's criterion for duality.} that are (conjecturally) equal to rational multiples of $L_D(m+1) $, with $m$ being positive integers. Only very few of these conjectures have been substantiated by Wilf--Zeilberger (WZ) pairs \cite{Guillera2025,Guillera2026}. It is perhaps appropriate to         quote Guillera's own words \cite[\S3.2]{Guillera2026}: ``Finding flawless WZ pairs for these duals seems to be a challenging task.''
\eor\end{remark}
\subsection{Reductions of Epstein zeta functions\label{subseec:E(z,2)}}

At level 2, we need to distinguish two scenarios:
\begin{itemize}
\item
(Table \ref{tab:N=2af'''}) $ \disc(z)=\disc(2z)$, while $ j(z)$ and $ j(2z)$ are two distinct roots of the same quadratic equation with integer coefficients. The corresponding values of $ E(2z,2)-E(z,2)$ can be found by applications of Kronecker's theorem.\item (Table \ref{tab:N=2bf'''}) $ \disc(z)\neq\disc(2z)$, but both $ E(2z,2)$ and $E(z,2)$ are available from \cite[Table VI]{GlasserZucker1980}. \end{itemize}Inspecting all the cases in these two tables, we may justify the expressions of  $ a_3$ for Entries (12)--(23) of Table \ref{tab:Rama36}.
\begin{table}[ht]\caption{Selected arithmetic data for  third-order hypergeometric deformations of Ramanujan's $ \frac1\pi$-series at level 2, where $\disc(z)=\disc(2z) $\label{tab:N=2af'''}}{\footnotesize\begin{align*}\begin{array}{c|c|cc|l}\hline\hline \text{\No}&z&\disc(z)&\disc(2z)&\frac{16\pi^{2}}{3}[E(2z,2)-E(z,2)]\\\hline \vphantom{\frac\int1}12&\frac{1+\sqrt{5}i}2&-20&-20&\frac{384L_{-4}(2)}{\sqrt{5}}=-\frac{45\disc(z)}{2\pi^{2}}\frac{16L_{5}(2)L_{-4}(2)}{3}\\ [3pt]14&\frac{1+3i}{2}&-36&-36&240\sqrt{3}L_{-3}(2)=-\frac{45\disc(z)}{2\pi^{2}}\frac{16L_{12}(2)L_{-3}(2)}{3}\\ [3pt]15&\frac{1+\sqrt{13}i}2&-52&-52&\frac{1920L_{-4}(2)}{\sqrt{13}}=-\frac{45\disc(z)}{2\pi^{2}}\frac{16L_{13}(2)L_{-4}(2)}{3}\\ [3pt]16&\frac{1+5i}{2}&-100&-100&384\sqrt{5}L_{-20}(2)=-\frac{45\disc(z)}{2\pi^{2}}\frac{16L_{5}(2)L_{-20}(2)}{3}\\ [3pt]17&\frac{1+\sqrt{37}i}2&-148&-148&\frac{9600L_{-4}(2)}{\sqrt{37}}=-\frac{45\disc(z)}{2\pi^{2}}\frac{16L_{37}(2)L_{-4}(2)}{3}\\ [3pt]19&\frac{\sqrt{6}i}{2}&-24&-24&180\sqrt{2}L_{-3}(2)=-\frac{45\disc(z)}{2\pi^{2}}\frac{16L_{8}(2)L_{-3}(2)}{3}\\ [3pt]20&\frac{\sqrt{10}i}{2}&-40&-40&\frac{768L_{-8}(2)}{\sqrt{5}}=-\frac{45\disc(z)}{2\pi^{2}}\frac{16L_{5}(2)L_{-8}(2)}{3}\\ [3pt]21&\frac{3\sqrt{2}i}{2}&-72&-72&360\sqrt{6}L_{-3}(2)=-\frac{45\disc(z)}{2\pi^{2}}\frac{16L_{24}(2)L_{-3}(2)}{3}\\ [3pt]22&\frac{\sqrt{22}i}{2}&-88&-88&660\sqrt{2}L_{-11}(2)=-\frac{45\disc(z)}{2\pi^{2}}\frac{16L_{8}(2)L_{-11}(2)}{3}\\ [3pt]23&\frac{\sqrt{58}i}{2}&-232&-232&\frac{11520L_{-8}(2)}{\sqrt{29}}=-\frac{45\disc(z)}{2\pi^{2}}\frac{16L_{29}(2)L_{-8}(2)}{3}\\\hline\hline\end{array}\end{align*}}\end{table}

\begin{table}[ht]\caption{Selected arithmetic data for  third-order hypergeometric deformations of Ramanujan's $ \frac1\pi$-series at level 2, where $\disc(z)\neq\disc(2z) $\label{tab:N=2bf'''}}{\footnotesize\begin{align*}\begin{array}{c|c|cc|ll|l}\hline\hline \text{\No}&z&\disc(z)&\disc(2z)&E(z,2)&E(2z,2)&\frac{16\pi^{2}}{3}[E(2z,2)-E(z,2)]\\\hline \vphantom{\frac\int1}13&\frac{1+\sqrt{7}i}2&-7&-28&\frac{105L_{-7}(2)}{4\pi^2}&\frac{525L_{-7}(2)}{8\pi^2}&210L_{-7}(2)\\ [3pt]18&i&-4&-16&\frac{30L_{-4}(2)}{\pi^2}&\frac{105L_{-4}(2)}{2\pi^2}&120L_{-4}(2)\\\hline\hline\end{array}\end{align*}}\end{table}

Likewise, we have a  dichotomy at level 3: $ \disc(z)=\disc(3z)$ in Table \ref{tab:N=3af'''} and $ \disc(z)\neq\disc(3z)$ in Table \ref{tab:N=3bf'''}.
Accordingly, one can confirm the values of $ a_3$ for Entries (24)--(32) of Table \ref{tab:Rama36}, by either appealing to Kronecker's theorem or looking up explicit formulae  in  \cite[Table VI]{GlasserZucker1980}.
For the non-fundamental discriminants in Tables \ref{tab:N=2af'''} and \ref{tab:N=3af'''}, we use the corresponding order versions of the genus-character formula (cf.\ \cite{GlasserZucker1980,ZuckerRobertson1984}), retaining the imprimitive Dirichlet characters in the table. In Entry 32 with a non-fundamental discriminant  $-60$,  there is an extra rational factor $ \frac{13}{10}$ during an application of Kronecker's theorem.
\begin{table}[ht]\caption{Selected arithmetic data for  third-order hypergeometric deformations of Ramanujan's $ \frac1\pi$-series at level 3, where $\disc(z)=\disc(3z) $\label{tab:N=3af'''}}
{\footnotesize\begin{align*}\begin{array}{c|c|cc|l}\hline\hline \text{\No}&z&\disc(z)&\disc(3z)&2\pi^{2}[E(3z,2)-E(z,2)]\\\hline \vphantom{\frac\int1}25&\frac{3+\sqrt{51}i}{6}&-51&-51&\frac{1080L_{-3}(2)}{\sqrt{17}}=-\frac{45\disc(z)}{\pi^{2}}L_{17}(2)L_{-3}(2)\\ [3pt] 26&\frac{3+5\sqrt{3}i}{6}&-75&-75&\frac{540L_{-15}(2)}{\sqrt{5}}=-\frac{45\disc(z)}{\pi^{2}}L_{5}(2)L_{-15}(2)\\ [3pt]27 &\frac{3+\sqrt{123}i}{6}&-123&-123&\frac{4320L_{-3}(2)}{\sqrt{41}}=-\frac{45\disc(z)}{\pi^{2}}L_{41}(2)L_{-3}(2)\\ [3pt]28&\frac{3+7\sqrt{3}i}{6}&-147&-147&\frac{2520L_{-7}(2)}{\sqrt{21}}=-\frac{45\disc(z)}{\pi^{2}}L_{21}(2)L_{-7}(2)\\ [3pt]29&\frac{3+\sqrt{267}i}{6}&-267&-267&\frac{14040L_{-3}(2)}{\sqrt{89}}=-\frac{45\disc(z)}{\pi^{2}}L_{89}(2)L_{-3}(2)\\ [3pt]30&\frac{\sqrt{6}i}{3}&-24&-24&\frac{135L_{-3}(2)}{\sqrt{2}}=-\frac{45\disc(z)}{\pi^{2}}L_{8}(2)L_{-3}(2)\\ [3pt]31&\frac{2\sqrt{3}i}{3}&-48&-48&120\sqrt{3}L_{-4}(2)=-\frac{45\disc(z)}{\pi^{2}}L_{12}(2)L_{-4}(2)\\ [3pt]32&\frac{\sqrt{15}i}{3}&-60&-60&\frac{702L_{-3}(2)}{\sqrt{5}}=-\frac{13}{10}\frac{45\disc(z)}{\pi^{2}}L_{20}(2)L_{-3}(2)\\\hline\hline\end{array}\end{align*}}
\end{table}

\begin{table}[ht]\caption{Selected arithmetic data for a  third-order hypergeometric deformation of Ramanujan's $ \frac1\pi$-series at level 3, where $\disc(z)\neq\disc(3z) $\label{tab:N=3bf'''}}{\footnotesize\begin{align*}\begin{array}{c|c|cc|ll|l}\hline\hline \text{\No}&z&\disc(z)&\disc(3z)&E(z,2)&E(3z,2)&2\pi^{2}[E(3z,2)-E(z,2)]\\\hline \vphantom{\frac\int1}24&\frac{1+\sqrt{3}i}2&-3&-27&\frac{135L_{-3}(2)}{4\pi^2}&\frac{375L_{-3}(2)}{4\pi^2}&120L_{-3}(2)\\\hline\hline\end{array}\end{align*}}\end{table}

As shown in \cite[\S1]{SunZhou2026H2H3}, for all the CM points listed in the second column of Table \ref{tab:N=4f'''}, the closed forms of $ E\big( z+\frac{1}2,2 \big)$, $E(2z,2)$, and $ E(4z,2)$ are available from  \cite[Table VI]{GlasserZucker1980}, based on which one may compute (cf.\ \cite[(1.41) or (2.48)]{SunZhou2026H2H3})
\begin{align}
E(4z,2)-E(z,2)=E\left( z+\frac{1}{2} ,2\right)-\frac{9}{2}E(2z,2)+2E(4z,2).
\end{align}Therefore, we have verified the values of $ a_3$ for Entries (33)--(36) of Table \ref{tab:Rama36}.
\begin{table}[ht]\caption{(Adapted from \cite[Tables 1 and 2]{SunZhou2026H2H3}) Selected arithmetic data for  third-order hypergeometric deformations of Ramanujan's $ \frac1\pi$-series at level 4\label{tab:N=4f'''}}

{\footnotesize\begin{align*}\begin{array}{c|c|lll|l}\hline\hline \text{\No}&z&E\big( z+\frac{1}2,2 \big)&E(2z,2)&E(4z,2)&\frac{16\pi^{2}}{15}[E(4z,2)-E(z,2)]
\\\hline \vphantom{\frac\int1}33&\frac{1+\sqrt{2}i}{2}&\frac{30L_{-8}(2)}{\pi^2}&\frac{30L_{-8}(2)}{\pi^2}&\frac{105L_{-8}(2)}{2\pi^2}+\frac{45L_{-4}(2)}{\sqrt{2}\pi^{2}}&\frac{96L_{-4}(2)}{\sqrt{2}}
\\34&\frac{1+2i}{2}&\frac{30L_{-4}(2)}{\pi^2}&\frac{105L_{-4}(2)}{2\pi^2}&\frac{825L_{-4}(2)}{8\pi^2}+\frac{45\sqrt{2}L_{-8}(2)}{\pi^2}&\frac{192L_{-8}(2)}{\sqrt{2}}
\\35&\frac{\sqrt{3}i}{2}&\frac{135L_{-3}(2)}{4\pi^2}&\frac{405L_{-3}(2)}{8\pi^2}&\frac{3105L_{-3}(2)}{32\pi^{2}}+\frac{30\sqrt{3}L_{-4}(2)}{\pi^{2}}&\frac{192L_{-4}(2)}{\sqrt{3}}
\\36&\frac{\sqrt{7}i}{2}&\frac{105L_{-7}(2)}{4\pi^2}&\frac{525L_{-7}(2)}{8\pi^2}&\frac{4305L_{-7}(2)}{32\pi^{2}}+\frac{360L_{-4}(2)}{\sqrt{7}\pi^2}&\frac{768L_{-4}(2)}{\sqrt{7}}\\\hline\hline
\end{array}\end{align*}}

\end{table}

After inspecting the last columns of Tables \ref{tab:N=2af'''}--\ref{tab:N=4f'''} (which match Entries 12--36 in the last column of Table \ref{tab:Rama36}), one might be under the impression that a $\frac1\pi $-series \begin{align}
\sum_{k=0}^{\infty} f(\nu,k,\alpha_{N}(z),A,B)\in\mathbb Q\frac{\sqrt{-D}}{\pi}\label{eq:a_0form}
\end{align} entails a pattern in its third-order deformation\begin{align}\RE\sum_{k=0}^{\infty}\left.\!\frac{\partial^3 f(\nu,k+x,\alpha_{N}(z),A,B)}{\partial x^3} \right|_{x=0}\in\mathbb QL_{D}(2)\label{eq:a_3LD(2)}
\end{align}for $\nu\in\left\{-\frac{1}{4},-\frac{1}{3},-\frac{1}{2}\right\}$, $N=4\sin^2(\nu\pi)\in\{2,3,4\}$, and CM\ points $z$. [Here, each occurrence of $ (A,B)\in\mathbb R^2$ is an algebraic multiple of $ (2[1-2\alpha_{N}(z)],R_{\nu}(1-2\alpha_{N}(z)))\in\mathbb R^2$.] Tables \ref{tab:N=2cf'''}--\ref{tab:N=4bf'''} list ten examples in which the natural evaluation is instead a non-trivial algebraic linear combination of two odd quadratic Dirichlet $L$-values. These would be counterexamples to the proposed implication, assuming (putative) $\overline{\mathbb Q}$-linear independence among certain Dirichlet $L$-values.

\begin{table}[ht]\caption{Selected arithmetic data for  third-order hypergeometric deformations of Ramanujan's $ \frac1\pi$-series at level 2, where $\disc(z)=\disc(2z)=\disc(z')=\disc(2z') $\label{tab:N=2cf'''}}{\tiny\begin{align*}\begin{array}{@{\,}c@{\,}|@{\,}c@{\,}|@{\,}c@{\,}|@{\,}c@{\;}c@{\;}c@{\,}|@{\,}l@{\,}}\hline\hline z&\disc(z)&z'=\frac{1+\sqrt{-\disc(z)/4}i}{2}&4\alpha_{2}(z')[1-\alpha_{2}(z')]&\frac{1-2\alpha_2(z')}{\I z'}&\frac{R_{-1/4}(1-2\alpha_2(z'))}{\I z'}&\frac{16\pi^{2}}{3}[E(2z',2)-E(z',2)]\\\hline \vphantom{\frac\int1}\frac{1}2+\frac{\sqrt{85}i}{10}&-340&\frac{1+\sqrt{85}i}{2}&-\frac{1}{2^2 3^4\big(41+10 \sqrt{17}\big)^4}&\frac{14637-644 \sqrt{17}}{55233}&\frac{36591-6868 \sqrt{17}}{552330}&3456 \sqrt{\frac{5}{17}}\left[ L_{-4}(2)+\frac{17\sqrt{17}L_{-68}(2)}{90} \right]\\ [3pt]\frac12+\frac{\sqrt{253}i}{22}& -1012&\frac{1+\sqrt{253}i}{2}&-\frac{1}{2^2 3^4 7^4 \big(1121+338 \sqrt{11}\big)^4}&\frac{720980 \sqrt{11}-1263405}{8969499}&\frac{11937508 \sqrt{11}-37515813}{412596954}&\frac{26400}{\sqrt{23}}\left[L_{-11}(2)+\frac{ 36L_{-4}(2)}{11\sqrt{11}}{} \right]\\\hline\hline\end{array}\end{align*}}\end{table}

\begin{table}[ht]\caption{Selected arithmetic data for  third-order hypergeometric deformations of Ramanujan's $ \frac1\pi$-series at level 3, where $\disc(z)=\disc(3z)=\disc(5z)=\disc(15z) $\label{tab:N=3cf'''}}
{\tiny\begin{align*}\begin{array}{@{\,}c@{\,}|@{\,}c@{\,}|@{\,}c@{\,}|@{\,}c@{\;}c@{\;}c@{\,}|@{\,}l@{\,}}\hline\hline z&\disc(z)&z'=5z-2&4\alpha_3(z')[1-\alpha_3(z')]&\frac{1-2\alpha_3(z')}{\I z'}&\frac{R_{-1/3}(1-2\alpha_3(z'))}{\I z'}&2\pi^{2}[E(3z',2)-E(z',2)]\\\hline \vphantom{\frac\int1}\frac{1}2+\frac{\sqrt{195}i}{30}&-195&\frac{3+\sqrt{195}i}{6}&-\frac{1}{2^4}\left(\frac{\sqrt{13}+3}{2}\right)^{-6}&\frac{27 \sqrt{13}-78}{26\sqrt{3}} &\frac{39 \sqrt{13}-134}{65\sqrt{3}} &\frac{702}{\sqrt{5}}\left[L_{-39}(2)+\frac{80L_{-3}(2)}{13 \sqrt{13}}
\right]
\\ [3pt]\frac{1}2+\frac{\sqrt{435}i}{30}&-435&\frac{3+\sqrt{435}i}{6}&-\frac{5}{2^2\big(247 \sqrt{145}+2975\big)^2}&\frac{13195-323 \sqrt{145}}{8352\sqrt{15}}&\frac{35375-2407 \sqrt{145}}{62640\sqrt{15}}&\frac{4050}{\sqrt{29}}\left[ L_{-15}(2)+\frac{29\sqrt{145}L_{-87}(2)}{375} \right]
\\ [3pt]\frac{1}2+\frac{\sqrt{555}i}{30}&-555&\frac{3+\sqrt{555}i}{6}&-\frac{1}{2^4 }\left(\frac{3 \sqrt{37}+17}{2} \right)^{-6}&\frac{8694 \sqrt{37}-9435}{98494\sqrt{3}}&\frac{6438 \sqrt{37}-30355}{246235\sqrt{3}}&\frac{1998}{\sqrt{5}}\left[L_{-111}(2)+\frac{380L_{-3}(2)}{37 \sqrt{37}}\right]\\ [2pt]\hline\hline\end{array}\end{align*}}
\end{table}

\begin{table}[ht]\caption{Selected arithmetic data for  third-order hypergeometric deformations of Ramanujan's $ \frac1\pi$-series at level 3, where $\disc(z)=\disc(3z)=\disc(4z)=\disc(12z) $\label{tab:N=3df'''}}{\tiny\begin{align*}\begin{array}{@{\,}c@{\,}|@{\,}c@{\,}|@{\,}c@{\,}|@{\,}c@{\;}c@{\;}c@{\,}|@{\,}l@{\,}}\hline\hline z&\disc(z)&z'=4z-2&4\alpha_3(z')[1-\alpha_3(z')]&\frac{1-2\alpha_3(z')}{\I z'}&\frac{R_{-1/3}(1-2\alpha_3(z'))}{\I z'}&2\pi^{2}[E(3z',2)-E(z',2)]\\\hline \vphantom{\frac\int1}\frac{1}{2}+\frac{i}{\sqrt{6}}&-96&\frac{4i}{\sqrt{6}}&\frac{2 \big(\sqrt{3}-2\big)^4}{\sqrt{3}+1}&\frac{17 \sqrt{3}-27}{4} &\frac{16 \sqrt{3}-27}{6}&\frac{1485}{4 \sqrt{2}}\left[ L_{-3}(2)+\frac{16L_{-4}(2)}{11\sqrt{3}} \right]
\\ [3pt]\frac12+\frac{i}{\sqrt{3}}&-192&\frac{4i}{\sqrt{3}}&\frac{2^2 \big(2 \sqrt{6}-5\big)^2}{\big(\sqrt{6}-2\big) \big(\sqrt{6}+1\big)^6}&\frac{459-99 \sqrt{6}}{500} &\frac{54-19 \sqrt{6}}{125}&270 \sqrt{3}\left[ L_{-4}(2)+\sqrt{\frac{2}{3}}L_{-24}(2) \right] \\ [2pt]\hline\hline\end{array}\end{align*}}\end{table}

\begin{table}[ht]\caption{Selected arithmetic data for  third-order hypergeometric deformations of Ramanujan's $ \frac1\pi$-series at level 4, where $\disc(z)=\disc(4z)=\disc(z')=\disc(4z') $\label{tab:N=4bf'''}}{\tiny\begin{align*}\begin{array}{@{\,}c@{\,}|@{\,}c@{\,}|@{\,}c@{\,}|@{\,}c@{\;}c@{\;}c@{\,}|@{\,}l@{\,}}\hline\hline z&\disc(z)&z'=\frac{1}{2}+\frac{\sqrt{-\disc(z)/4}i}{4}&4\alpha_4(z')[1-\alpha_4(z')]&\frac{1-2\alpha_4(z')}{\I z'}&\frac{R_{-1/2}(1-2\alpha_4(z'))}{\I z'}&\frac{16\pi^{2}}{15}[E(4z',2)-E(z',2)]\\\hline \vphantom{\frac\int1}\frac12+\frac{i}{\sqrt{22}}&-352&\frac{1+\sqrt{22}i}{2}&-\frac{2^6}{\big(2+\sqrt{2}\big)^{12}}&30 \sqrt{2}-42&\frac{284 \sqrt{2}-401}{11} &\frac{1344}{\sqrt{11}}\left[ L_{-8}(2)+\frac{23L_{-4}(2)}{14\sqrt{2}} \right]\\ [3pt]\frac12+\frac{i}{\sqrt{7}}&-448&\frac{1+2\sqrt{7}i}{2}&-\frac{1}{2^5\big(45+17\sqrt{7}\big)^2}&\frac{51 \sqrt{7}-105}{56\sqrt{2}} &\frac{35 \sqrt{7}-89}{56\sqrt{2}} &336 \sqrt{2}\left[L_{-56}(2) + \frac{20L_{-8}(2)}{7\sqrt{7}}\right]\\ [3pt]\frac12+\frac{i}{\sqrt{58}}&-928&\frac{1+\sqrt{58}i}{2}&-\frac{2^6}{\big(5\sqrt{29}+27\big)^6}&\frac{74646-13860 \sqrt{29}}{29} &\frac{68403-12702 \sqrt{29}}{29} &\frac{9504}{\sqrt{58}}\left[L_{-4}(2)+ \frac{29 \sqrt{29}L_{-116}(2)}{198}\right]
\\ [2pt]\hline\hline\end{array}\end{align*}}\end{table}

For the two fundamental  discriminants  in Table \ref{tab:N=2cf'''}, the analysis in \cite[\S3.2.5]{SunZhou2025} shows that \begin{align}
-\frac{4\pi^{4}[E(2z',2)-E(z',2)]}{45\disc(z')}=\begin{cases}L_{-4}(2)L_{85}(2)+L_{-68}(2)L_{5}(2) & \text{if }z'=\frac{1+\sqrt{85}i}{2},
\\
L_{-11}(2)L_{92}(2)+L_{-4}(2)L_{253}(2) & \text{if }z'=\frac{1+\sqrt{253}i}{2}, \\
\end{cases}\label{eq:-340_-1012}
\end{align}being consistent with the last column of Table \ref{tab:N=2cf'''}. Likewise, from \cite[\S3.2.4]{SunZhou2025}, one may deduce \begin{align}
-\frac{4\pi^{4}[E(3z',2)-E(z',2)]}{45\disc(z')}=\begin{cases}L_{-39}(2)L_{5}(2)+L_{-3}(2)L_{65}(2) & \text{if }z'=\frac{3+\sqrt{195}i}{6},
\\
L_{-15}(2)L_{29}(2)+L_{-87}(2)L_{5}(2) & \text{if }z'=\frac{3+\sqrt{435}i}{6},\\
L_{-111}(2)L_{5}(2)+L_{-3}(2)L_{185}(2) & \text{if }z'=\frac{3+\sqrt{555}i}{6},\\
\end{cases}
\end{align}after  applying Kronecker's theorem to the three fundamental  discriminants appearing in Table \ref{tab:N=3cf'''}. The two discriminants in  Table \ref{tab:N=3df'''} are not fundamental, yet  \cite[\S3.2.4]{SunZhou2025} still brings us\begin{align}
-\frac{4\pi^{4}[E(3z',2)-E(z',2)]}{45\disc(z')}=\begin{cases}\frac{11}8L_{-3}(2)L_{32}(2)+L_{-4}(2)L_{24}(2) & \text{if }z'=\frac{4i}{\sqrt{6}}, \\
\frac{9}{8}L_{-4}(2)L_{48}(2)+L_{-24}(2)L_{8}(2) & \text{if }z'=\frac{4i}{\sqrt{3}}, \\
\end{cases}
\end{align}with the participation of extra rational factors.
For
the entries of Table \ref{tab:N=4bf'''}, we come to the scenarios with non-fundamental discriminants (but without intervening twists by rational factors in the applications of Kronecker's theorem) that were discussed in \cite[\S3.2.3]{SunZhou2025}, so that with \begin{align}
-\frac{4\pi^{4}[E(4z',2)-E(z',2)]}{45\disc(z')}=\begin{cases}L_{-8}(2)L_{44}(2)+L_{-4}(2)L_{88}(2) & \text{if }z'=\frac{1+\sqrt{22}i}{2}, \\
L_{-56}(2)L_{8}(2)+L_{-8}(2)L_{56}(2) & \text{if }z'=\frac{1+2\sqrt{7}i}{2}, \\
L_{-4}(2)L_{232}(2)+L_{-116}(2)L_{8}(2) & \text{if }z'=\frac{1+\sqrt{58}i}{2}, \\
\end{cases}
\end{align}we may verify the last column.

Note that for each  individual entry of Tables \ref{tab:N=2cf'''}--\ref{tab:N=4bf'''}, the $ j$-invariants $ j(z)$, $j(Nz) $, $j(z')$, and $ j(Nz')$ are distinct roots of the same quartic polynomial with integer coefficients. The reductions of $ E(Nz,2)-E(z,2)$ in \cite[\S3]{SunZhou2025} (with $|4\alpha_N(z)[1-\alpha_N(z)]|>1$  throughout) and those of $ E(Nz',2)-E(z',2)$ in the last paragraph (with $ |4\alpha_N(z')[1-\alpha_N(z')]|<1$ throughout) allow us to evaluate convergent series in different contexts.
Concretely speaking, in \cite{SunZhou2025}, we treated the Guillera--Rogers series\begin{align}
\begin{split}&\RE\sum_{k=1}^\infty\frac{(k!)^4\left\{2[1-2\alpha_N(z)]k-R_{\nu}(1-2\alpha_N(z))\right\}}{k^{3}(2k)!(-\nu)_{k}(1+\nu)_k}\left\{\frac{1}{\alpha_N(z)[1-\alpha_N(z)]}\right\}^k
\\={}&-\frac{8\pi^{2}[E(Nz,2)-E(z,2)]}{3\left( N^{2}-1 \right)}.\end{split}
\end{align} Here, $ \nu\in\left\{ -\frac{1}{4},-\frac{1}{3},-\frac12\right\}$ corresponds to  $ N=4\sin^2(\nu\pi)\in\{2,3,4\}$, while the inequality constraints  $ |4\alpha_{N}(z)[1-\alpha_{N}(z)]|>1$ and $ |\RE \alpha_{N}(z)|\leq\frac12$ are honored. For certain CM points $z$, the right-hand side of the last displayed equation can be evaluated through special Dirichlet $L$-values, such as\begin{align}-\frac{4\pi^{4}[E(2z,2)-E(z,2)]}{45\disc(z)}=\begin{cases}L_{-4}(2)L_{85}(2)-L_{-68}(2)L_{5}(2) & \text{if }z=\frac{1}2+\frac{\sqrt{85}i}{10},
\\
L_{-11}(2)L_{92}(2)-L_{-4}(2)L_{253}(2) & \text{if }z=\frac12+\frac{\sqrt{253}i}{22}. \\
\end{cases}
\tag{\ref{eq:-340_-1012}$'$}\label{eq:-340_-1012'}
\end{align}Linear combinations of \eqref{eq:-340_-1012} and \eqref{eq:-340_-1012'} bring us fast converging series representations for $L_{-68}(2)$ and $L_{-11}(2)$.  One may take similar linear combinations to construct fast converging series representations for $ L_{-56}(2)$, $ L_{-87}(2)$,
$ L_{-111}(2)$, $ L_{-116}(2)$, and so on.

These examples show why the displayed evaluations do not give a general implication from $a_0$ to $a_3$. The correlations between   $ a_0$ [in the form of \eqref{eq:a_0form}] and $ a_3$ [in the form of \eqref{eq:a_3LD(2)}]
at special CM points are justified by arduous case studies (Tables  \ref{tab:N=2af'''}--\ref{tab:N=4f'''}), for $ N\in\{2,3,4\}$. In the next two sections,  we will cover the corresponding patterns for level $N=1$.

\section{Guillera's  WZ legacy for third-order deformations and beyond\label{sec:GuilleraWZ}}

In \S\ref{subsec:level1-entry2}, we compute the $ a_3$ coefficient for Entry 2, extending a WZ\ technique of Guillera \cite{GuilleraWZslides}.   In \S\ref{subsec:G-WZ}, we apply Guillera's WZ identities
\cite[(21), (24), (27), and (33)]{Guillera2013} to higher-order Frobenius deformations of Entries  12, 33, 35, and 36. In \S\ref{subsec:ctWZ}, we discuss cubic transfer of WZ identities (\textit{\`a la} Guillera), which will become useful for the treatment of Entries 1--11 in the next section.
\subsection{A third-order deformation at level  $N=1$: Entry 2}\label{subsec:level1-entry2}
For an entry $j$ of Table \ref{tab:Rama36}, denote the left-hand side of
\eqref{eq:GuilleraTaylor} by $\mathcal T_j(x)$. We use $[x^r]$ for
coefficient extraction at $x=0$. In the case of Entry 2, a diagonal
change of variables in a WZ pair, followed by Euler transformations,
relates the third-order deformation to that of Entry 34. The
undeformed diagonal change of variables occurs in
Guillera's WZ lectures \cite{GuilleraWZslides}; here we must
retain the displacement of both lattice coordinates.

\begin{proposition}\label{prop:entry2}
One has
\begin{align}
[x^3]\mathcal T_2(x)=64[x^3]\mathcal T_{34}(x)
=4096L_{-8}(2).
\label{eq:entry2-coefficient}
\end{align}
In particular, $a_3=4$ for Entry 2 of Table \ref{tab:Rama36}.
\end{proposition}

\begin{proof}
Put $\alpha=1/4$, $\beta=3/4$, and define
\begin{align}
\mathcal B(u,v)&=\frac{e^{\pi i u}}{4^u}
\frac{(\frac12)_u^2}{(1)_u}
\frac{(\alpha)_{v+u/2}(\beta)_{v+u/2}}{(1)_{v+u}^2},\\
\mathcal F(u,v)&=4u\mathcal B(u,v),\qquad
\mathcal G(u,v)=(6u+4v+1)\mathcal B(u,v).
\end{align}
By the gamma duplication formula, the two quotients of $\mathcal B$ are
\begin{align}
\frac{\mathcal B(u+1,v)}{\mathcal B(u,v)}
&=-\frac{(u+2v+\frac12)(u+\frac12)^2}{8(u+v+1)^2(u+1)},&
\frac{\mathcal B(u,v+1)}{\mathcal B(u,v)}
&=\frac{(u+2v+\frac12)(u+2v+\frac32)}{4(u+v+1)^2}.
\end{align}
Direct substitution proves the WZ relation
\begin{align}
\mathcal F(u+1,v)-\mathcal F(u,v)
=\mathcal G(u,v+1)-\mathcal G(u,v).
\label{eq:entry2-WZ}
\end{align}
For $x>0$ and $v\geq0$ let
\begin{align}
\mathcal H(x,v)=e^{-\pi i x}\sum_{n=0}^\infty\mathcal G(n+x,v).
\end{align}
Summing \eqref{eq:entry2-WZ} over the first coordinate gives
\begin{align}
\mathcal H(x,v+1)-\mathcal H(x,v)=-4xe^{-\pi i x}\mathcal B(x,v).
\end{align}
Indeed, the absolute value of the first quotient above is at most
$1/4$ for real $u,v\geq0$: use $u+2v+1/2\leq 2(u+v+1)$
and $(u+1/2)^2/(u+1)\leq u+1$. Furthermore
$\mathcal B(x,v+J)=O(J^{-1-x})$ as $J\to\infty$, by the gamma
quotient asymptotic formula. The geometric bound then gives
$\mathcal H(x,v+J)=O(J^{-x})$. Summation in the second coordinate
therefore yields the exact identity
\begin{align}
\mathcal H(x,v)=4xe^{-\pi i x}\sum_{j=0}^\infty\mathcal B(x,v+j).
\label{eq:entry2-vertical}
\end{align}

By the duplication and triplication formulae,
\begin{align}
\mathcal B(u,0)&=\frac{e^{\pi i u}}{8^u}
\frac{(\frac12)_u^3}{(1)_u^3},\\
\mathcal B(u,u)&=e^{\pi i u}\left(\frac{27}{512}\right)^u
\frac{(\frac12)_u(\frac16)_u(\frac56)_u}{(1)_u^3},\\
\mathcal G(u,u)+\mathcal F(u+1,u)&=\frac{154u+15}{16}\mathcal B(u,u).
\end{align}
The horizontal path from $(x,x)$ to $(x+M,x)$ followed by the
vertical path to $(x+M,x+M)$ has the same WZ sum as the staircase
path through $(x+j,x+j)$, $0\leq j\leq M$, by
\eqref{eq:entry2-WZ}. In this comparison the horizontal edges
carry $\mathcal G$ and the vertical edges carry $\mathcal F$.
The vertical boundary contribution tends to zero: the second
quotient of $\mathcal B$ lies in $(0,1)$ for $u,v\geq0$, so its
absolute value is bounded by
$4M(x+M)|\mathcal B(x+M,x)|=O(M^2 4^{-M})$.
Consequently,
\begin{align}
\mathcal T_{34}(x)=\mathcal H(x,0),\qquad
\mathcal T_2(x)=16\mathcal H(x,x).
\label{eq:entry2-path}
\end{align}

To evaluate the first few Taylor coefficients of
\eqref{eq:entry2-vertical}, write $r=v+x$,
$a=\alpha+v+x/2$, $b=\beta+v+x/2$, and
$d_a=a+x$, $d_b=b+x$. The Euler transformation for a
$ {}_3F_2$ at unity is
\begin{align}
{}_3F_2\left(\begin{matrix}p,q,c\\e,f\end{matrix}\middle|1\right)
={}&\frac{\Gamma(f)\Gamma(e+f-p-q-c)}
{\Gamma(f-c)\Gamma(e+f-p-q)}
{}_3F_2\left(\begin{matrix}e-p,e-q,c\\e,e+f-p-q\end{matrix}\middle|1\right).
\end{align}
It follows from the beta integral and the Euler transformation of
$ {}_2F_1$, first in their domains of convergence and then by
continuation. In particular, applying it three times gives
\begin{align}\begin{split}
{}_3F_2\left(\begin{matrix}a,b,1\\1+r,1+r\end{matrix}\middle|1\right)
&=\frac{r}{x}
{}_3F_2\left(\begin{matrix}\alpha+x/2,\beta+x/2,1\\1+r,1+x\end{matrix}\middle|1\right)\\
&=\frac{r\Gamma(1+x)\Gamma(r)}
{x\Gamma(\alpha+x/2)\Gamma(d_b)}
{}_3F_2\left(\begin{matrix}r,b,\beta+x/2\\d_b,1+r\end{matrix}\middle|1\right)\\
&=\frac{\Gamma(1+r)^2\Gamma(x)}{\Gamma(d_a)\Gamma(d_b)}
{}_3F_2\left(\begin{matrix}x,r,r\\d_a,d_b\end{matrix}\middle|1\right).
\end{split}
\end{align}
Here all applications are valid for $x>0$, $v\geq0$.
Inserting this expression into \eqref{eq:entry2-vertical} yields
\begin{align}
\mathcal H(x,v)=
\frac{4^{1-x}(\frac12)_x^2}{\Gamma(\alpha)\Gamma(\beta)}
\frac{\Gamma(a)\Gamma(b)}{\Gamma(d_a)\Gamma(d_b)}
{}_3F_2\left(\begin{matrix}x,r,r\\d_a,d_b\end{matrix}\middle|1\right).
\label{eq:entry2-master}
\end{align}

For any fixed real $m\geq0$, put $v=mx$. Formula
\eqref{eq:entry2-master} continues analytically to a neighborhood
of $x=0$, since the parametric excess of the transformed
$ {}_3F_2$ is exactly $1$. In this formula the hypergeometric
factor is
\begin{align}
1+(m+1)^2x^3\mathcal C+O(x^4),\qquad
\mathcal C=\sum_{j=1}^\infty c_j,\quad c_j=\frac{[(j-1)!]^3}{j!(\alpha)_j(\beta)_j}.
\end{align}
Indeed, every term with $j\geq1$ has the three zero factors
$x,r,r$, and the series converges locally uniformly in $x$ by
the gamma quotient estimates (its terms are $O(j^{-2})$).
Denote the gamma prefactor in \eqref{eq:entry2-master} by $\mathsf P_m(x)$.
By the reflection and duplication formulae,
\begin{align}
\mathsf P_m(0)&=\frac{2\sqrt2}{\pi},\\
[x]\log\frac{\mathsf P_m(x)}{\mathsf P_m(0)}
&=-\log4+2\psi^{(0)}(1/2)-\psi^{(0)}(\alpha)-\psi^{(0)}(\beta)=0,\\
[x^3]\log\frac{\mathsf P_m(x)}{\mathsf P_m(0)}
&=\frac{\psi^{(2)}(1/2)}{6}
\left\{2+8\left[\big(m+\tfrac12\big)^3-\big(m+\tfrac32\big)^3\right]\right\}=56(m+1)^2\zeta(3).
\end{align}
The vanishing linear term thus gives
\begin{align}
[x^3]\mathcal H(x,mx)=
\frac{2\sqrt2}{\pi}(m+1)^2[56\zeta(3)+\mathcal C].
\label{eq:entry2-scaling}
\end{align}
For completeness, we can evaluate $\mathcal C$ independently of
the modular calculation for Entry 34. Gamma duplication gives
\begin{align}
c_j=\frac{4^j}{j}\mathrm B(j,j)\mathrm B(2j,1/2),\qquad j\geq1,
\end{align}
where $\mathrm B$ is Euler's beta function and $c_j$ is the
$j$th summand of $\mathcal C$. Tonelli's theorem and the
Maclaurin expansion of $-\log(1-w)$ give
\begin{align}
\mathcal C
&=-\int_0^1\int_0^1
\frac{\log(1-4t(1-t)u^2)}{t(1-t)u\sqrt{1-u}}\D t\,\D u =4\int_0^1\frac{(\arcsin u)^2}{u\sqrt{1-u}}\D u .
\end{align}
For the second equality, use $v=|1-2t|$ and the elementary integral
\begin{align}
-\int_0^1\frac{\log(1-u^2+u^2v^2)}{1-v^2}\D v=(\arcsin u)^2,
\qquad 0<u<1.
\end{align}
The latter follows by differentiating in $u$ and noting that both
sides vanish at $u=0$. The substitution $u=\sin(2\theta)$ yields
\begin{align}
\mathcal C=16\int_0^{\pi/4}\theta^2(\csc\theta+\sec\theta)\D\theta
=-32\int_0^{\pi/4}\theta
\log\left[\tan\frac{\theta}{2}\tan\left(\frac{\pi}{4}+\frac{\theta}{2}\right)\right]\D\theta.
\end{align}
In the integration by parts the boundary term vanishes at both
ends, since the product of the two tangents is $1$ at $\pi/4$.
For odd positive integers $n$, write $\chi(n)=(-4/n)$, using the
Kronecker symbol. The Fourier series for the logarithm is
\begin{align}
\log\left[\tan\frac{\theta}{2}\tan\left(\frac{\pi}{4}+\frac{\theta}{2}\right)\right]
=-2\sum_{\substack{n\geq1\\n\ {\rm odd}}}
\frac{\cos(n\theta)-\chi(n)\sin(n\theta)}n.
\end{align}
One may integrate it against $\theta$ by Abel regularization:
the logarithmic singularity at zero is integrable and the
integrated series converges absolutely. At $\Theta=\pi/4$,
for odd $n$, we have
\begin{align}
\sin(n\Theta)+\chi(n)\cos(n\Theta)
=\sqrt2\left(\frac{-8}{n}\right),\qquad
\cos(n\Theta)-\chi(n)\sin(n\Theta)=0.
\end{align}
Consequently
\begin{align}
\mathcal C
&=64\left[\Theta\sqrt2 L_{-8}(2)
-\sum_{\substack{n\geq1\\n\ {\rm odd}}}\frac1{n^3}\right]=16\sqrt2\pi L_{-8}(2)-56\zeta(3).
\end{align}
Inserting this in \eqref{eq:entry2-scaling} gives the more
general identity
\begin{align}
[x^3]\mathcal H(x,mx)=64(m+1)^2 L_{-8}(2).
\end{align}
Taking $m=0$ and $m=1$, and using \eqref{eq:entry2-path},
now proves both assertions in \eqref{eq:entry2-coefficient}
without invoking any CM evaluation.
\end{proof}

\begin{remark}
The identity \eqref{eq:entry2-master} is not truncated in $x$.
For every fixed $m\geq0$ it describes the full germ
$\mathcal H(x,mx)$ through a gamma quotient and a $ {}_3F_2(1)$ of
parametric excess $1$. In particular, $m=1$ provides an all-order
representation for the Frobenius deformation of Entry 2. The
identification of these higher coefficients with cyclotomic multiple
zeta values would require additional reductions of the resulting
hypergeometric sums.\eor
\end{remark}

\begin{corollary}\label{cor:entry2-fourth}
The fourth-order coefficients are related by
\begin{align}
[x^4]\mathcal T_2(x)
=\frac{320}{3}[x^4]\mathcal T_{34}(x)
-\frac{220\sqrt2}{3}\pi^3.
\label{eq:entry2-fourth}
\end{align}
\end{corollary}
\begin{proof}
Use the notation of the preceding proof, and put $h=m+1$.
For $j\geq1$, let
\begin{align}
c_j=\frac{[(j-1)!]^3}{j!(\alpha)_j(\beta)_j},
\qquad
\mathcal D=\sum_{j=1}^\infty c_j
\left[\sum_{l=1}^{j-1}\frac1l
-\frac12\sum_{l=0}^{j-1}\left(\frac1{l+\alpha}+\frac1{l+\beta}\right)\right].
\end{align}
The series converges absolutely, since $c_j=O(j^{-2})$.
In the hypergeometric factor in \eqref{eq:entry2-master}, take
$v=mx$, so that $r=hx$ and the two bottom parameters are
$\alpha+(h+1/2)x$ and $\beta+(h+1/2)x$. Logarithmic
differentiation of the nonzero factors in each term yields
\begin{align}
1+h^2x^3\mathcal C+h^2(1+2h)x^4\mathcal D+O(x^5).
\end{align}
On the other hand, using gamma duplication once more,
\begin{align}
[x^2]\log\frac{\mathsf P_m(x)}{\mathsf P_m(0)}&=\pi^2(1/2-2h),\\
[x^4]\log\frac{\mathsf P_m(x)}{\mathsf P_m(0)}
&=\frac{\pi^4}{24}(2-64h^3-16h).
\end{align}
Thus
\begin{align}
\frac{[x^4]\mathcal H(x,mx)}{\mathsf P_m(0)}
=h^2(1+2h)\mathcal D+
\pi^4\left[\frac{2-64h^3-16h}{24}+\frac{(1/2-2h)^2}{2}\right].
\end{align}
For $h=1,2$ the coefficients of $\mathcal D$ are respectively
$3,20$. Eliminating $\mathcal D$ and using \eqref{eq:entry2-path}
gives \eqref{eq:entry2-fourth}.
\end{proof}

\begin{remark}
The preceding WZ pair also admits a family of integer shears.
For any integer $m\geq0$ let
\begin{align}
\mathcal F_m(u,v)&=\mathcal F(u,v+mu),\\
\mathcal G_m(u,v)&=\mathcal G(u,v+mu)+
\sum_{j=0}^{m-1}\mathcal F(u+1,v+mu+j),
\end{align}
with the sum understood to be empty when $m=0$. The relation
$\mathcal F_m(u+1,v)-\mathcal F_m(u,v)
=\mathcal G_m(u,v+1)-\mathcal G_m(u,v)$ follows from
\eqref{eq:entry2-WZ} by telescoping the finite sum. Each pair is
hypergeometric, since for fixed $m$ the quotient of the finite
sum by $\mathcal B(u,v+mu)$ is rational. The same path comparison
as above gives
\begin{align}
e^{-\pi i x}\sum_{n=0}^{\infty}\mathcal G_m(n+x,0)=\mathcal H(x,mx).
\end{align}
Its third-order coefficient is therefore $64(m+1)^2L_{-8}(2)$
by \eqref{eq:entry2-scaling}. While this produces an infinite
family of exact deformations, the shears $m\geq2$ do not
correspond to more entries of Table~\ref{tab:Rama36}.\eor
\end{remark}

\subsection{Guillera's WZ identities for higher-order Frobenius deformations\label{subsec:G-WZ}}
Put
{\allowdisplaybreaks
\begin{align}
 S_1(x)&\colonequals \frac14\sum_{n\ge0}\frac{(\frac12)_{n+x}^{3}}{2^{2(n+x)}(1)_{n+x}^{3}}[6(n+x)+1],\\
 S_2(x)&\colonequals \frac1{16}\sum_{n\ge0}\frac{(\frac12)_{n+x}^{3}}{2^{6(n+x)}(1)_{n+x}^{3}}[42(n+x)+5],\\
 S_3(x)&\colonequals \frac18\sum_{n\ge0}(-1)^n\frac{(\frac12)_{n+x}(\frac14)_{n+x}(\frac34)_{n+x}}{2^{2(n+x)}(1)_{n+x}^{3}}[20(n+x)+3],\\
 S_4(x)&\colonequals \frac12\sum_{n\ge0}(-1)^n\frac{(\frac12)_{n+x}^{3}}{(1)_{n+x}^{3}}[4(n+x)+1].
\end{align}
}All four identities below are identities of meromorphic continuations in $x$.  In particular, a residual series on the right is not asserted to converge at every $x$ where its termwise form is written.
\begin{proposition}[Guillera]
As meromorphic identities in $x$, one has{\allowdisplaybreaks

\begin{align}
S_1(x)&=\frac1\pi\frac{\cos(2\pi x)}{\cos^2(\pi x)}
 +\frac1{4^x}\frac{(\frac12)_x^3}{(1)_x^3}\frac{16x^3}{(1-2x)^2}
 \sum_{n\ge0}(-1)^n\frac{(\frac12+x)_{n}^{2}}{(\frac32-x)_{n}^{2}},\tag{WZ1}\label{eq:Guillera21}\\
S_2(x)&=\frac1\pi\frac{\cos(3\pi x)}{\cos^3(\pi x)}
 +\frac1{64^x}\frac{(\frac12)_x^3}{(1)_x^3}\frac{64x^3}{(1-2x)^3}
 \sum_{n\ge0}(-1)^n(2n+1)\frac{(\frac12+x)_{n}^{3}}{(\frac32-x)_{n}^{3}},\tag{WZ2}\label{eq:Guillera24}\\
S_3(x)&=\frac1\pi\frac{\cos(2\pi x)}{\cos(\pi x)}
 +\frac1{4^x}\frac{(\frac12)_x(\frac14)_x(\frac34)_x}{(1)_x^3}\frac{32x^3}{1-2x}
 \sum_{n\ge0}(-1)^n\frac{(\frac12+2x)_n(\frac12+x)_{n}^{2}}{(\frac32-x)_n(\frac12)_{n}^{2}}\frac{2n+1+x}{(2n+1)^2},\tag{WZ3}\label{eq:Guillera27}\\
S_4(x)&=\frac1\pi\frac{\cos(2\pi x)}{\cos^3(\pi x)}
 +\frac{(\frac12)_x^3}{(1)_x^3}\frac{8x^3}{(1-2x)^3}
 \sum_{n\ge0}(-1)^n(2n+1-x)\frac{(\frac12)_{n}^{3}}{(\frac32-x)_{n}^{3}}.\tag{WZ4}\label{eq:Guillera33}
\end{align}
}
\end{proposition}

\begin{proof}
The identities are (21), (24), (27), and (33) of
\cite{Guillera2013}. We give the WZ data and supply the vertical
growth estimates needed in the periodicity proof. Direct cancellation
gives $F_j(n+1,k)-F_j(n,k)=G_j(n,k+1)-G_j(n,k)$ in each case.
For (WZ1), take
\begin{align}
 B_1(n,k)&=\frac{(\frac12-k)_n^2(\frac12+k)_n^2}{(1)_n^3(\frac12)_n}\frac{(-1)^k}{4^n},\\
 F_1&=B_1\frac{64n^3}{(2n-2k-1)^2},\\
 G_1&=B_1\frac{(2n+1)(6n+1)-4k^2}{2n+1}.
\end{align}
For (WZ2), take
\begin{align}
 B_2(n,k)&=\frac{(\frac12-k)_n^3(\frac12+k)_n^3}{(1)_n^3(\frac12)_{n}^3}\frac{(-1)^k}{64^n},\\
 F_2&=B_2\frac{-64n^3(2k+1)}{(2n-2k-1)^3},\\
 G_2&=\frac{B_2(2n+1)^3(42n+5)}{16(2n+1)^3}+\frac{B_2k}{16(2n+1)^3}\left(16k^3-96n^2k-96nk-24k\right).
\end{align}
For (WZ3), take
\begin{align}
 B_3(n,k)&=\frac{(\frac12-k)_n(\frac12+k)_n^2(\frac14+\frac k2)_n(\frac34+\frac k2)_n}{(1)_n^3(\frac12)_n^2}(-1)^k(-1)^n4^{-n},\\
 F_3&=B_3\frac{-32n^3(n+2k+1)}{(2n-2k-1)(2k+1)^2},\\
 G_3&=B_3\frac{(2n+1)^2(20n+3)}{8(2n+1)^2} -B_3\frac{k(8n^2+32nk+8k^2+12k-2)}{8(2n+1)^2}.
\end{align}
For (WZ4), take
\begin{align}
 B_4(n,k)&=\frac{(\frac12-k)_n^3}{(1)_n^3}(-1)^k(-1)^n,\\
 F_4&=B_4\frac{16n^3(n-2k-1)}{(2n-2k-1)^3},\\
 G_4&=B_4(4n-2k+1).
\end{align}
Let $e_j=1$ for $j=1,2$ and $e_j=-1$ for $j=3,4$.
In the last two pairs remove the factor $(-1)^n$ before substituting
a complex first argument, and denote the resulting functions by
$\widetilde F_j,\widetilde G_j$. For the first two pairs these
are just $F_j,G_j$. Use the normalizing factors
$h_1=1/4$, $h_2=h_3=1$, $h_4=1/2$. Thus
\begin{align}
 D_j(x)=S_j(x)-h_j\sum_{k=0}^{\infty}\widetilde F_j(x,k)
\end{align}
is the left series minus the residual term displayed on the right
of the corresponding WZ identity. The equality follows by
the Pochhammer shift and reflection formulae. For fixed $x$
with sufficiently negative real part and away from the discrete
set of poles, $\widetilde G_j(x,k)$ tends to zero as $k\to\infty$,
and the sums of $\widetilde F_j(x,k)$ and
$\widetilde F_j(x+1,k)$ converge absolutely. Indeed
$(b\pm k)_x=O_x(k^{\RE x})$ for the half-integral shifts
here, by reflection and Stirling's formula (the same estimate
holds for the two quarter shifts with $k/2$).
Summation of the WZ relation in $k$ and the shift of the left
series now give $D_j(x+1)=e_jD_j(x)$. For alternating left series
the shift is taken in the form $S_j(x)+S_j(x+1)$.

Here are details of the continuation and growth estimate for this
argument. For an unsigned hypergeometric term $u_n(x)$ occurring
in one of the alternating series, put
$\Delta u_n=u_{n+1}-u_n$. For any positive integer $b$ the identity
\begin{align}
 \sum_{n=0}^\infty(-1)^n u_n
 =\sum_{k=0}^{b-1}\frac{(-1)^k\Delta^k u_0}{2^{k+1}}
   +\frac{(-1)^b}{2^b}\sum_{n=0}^\infty(-1)^n\Delta^b u_n
\end{align}
holds wherever the sums converge and defines the same Abel
continuation elsewhere when the final series converges.
On compact sets of $x$ avoiding poles, the hypergeometric
quotient $R(n,x)=u_{n+1}/u_n$ is rational, with
$R(n,x)=1+O(n^{-1})$ and $\partial_n^k(R-1)=O(n^{-1-k})$.
Starting with $V_0=1$, the recurrence
$V_{b+1}(n)=R(n,x)V_b(n+1)-V_b(n)$ gives
$\partial_n^k V_b=O(n^{-b-k})$ by induction and
$\Delta^b u_n=u_n V_b(n)$. These estimates also apply to terms
with terminating upper parameters by continuation. Since $u_n$ has
at most polynomial growth on compact sets, a sufficiently large
$b$ gives normal convergence. This proves the meromorphic
continuation used in the shift argument.

For vertical growth write $x=\sigma+it$, $0\le\sigma\le1$,
$|t|\ge1$. Gamma quotients in $S_j$ and in the residual
prefactors have polynomial bounds by the uniform Stirling formula.
For the three residual Pochhammer products with shifted upper
parameters, bound the absolute value of each numerator factor
$k+a+c x$ by
$(k+a+c)\sqrt{1+c^2t^2/(k+a)^2}$, where $a=1/2$ and
$c=1$ or $2$. Each shifted denominator is bounded below by
its positive real part, which is at least $k+1/2$.
Products of the rational linear bounds contribute at most a
fixed power of $n+1$. Euler's product
\begin{align}
 \prod_{k=0}^\infty\left[1+\frac{v^2}{(k+1/2)^2}\right]
   =\cosh(\pi v)
\end{align}
therefore gives
$|u_n(x)|\le C(1+n+|t|)^C\exp(\pi c_j|t|)$, where
$c_1=1$, $c_2=3/2$, $c_3=2$, $c_4=0$.
For the alternating left series $S_4$ the same bound holds
with exponent zero by the uniform Stirling formula. For
$n\ge C(1+|t|)^2$, the rational quotient estimates above hold
with constants bounded by powers of $1+|t|$. This follows by
expanding the rational functions at infinity, since all
their poles in $n$ are $O(1+|t|)$.
The recurrence for $V_b$ then gives
$|\Delta^b u_n|\le C_b(1+|t|)^{C_b}
 (n+1)^{C-b}\exp(\pi c_j|t|)$.
Taking $b>C+2$ bounds the continued sums by a polynomial in
$|t|$ times $\exp(\pi c_j|t|)$, after separately summing the
finitely many smaller indices. The nonalternating left series
and $S_3$ have geometric factors and polynomial bounds.
Here and in these bounds constants may be increased finitely
many times.

Let $t_j(x)$ be the trigonometric term in (WZ$j$).
The local pole calculations of \cite[Lemmas 3.1--3.4 and the
proofs of Identities 1--4]{Guillera2013} show that
\begin{align}
 D_1-t_1,\quad D_2-t_2,\quad
 (D_3-t_3)/\cos\pi x,\quad
 (D_4-t_4)\cos\pi x
\end{align}
have removable singularities at $x=1/2$. There are no other
possible poles in $0\le\RE x<1$. All four functions are entire
and periodic of period one. The preceding estimates bound each
by a polynomial times $e^{3\pi |t|/2}$, since the third is
divided by $\cos\pi x$ and the fourth is multiplied by it.
For an entire periodic function with such a bound the Fourier
coefficient of every nonzero frequency is zero by moving the
horizontal integration line to $i\infty$ or $-i\infty$.
This is the argument of \cite[Theorem 2.3]{Guillera2013}.
At zero all four differences vanish by the corresponding
Ramanujan series (the last is understood as an Abel limit).
They are therefore identically zero, as required.
\end{proof}

For $M\ge1$ and $r\ge1$, using the convergent multiple polylogarithm
\begin{align}\Li_{a_1,\ldots,a_d}(z_1,\ldots,z_d)\colonequals \sum_{n_1>\cdots>n_d>0}\prod_{j=1}^d \frac{z_j^{n_j}}{n_j^{a_j}},\end{align}
we define
\begin{align}
\mathfrak Z_r(M)&\colonequals\Span_{\mathbb Q}\left\{\Li_{a_1,\dots,a_n}(z_1,\dots,z_n)\middle|\begin{smallmatrix}a_j\in\mathbb Z_{>0},\ z_j^M=1,\\ \sum_j a_j=r,\ (a_1,z_1)\ne(1,1)\end{smallmatrix}\right\}.
\label{eq:Zk(N)}
\end{align}
We also set $\mathfrak Z_0(M)=\mathbb Q$. The identities give the following weight-graded description.
Write $G\colonequals L_{-4}(2)$, $J_n\colonequals \sum_{j=0}^{n-1}(2j+1)^{-1}$,
and put
\begin{align}
 W&=\sum_{n=0}^\infty\frac{(-1)^n J_n}{(2n+1)^2}-G\log2
 \xlongequal{\text{\cite[Theorem 1]{Au2025a}}}\frac12\I\big[\Li_{2,1}(i,1)-\Li_{2,1}(i,-1)\big]
      -G\log2 .
 \label{eq:W-harmonic}
\end{align}

\begin{theorem}\label{thm:GuilleraWZ4}
Let $c_{j,r}=[x^r]S_j(x)$. For each $r\ge3$,
$c_{j,r}\in i\mathfrak Z_{r-1}(4)$.
The fourth-order coefficients for Entries $12$, $33$, $35$
and $36$ are as in Table~\ref{tab:G-WZ4}.
\end{theorem}
\begin{proof}Both the qualitative and quantitative components of this theorem are special cases of \cite[Theorem 1]{Au2025a}.
\end{proof}

\begin{table}[ht]
\caption{Fourth-order coefficients from Guillera's WZ identities,
with $W$ as in \eqref{eq:W-harmonic}}
\label{tab:G-WZ4}
{\footnotesize
\begin{tabular}{c|c|c|l}
\hline\hline
\No & $N$ & $D$ & $a_4\in i\mathfrak Z_3(4)$\\ \hline
12 &2&$-4$&$640W+23\pi^3/4$\\ [2pt]
33 &4&$-4$&$96W+7\pi^3/12$\\ [2pt]
35 &4&$-4$&$256W+8\pi^3/3$\\ [2pt]
36 &4&$-4$&$1536W+20\pi^3$\\ \hline\hline
\end{tabular}}
\end{table}

\subsection{Cubic transfer of WZ identities\label{subsec:ctWZ}}
The following WZ construction gives an exact parameter-dependent transfer
identity for the eleven level-1 entries, including its boundary
contributions. Their arithmetic specializations at order three will be
evaluated in \S\ref{sec:CMregulator}.

\subsubsection{Cubic WZ pairs for the full Frobenius deformation}
Write $\Theta_z=z\D/\D z$. For a triple $\boldsymbol a$ of upper
parameters, let
\begin{align}
 C_{\boldsymbol a}(x)&=\frac{\prod_{a\in\boldsymbol a}(a)_x}{(1)_x^3},&
 \Phi_{\boldsymbol a}(z,x)&=\sum_{n=0}^{\infty}z^n|z|^x
 \frac{\prod_{a\in\boldsymbol a}(a)_{n+x}}{(1)_{n+x}^3},
\end{align}
initially for real $0<|z|<1$ and $x$ near zero. Denote the triples
$(1/6,1/2,5/6)$ and $(1/2,1/2,1/2)$ by $\boldsymbol a_1$ and
$\boldsymbol a_4$, respectively, and abbreviate the corresponding $C$'s
and $\Phi$'s by subscripts $1,4$. Thus the deformation of an entry with
parameters $A,B,z$ at level $N=1$ or $4$ is
$(A\Theta_z+B)\Phi_N(z,x)$.

Bailey's cubic ${}_3F_2$ transformation \cite{Bailey1929}, specialized at
its upper parameters $1/6,1/2,5/6$, reads
\begin{align}
 \Phi_1\!\left(\frac{27w^2}{(4-w)^3},0\right)
 =\sqrt{1-w/4}\,\Phi_4(w,0).
\end{align}
There is also a cubic change of variable with a simple zero at $w=0$.
The following two-branch construction retains the full displacement $x$
and its nonzero boundary contribution.

\begin{theorem}[A cubic WZ family]\label{thm:cubicWZ}
Choose one row of the following array:
\begin{align}
\begin{array}{c|rrrr|c}
 &m&\sigma&c&\mu&q(w)\\ \hline
 +&2&1/4&27/64&1&27w^2/(4-w)^3\\ [2pt]
 -&1&4&-27&8&-27w/(1-4w)^3
\end{array}
\end{align}
Set $h(w)=\sqrt{1-\sigma w}$, with the positive root for real
$w<1/\sigma$, and set
\begin{align}
 p_k(x)&=\frac{(1/6+x)_k(1/2+x)_k(5/6+x)_k}{(1+x)_k^3},&
 b_n(x)&=\frac{(1/2+mx)_n^3}{(1+mx)_n^3},\\
 T(n,k;x)&=c^kp_k(x)\sigma^{n-mk}
 \frac{(1/2+3x+3k)_{n-mk}}{(n-mk)!},&
 U(n,k;x)&=m^3T(n,k;x)+\mu T(n-1,k;x).
\end{align}
Here $T(n,k;x)=0$ for $n<mk$ or $k<0$. The functions
\begin{align}
 \mathcal F(n,k;x)&=\frac{T(n,k;x)}{b_n(x)},\\
 \mathcal G(n,k;x)&=-\frac{(k+x)^3U(n+1,k;x)}{(n+1+mx)^3b_{n+1}(x)}
\end{align}
form a WZ pair, in the convention
\begin{align}
 \mathcal F(n+1,k;x)-\mathcal F(n,k;x)
 =\mathcal G(n,k+1;x)-\mathcal G(n,k;x).
 \label{eq:cubicWZpair}
\end{align}
The identity holds for non-negative integers $n,k$ and complex $x$ in a
neighborhood of zero. Furthermore, put
\begin{align}
 s_j(x)&=[w^j](m^3+\mu w)(1-\sigma w)^{-1/2-3x},\\
 d_j(x)&=\frac{s_j(x)}{(j+mx)^3b_j(x)}\quad(j\geq1),\qquad
 P(x)=\frac{C_1(x)|c|^x}{C_4(mx)}.
\end{align}
Then, for real nonzero $w$ with $|w|<1$, $|\sigma w|<1$ and $|q(w)|<1$,
on the indicated branches,
\begin{align}
 \frac{\Phi_1(q(w),x)}{h(w)}
 ={}&P(x)\Phi_4(w,mx)
 +x^3C_1(x)|c|^x|w|^{mx}
 \sum_{n=1}^{\infty}b_n(x)w^n\sum_{j=1}^n d_j(x).
 \label{eq:cubic-transfer-all}
\end{align}
\end{theorem}

\begin{proof}
For $N=1,4$ define the Picard--Fuchs operator
\begin{align}
 \mathscr L_N=\Theta_z^3-z\prod_{a\in\boldsymbol a_N}(\Theta_z+a).
\end{align}
The coefficient recurrence gives
$\mathscr L_N\Phi_N(z,x)=x^3C_N(x)|z|^x$. Under either of the
changes of variable in the theorem, there is an operator identity
\begin{align}
 \mathscr L_1\big[h(w)v(w)\big]
 =\frac{h(w)}{m^3+\mu w}\mathscr L_4 v(w),
 \label{eq:cubic-operator}
\end{align}
where $\mathscr L_1$ on the left is expressed in $w$ using $z=q(w)$
and $\mathscr L_4$ on the right is expressed with $z=w$.
For verification, in the two cases, respectively, substitute
\begin{align}
 \Theta_{q(w)}&=\frac{4-w}{8+w}\Theta_w,&
 1-q(w)&=\frac{(1-w)(8+w)^2}{(4-w)^3},\\
 \Theta_{q(w)}&=\frac{1-4w}{1+8w}\Theta_w,&
 1-q(w)&=\frac{(1-w)(1+8w)^2}{(1-4w)^3}
\end{align}
into $\mathscr L_1$, and use $\Theta_w h/h=-\sigma w/(2(1-\sigma w))$.
Expansion with the product rule gives
\begin{align}
 \frac{h(w)}{m^3+\mu w}\left((1-w)\Theta_w^3v
 -\frac{3w}{2}\Theta_w^2v-\frac{3w}{4}\Theta_wv-\frac{w}{8}v\right),
\end{align}
which is the right side of \eqref{eq:cubic-operator}.
In particular, taking the analytic solution at zero gives both
undeformed cubic transformations, including the negative-argument branch.

For a direct proof of the WZ relation, write the normalized series as
\begin{align}
 \frac{\Phi_1(q(w),x)}{h(w)C_1(x)|c|^x|w|^{mx}}
 =\sum_{k\geq0} c^kp_k(x)w^{mk}(1-\sigma w)^{-1/2-3x-3k}.
\end{align}
The Taylor coefficient of degree $n$ in the $k$th summand is $T(n,k;x)$. Applying
\eqref{eq:cubic-operator} to this term, and using the recurrence
\begin{align}
 p_{k+1}(x)(k+1+x)^3=p_k(x)
 (k+1/6+x)(k+1/2+x)(k+5/6+x),
\end{align}
gives, for $n\geq1$,
\begin{align}
 \begin{split}&
(n+mx)^3T(n,k;x)-(n+mx-1/2)^3T(n-1,k;x)\\
 ={}&(k+x)^3U(n,k;x)-(k+1+x)^3U(n,k+1;x).
\end{split}
\end{align}
Dividing by $(n+mx)^3b_n(x)=(n+mx-1/2)^3b_{n-1}(x)$ proves
\eqref{eq:cubicWZpair}. Both functions are hypergeometric in $n,k$
on their support, since $T$ is a single hypergeometric term and
$U/T=m^3+\mu(n-mk)/[\sigma(n-mk-1/2+3x+3k)]$ there.
The zero convention gives the identity on the boundary of the support
as well.

Summing over $k\geq0$ (a finite sum) gives
\begin{align}
 \sum_{k\geq0}\frac{T(n,k;x)}{b_n(x)}
 -\sum_{k\geq0}\frac{T(n-1,k;x)}{b_{n-1}(x)}=x^3d_n(x).
\end{align}
The initial value at $n=0$ is $1$. A further summation over $n$ gives
$\sum_kT(n,k;x)=b_n(x)(1+x^3\sum_{j=1}^n d_j(x))$,
which proves \eqref{eq:cubic-transfer-all} near $w=0$.
The gamma quotient estimates give $b_n(x)=O(n^{-3/2})$ uniformly for
$x$ in a sufficiently small closed disc, and
$d_j(x)=O(\sigma^j j^M)$ there for a fixed $M$.
Consequently the right side converges locally normally where
$|w|<\min(1,1/\sigma)$, and the identity extends along the real
segments in the statement (complex analytic continuation can also be
used with specified logarithm branches).
\end{proof}

The gamma multiplication formulae give explicit factors for the two
branches:
\begin{align}
 P_+(x)&=\frac{\Gamma(1+6x)\Gamma(1+2x)^6}
 {\Gamma(1+3x)\Gamma(1+x)^3\Gamma(1+4x)^3},\\
 P_-(x)&=\frac{\Gamma(1+6x)\Gamma(1+x)^3}
 {\Gamma(1+3x)\Gamma(1+2x)^3}.
\end{align}
In particular, $P_+(x)=1-14\zeta(3)x^3+O(x^4)$ and
$P_-(x)=1+3\pi^2x^2/2-56\zeta(3)x^3+O(x^4)$.
This exhibits explicitly the cubic boundary term that a specialization
of a homogeneous hypergeometric transformation would miss.

\begin{corollary}[A gamma-product evaluation]\label{cor:cubic-gamma}
For the $+$ branch and $x$ in a neighborhood of zero,
\begin{align}
 \sum_{j=1}^\infty d_j(x)
 =\frac{P_+(x)^{-1}-1}{x^3}.
 \label{eq:cubic-gamma}
\end{align}
The right side is interpreted by its removable value at $x=0$.
In particular,
\begin{align}
 \sum_{j=1}^\infty\frac{(3j-1)4^j}
 {(2j-1)j^3\binom{2j}{j}^2}=\frac74\zeta(3).
 \label{eq:cubic-zeta3}
\end{align}
\end{corollary}
\begin{proof}
For the $+$ branch $d_j(x)=O(4^{-j}j^M)$, locally uniformly in $x$.
Write $K(x)=1+x^3\sum_{j\geq1}d_j(x)$ in the coefficient formula of
Theorem \ref{thm:cubicWZ}. Subtracting $P_+(x)K(x)\Phi_4(w,2x)$
yields a series whose coefficients after removal of $|w|^{2x}$ decay
geometrically. This difference therefore has bounded derivative as
$w\to1^-$.

For real $x$ near zero, remove the factor $z^n|z|^x$ from each
summand of $\Phi_N(z,x)$. The resulting term is asymptotic to
$n^{-3/2}/\prod_{a\in\boldsymbol a_N}\Gamma(a)$. The Abelian limit
for $\sum_{n=1}^{\infty}n^{-1/2}w^n$ therefore gives
\begin{align}
 \lim_{z\to1^-}\sqrt{1-z}\frac{\D}{\D z}\Phi_4(z,2x)=\frac1\pi,
 \qquad
 \lim_{z\to1^-}\sqrt{1-z}\frac{\D}{\D z}\Phi_1(z,x)=\frac1{2\pi}.
\end{align}
The first limit uses $\Gamma(1/2)^3=\pi^{3/2}$, the second uses
$\Gamma(1/6)\Gamma(5/6)=2\pi$.
For the $+$ change of variable, $q(1)=1$, $q'(1)=3$ and
$h(1)=\sqrt3/2$. Thus the limit of $\sqrt{1-w}$ times the derivative
of $\Phi_1(q(w),x)/h(w)$ is also $1/\pi$.
Comparing the two limits yields $P_+(x)K(x)=1$.
Analyticity extends the equality to complex $x$ near zero.
At $x=0$, $d_j(0)=8(3j-1)4^j/[(2j-1)j^3\binom{2j}{j}^2]$,
and the gamma expansion yields \eqref{eq:cubic-zeta3}.
\end{proof}

Combining \eqref{eq:cubic-gamma} with \eqref{eq:cubic-transfer-all}
also gives the all-order tail formula, for the $+$ branch,
\begin{align}
 \frac{\Phi_1(q(w),x)}{h(w)}
 ={}&\Phi_4(w,2x)-x^3 C_1(x)|c|^x|w|^{2x}
 \sum_{n=0}^{\infty}b_n(x)w^n\sum_{j>n}d_j(x).
 \label{eq:cubic-positive-tail}
\end{align}
After removal of the fractional power of $w$, the residual series
here converges normally on compact subsets of $|w|<4$ for $x$ near zero.

\subsubsection{Exact residual series for third-order deformations at level $N=1$}
The WZ family applies to all eleven level-1 entries. For negative
$q$, there is a unique $w\in(0,1/4)$ satisfying $q=-27w/(1-4w)^3$,
since the latter function decreases from $0$ to $-\infty$. In fact,
for the seven negative arguments in Table \ref{tab:Rama36}, $w\leq1/64$.
For positive arguments of Entries $8$--$11$, the $+$ branch gives
$w=-1,1/4,-1/8,1/64$, respectively.
Define the absolutely convergent residuals
\begin{align}
 R_+(w)&=8\sum_{n=0}^{\infty}\frac{\binom{2n}{n}^3w^n}{64^n}
     \sum_{j=n+1}^\infty\frac{(3j-1)4^j}
      {(2j-1)j^3\binom{2j}{j}^2},&
 R_-(w)&=\sum_{n=1}^{\infty}\frac{\binom{2n}{n}^3w^n}{64^n}
     \sum_{j=1}^n\frac{(6j-1)64^j}
      {(2j-1)j^3\binom{2j}{j}^2}.
\end{align}
The first has radius of convergence at least $4$, the second at least
$1/4$, by Stirling's formula. From \eqref{eq:cubic-transfer-all} and
\eqref{eq:cubic-gamma}, coefficient extraction gives
\begin{align}
 [x^3]\frac{\Phi_1(q(w),x)}{h(w)}
 &=8[x^3]\Phi_4(w,x)-R_+(w) ,\label{eq:cubic-positive-third}\\
 [x^3]\frac{\Phi_1(q(w),x)}{h(w)}
 &=[x^3]\Phi_4(w,x)+\frac{3\pi^2}{2}[x]\Phi_4(w,x) -56\zeta(3)\Phi_4(w,0)+R_-(w).
 \label{eq:cubic-negative-third}
\end{align}
At $w=-1$, \eqref{eq:cubic-positive-third} and its Euler derivative
are interpreted by analytic continuation (or radial Abel limits).
The residual series and its derivative are absolutely convergent there.

The negative-branch residual also has a boundary evaluation at
$w=1/4$, even though the corresponding level-1 argument tends to
$-\infty$.
\begin{corollary}\label{cor:cubic-negative-boundary}
With $R_-$ as above,
\begin{align}
 \left.(6\Theta_w+1)R_-(w)\right|_{w=1/4}
 =\frac{224}{\pi}\zeta(3)-64L_{-4}(2).
 \label{eq:cubic-negative-boundary}
\end{align}
\end{corollary}
\begin{proof}
The connection formula at infinity for the generalized
hypergeometric function $\phantom{}_4F_3$
[see \eqref{eq:defn_pFq}] applies to
\begin{align}
 \Phi_1(q,x)=C_1(x)|q|^x\,
 {}_4F_3\left(\begin{matrix}
  1,1/6+x,1/2+x,5/6+x\\
  1+x,1+x,1+x
 \end{matrix}\middle|q\right).
\end{align}
Take $q=-27w/(1-4w)^3$ with $w\to1/4^-$.
For $a\in\boldsymbol a_1$, the coefficient of $|q|^{-a}$
in the expansion of $\Phi_1(q,x)$ at negative infinity is
\begin{align}
 M_a(x)=
 \frac{\Gamma(a+x)\Gamma(1-a-x)
 \prod_{a'\in\boldsymbol a_1\setminus\{a\}}\Gamma(a'-a)}
 {\Gamma(1-a)^3\prod_{a'\in\boldsymbol a_1}\Gamma(a')}.
\end{align}
In particular $M_{1/2}(x)=-\sqrt3/(\pi\cos\pi x)$ by the
reflection formula. For real $x$ near zero the quotient
$\Phi_1(q(w),x)/\sqrt{1-4w}$ therefore has the expansion
\begin{align}
 &M_{1/6}(x)27^{-1/6}w^{-1/6}  +M_{1/2}(x)27^{-1/2}w^{-1/2}(1-4w)
       +O((1-4w)^2).
\end{align}
The expansion is differentiable, with the derivative of the
remainder of order $O(1-4w)$: the further exponents of $1-4w$
are $2$ and $5/2-3x$, and their connection series are analytic
in $q^{-1}$. The operator $6\Theta_w+1$ kills the first term,
so its boundary value on the quotient is $4/(\pi\cos\pi x)$.

The transfer formula \eqref{eq:cubic-transfer-all} extends by analytic
continuation along $0<w<1/4$. Its residual series and first Euler
derivative converge normally up to $w=1/4$ for $x$ near zero:
indeed $d_j(x)=O(4^j j^{-2+3\RE x})$ and $b_n(x)=O(n^{-3/2})$,
uniformly on a sufficiently small disc. The same is thus true
of \eqref{eq:cubic-negative-third}. Extract the third coefficient
after applying $6\Theta_w+1$ at $w=1/4$. The third coefficient of
$4/(\pi\cos\pi x)$ is zero. For the level-four term use Entry~35,
whose zeroth, first, and third coefficients are $4/\pi$, $0$,
and $64L_{-4}(2)$. Equation \eqref{eq:cubic-negative-boundary} follows.
\end{proof}

For application of $A\Theta_q+B$, set
\begin{align}
 \mathscr D_+&=\frac{A(4-w)}{8+w}\Theta_w+B-\frac{Aw}{2(8+w)},\\
 \mathscr D_-&=\frac{A(1-4w)}{1+8w}\Theta_w+B-\frac{2Aw}{1+8w}.
\end{align}
The chain rule gives $(A\Theta_q+B)(h v)=h\mathscr D_{\pm}v$.
For the four positive entries, $h\mathscr D_+$ is exactly $K$ times
the level-four operator with the indicated entry number:
\begin{align}
\begin{array}{c|c|c|c}
 \text{level-1 entry}&w&\text{level-4 entry}&K\\ \hline
 8&-1&33&5\sqrt5/2\\
 9&1/4&35&5\sqrt{15}/24\\
 10&-1/8&34&11\sqrt{66}/16\\
 11&1/64&36&85\sqrt{255}/864
\end{array}
\end{align}
Consequently the four $a_3$ evaluations in these rows
are respectively equivalent to the following statements, where
$\Theta=\Theta_w$:
{\allowdisplaybreaks
\begin{align}
 \left.(4\Theta+1)R_+(w)\right|_{w=-1}
 &=128L_{-4}(2)-40\sqrt5L_{-20}(2),\\
 \left.(6\Theta+1)R_+(w)\right|_{w=1/4}
 &=512L_{-4}(2)-90\sqrt{15}L_{-15}(2),\\
 \left.(6\Theta+1)R_+(w)\right|_{w=-1/8}
 &=512L_{-8}(2)-66\sqrt{66}L_{-132}(2),\\
 \left.(42\Theta+5)R_+(w)\right|_{w=1/64}
 &=8192L_{-4}(2)-340\sqrt{255}L_{-255}(2).
\end{align}
}Indeed, the third coefficients of Entries $33,35,34,36$ are,
respectively, $16L_{-4}(2)$, $64L_{-4}(2)$, $64L_{-8}(2)$ and
$1024L_{-4}(2)$. The factors $K$ and the normalization in
\eqref{eq:GuilleraTaylor} give the displayed right-hand sides.
Theorem~\ref{thm:CMvalues} proves these four equalities.

For Entry $1$, the negative branch gives $w=1/64$ and
$h\mathscr D_-=(5\sqrt{15}/16)(42\Theta_w+5)$.
Using the proved coefficients of Entry $36$ in
\eqref{eq:cubic-negative-third}, the equality $a_3=1/2$ is equivalent
to
\begin{align}
 \left.(42\Theta+5)R_-(w)\right|_{w=1/64}
 =120\sqrt{15}L_{-15}(2)-1024L_{-4}(2)+\frac{896\zeta(3)}{\pi}.
\end{align}
This residual evaluation follows from Theorem~\ref{thm:CMvalues}.

For Entry $7$, put $u$ equal to the unique positive root of
$4u^3+160080u-1=0$ and $w_7=u^3$. Then
$q(w_7)=-1728/640320^3$. Let $A=545140134$ and $B=13591409$ in
$\mathscr D_-$ above. The equality $a_3=1/1156$ is equivalent to
\begin{align}
 \begin{split}
&\left.\sqrt{1-4w}\,\mathscr D_-\left(
 [x^3]\Phi_4(w,x)+\frac{3\pi^2}{2}[x]\Phi_4(w,x)
 -56\zeta(3)\Phi_4(w,0)+R_-(w)\right)\right|_{w=w_7}\\
 ={}&\frac{85461397344000}{289}L_{-40020}(2).
\end{split}
\end{align}
The special-value evaluation is proved in Theorem~\ref{thm:CMvalues}.

For all seven negative arguments one can eliminate the remaining
level-four Frobenius coefficients in terms of the classical Epstein
zeta function. To see this, write $\tau=(1+i\sqrt{d})/2$,
$z'=i\sqrt{d}/2$, $y=\I z'$ and $a=\alpha_4(z')$;
here $d=7,11,19,27,43,67,163$. In the usual notation
$\lambda(\tau)=\alpha_4(\tau/2)$ for the modular lambda function,
put $b=\lambda(2\tau)=a/(a-1)$. The duplication formula
$\lambda(\tau)=4\sqrt b/(1+\sqrt b)^2$ together with
\eqref{eq:Klein_j} gives the branch-independent identity
\begin{align}
 j(\tau)=\frac{16(1+14b+b^2)^3}{b(1-b)^4}
 =-\frac{64(1-4w)^3}{w},\qquad w=4a(1-a).
\end{align}
Thus $w$ is exactly the argument for the negative cubic branch.
It lies in $(0,1/64]$ for these seven rows.

At such $w$, the operator $h\mathscr D_-$ is proportional to the
canonical level-four operator from Theorem \ref{thm:N234a0a2a3}(a).
Indeed both annihilate $[x]\Phi_4(w,x)$ after evaluation at $w$:
for the former use \eqref{eq:cubic-transfer-all} to first order,
where $P_-'(0)=0$, and the vanishing first coefficient of the
original level-1 series; for the latter use \eqref{eq:f'_sum}
with the purely imaginary $z'$. The value $[x]\Phi_4(w,x)$ is
strictly negative, since each summand in its defining series is
a positive multiple of
$\log w+3\psi^{(0)}(n+1/2)-3\psi^{(0)}(n+1)<0$.
Consequently the linear condition determines the ratio of the
two coefficients of the operator. Write $T_0=a_0|D|^{3/2}/\pi$
for the original zeroth coefficient. The canonical operator has
zeroth coefficient $1/(\pi y)$ by \eqref{eq:f_sum}, so the
proportionality factor is $\pi yT_0$.
By \eqref{eq:Ref'''_sum} and \eqref{eq:cubic-negative-third}, the
original third coefficient therefore equals
\begin{align}\begin{split}
&
 [x^3](A\Theta_q+B)\Phi_1(q,x)\\
 ={}&T_0\left\{\frac{8\pi^3y}{45}
       [E(4z',2)-E(z',2)]-56\zeta(3)\right\} +\left.\sqrt{1-4w}\,\mathscr D_-R_-(w)\right|_{w=4a(1-a)}.
\end{split}
 \label{eq:cubic-negative-epstein}
\end{align}
In particular, Entry $7$ is reduced to the single rapidly convergent
double-series evaluation
\begin{align}
 \begin{split}
&\left.\sqrt{1-4w}\,\mathscr D_-R_-(w)\right|_{w=w_7}\\
 ={}&\frac{85461397344000}{289}L_{-40020}(2)\\{}& -\frac{16\cdot40020^{3/2}}{3\pi}
 \left\{\frac{4\pi^3\sqrt{163}}{45}
 [E(2i\sqrt{163},2)-E(i\sqrt{163}/2,2)]-56\zeta(3)\right\}.
\end{split}\end{align}
The Epstein zeta function here has precisely the normalization
in Theorem \ref{thm:N234a0a2a3}(b). The last evaluation and the analogous residual evaluations for the other rows follow from Theorem~\ref{thm:CMvalues}.

\begin{theorem}[Normalized level-1 period]\label{thm:CM-period-residual}
Let $z$ be a CM point in Table \ref{tab:N=1a0a2}, let
$q=1728/j(z)$, and let $w$ be its argument on the applicable cubic
branch. Write $T_0=(A\Theta_q+B)\Phi_1(q,0)=a_0|D|^{3/2}/\pi$ and
\begin{align}
 C_3(z)=[x^3](A\Theta_q+B)\Phi_1(q,x).
\end{align}
Let $\varrho=(1+\sqrt3i)/2$. On $\I \tau>\sqrt3/2$ choose
$\sqrt{E_4(\tau)}$ to tend to $1$ at the cusp, and put
\begin{align}
 \mathfrak P(z)=4\pi^3\operatorname{Re}\!\left[
 i\int_z^\varrho\frac{E_6(\tau)}{\sqrt{E_4(\tau)}}
 (\tau-z)(\tau-\overline z)\D \tau\right].
 \label{eq:CM-period-def}
\end{align}
Here the endpoint is approached from this half-plane. Then
$C_3(z)/T_0=\mathfrak P(z)$. In particular, if
\begin{align}
 H_-=[x^3]\Phi_4(w,x)+\frac{3\pi^2}{2}[x]\Phi_4(w,x)
       -56\zeta(3)\Phi_4(w,0),\qquad
 H_+=8[x^3]\Phi_4(w,x),
\end{align}
one has
\begin{align}
 h\mathscr D_-R_-&=T_0\mathfrak P(z)-h\mathscr D_-H_-,
  &&q<0,\label{eq:CM-period-minus}\\
 h\mathscr D_+R_+&=h\mathscr D_+H_+-T_0\mathfrak P(z),
  &&q>0.\label{eq:CM-period-plus}
\end{align}
The equality for the third coefficient is therefore
\begin{align}
 \mathfrak P(z)=a_3\pi|D|^{3/2}L_D(2).
 \label{eq:CM-period-Lvalue}
\end{align}
\end{theorem}

\begin{proof}
For clarity we derive the sign and normalization directly from the Picard--Fuchs equation. Put
$Y(\tau)=\sqrt{E_4(\tau)}$ and
$\boldsymbol a=(1/6,1/2,5/6)$. The weight-four Eisenstein series has
no zero above $\I \tau=\sqrt3/2$ and has a simple zero at $\varrho$.
In the interior of the right half of the standard modular fundamental
domain, let $q=1728/j(\tau)$ and continue the deformation using the
factor $(-q)^x$, where the logarithm is real on $q<0$ and has boundary
value $\log q-i\pi$ on $0<q<1$. Denote the resulting deformation by
$\widetilde\Phi(q,x)$ and set
$r_j(\tau)=[x^j]\widetilde\Phi(q,x)/Y(\tau)$.
The choice of branch agrees with the original deformation on the
right vertical boundary of the domain. At the cusp
$\log(-q)=2\pi i(\tau-1/2)+\log1728+O(e^{2\pi i\tau})$.

The first three homogeneous solutions of the level-1 Picard--Fuchs
equation are $Y,\tau Y,\tau^2Y$. This follows from the symmetric-square
description of the equation, or from the Legendre period ratio.
Since $1-q=E_6^2/E_4^3$ and
$\mathrm d\log q/\mathrm d\tau=2\pi iE_6/E_4$, comparison of leading
coefficients gives, for every holomorphic $u$,
\begin{align}
 L_1(Yu)=\frac{Y}{(2\pi i)^3E_6}\frac{\mathrm d^3u}{\mathrm d\tau^3}.
\end{align}
Consequently $r_1=2\pi i(\tau-1/2)$, by its cusp expansion, and
\begin{align}
 r_3'''(\tau)=(2\pi i)^3\frac{E_6(\tau)}{\sqrt{E_4(\tau)}}.
 \label{eq:cm-period-ode}
\end{align}

We now determine the polynomial of integration at $\varrho$. The
connection formula at infinity used in Corollary
\ref{cor:cubic-negative-boundary} expresses $\widetilde\Phi(q,x)$
as the sum of three terms with exponents $-a$ ($a\in\boldsymbol a$)
and a fourth term with exponent $x-1$ in $-q$. The three connection
series with exponents $-a$ are independent of $x$, and their
multipliers are
\begin{align}
 M_a(x)=M_a(0)\frac{\sin\pi a}{\sin\pi(a+x)}.
\end{align}
The multiplier of the fourth term is
$\prod_{a\in\boldsymbol a}\Gamma(a+x-1)/
 [\Gamma(x)^3\prod_{a\in\boldsymbol a}\Gamma(a)]$,
which vanishes to third order. For all three $a\in\boldsymbol a$,
\begin{align}
 [x^3]\frac{\sin\pi a}{\sin\pi(a+x)}
 =\frac{23\pi^2}{6}[x]\frac{\sin\pi a}{\sin\pi(a+x)}.
\end{align}
As $q$ has a pole of order three at $\varrho$ and $Y$ vanishes there
to order $1/2$, we obtain
\begin{align}
 r_3(\tau)-\frac{23\pi^2}{6}r_1(\tau)
   =O\big((\tau-\varrho)^{5/2}\big).
\end{align}
This estimate and its twice differentiated versions follow from the
convergent connection series in $q^{-1}$; they fix all three
integration constants in \eqref{eq:cm-period-ode}. Therefore
\begin{align}
 r_3(z)=\frac{23\pi^2}{6}r_1(z)
 +\frac{(2\pi i)^3}{2}\int_\varrho^z
      \frac{E_6(\tau)}{\sqrt{E_4(\tau)}}(z-\tau)^2\D \tau .
 \label{eq:r3-normalized}
\end{align}
The kernel is locally of order $(\tau-\varrho)^{-1/2}$,
so the indicated integrals converge at their endpoint and are
path independent in the specified half-plane.

For a row of Table \ref{tab:Rama36} write $y=\I z$. The vanishing
first coefficient of the original deformation implies
$A Y\Theta_q\tau/T_0=-iy$ at $z$, on either real boundary:
indeed the first coefficient divided by $T_0$ is $0$ on the negative
boundary and $-i\pi$ for $\widetilde\Phi$ on the positive boundary.
On the positive boundary $\widetilde\Phi=e^{-i\pi x}\Phi_1$; this
phase does not change the real part of the third coefficient after
applying $A\Theta_q+B$, since the first coefficient is zero.
Thus $C_3/T_0=\operatorname{Re}(r_3-iyr_3')$.
Inserting \eqref{eq:r3-normalized}, the term proportional to $r_1$
has zero real part. In the integral the polynomial becomes
$(z-\tau)(\overline z-\tau)$; reversing the limits changes
$(2\pi i)^3/2=-4\pi^3i$ to $4\pi^3i$.
This proves \eqref{eq:CM-period-def} with the stated sign.
The residual identities follow from
\eqref{eq:cubic-positive-third}--\eqref{eq:cubic-negative-third},
and dividing $a_0a_3|D|^3L_D(2)$ by $T_0$ proves
\eqref{eq:CM-period-Lvalue}.
\end{proof}

\begin{corollary}[Three boundary moments and a Fourier formula]
\label{cor:cm-boundary-moments}
Write $y_0=\sqrt3/2$,
$G(s)=E_6(1/2+is)/\sqrt{E_4(1/2+is)}$ for $s>y_0$, and define
$f_n$ by
\begin{align}
 \frac{E_6(\tau)}{\sqrt{E_4(\tau)}}=
 1+\sum_{n=1}^{\infty}f_n e^{2\pi in\tau}
 \qquad(\I \tau>y_0).
\end{align}
Then
\begin{align}
 \int_{y_0}^{\infty}(G(s)-1)\D s&=\frac{\sqrt3}{2},&
 \int_{y_0}^{\infty}s(G(s)-1)\D s&=\frac56,&
 \int_{y_0}^{\infty}s^2(G(s)-1)\D s
 &=\frac{\sqrt3}{8}+\frac{31\zeta(3)}{2\pi^3}.
 \label{eq:cm-moment2}
\end{align}
For every $z$ in Table \ref{tab:N=1a0a2} with $y=\I z$,
\begin{align}
 \mathfrak P(z)&=\frac{8\pi^3y^3}{3}-62\zeta(3)
 +\operatorname{Re}\sum_{n=1}^{\infty}
 \frac{f_n(1+2\pi ny)}{n^3}e^{2\pi inz}.
 \label{eq:cm-fourier-period}
\end{align}
In particular on the right vertical boundary, the same formula reads
\begin{align}
 \begin{split}\mathfrak P(1/2+iy)
 &=4\pi^3\int_{y_0}^y G(s)(y^2-s^2)\D s\\
 &=\frac{8\pi^3y^3}{3}-62\zeta(3)
 +4\pi^3\int_y^\infty(s^2-y^2)(G(s)-1)\D s.
\end{split}\label{eq:cm-tail-integral}
\end{align}
\end{corollary}
\begin{proof}
At the cusp the gamma expansion is
\begin{align}
 \log C_1(x)=-x\log1728+2\pi^2x^2-62\zeta(3)x^3+O(x^4).
\end{align}
Along $z=1/2+iy$, it follows that
\begin{align}
 r_3(z)=-\frac43\pi^3y^3-4\pi^3y-62\zeta(3)
                 +O(y^3e^{-2\pi y}),\qquad r_1(z)=-2\pi y.
\end{align}
Equation \eqref{eq:r3-normalized} yields
\begin{align}
 -\frac{r_3(z)-(23\pi^2/6)r_1(z)}{4\pi^3}
 =\int_{y_0}^y(y-s)^2G(s)\D s.
\end{align}
The expression on the left equals
$y^3/3-(11/12)y+31\zeta(3)/(2\pi^3)+o(1)$.
For $j=0,1,2$ put $J_j=\int_{y_0}^{\infty}s^j(G(s)-1)\D s$.
All are absolutely convergent by the local square-root estimate at
$y_0$ and exponential decay at infinity. Expanding the right side
gives $(y-y_0)^3/3+y^2J_0-2yJ_1+J_2+o(1)$.
Comparing the three polynomial coefficients proves the moment
evaluations. Both expressions in \eqref{eq:cm-tail-integral} now
follow by integrating along the vertical segment and using $J_0,J_2$.

Alternatively, integrating the Fourier expansion three times in
\eqref{eq:cm-period-ode} and comparing at the cusp gives
\begin{align}
 r_3(\tau)=\frac{[2\pi i(\tau-1/2)]^3}{6}
       +2\pi^2[2\pi i(\tau-1/2)]-62\zeta(3)
       +\sum_{n=1}^{\infty}\frac{f_n}{n^3}e^{2\pi in\tau}.
\end{align}
The Fourier series and its differentiated series converge locally
normally above $y_0$; use
$\operatorname{Re}(r_3-iyr_3')$ to obtain
\eqref{eq:cm-fourier-period}.
\end{proof}

\begin{proposition}[Quadratic character of the CM specialization]
\label{prop:cm-character}
For a level-1 row let $K=\mathbb Q(z)$ and
$\Delta_0=-4(\I z)^2$. Then
\begin{align}
 \mathbb Q(\sqrt D)=\mathbb Q(\sqrt{\Delta_0(1-q)}).
 \label{eq:cm-D-squareclass}
\end{align}
Moreover the rank-three Galois representation
$\operatorname{Sym}^2 H^1_{\mathrm{\acute et}}(E_q,\mathbb Q_\ell)
 \otimes\chi_{1-q}$, where
\begin{align}
 E_q:\quad Y^2=X^3-3(1-q)X-2(1-q)^2,
\end{align}
has a rank-one subrepresentation $\mathbb Q_\ell(-1)\otimes\chi_D$.
Here $\chi_u$ denotes the quadratic character of
$\mathbb Q(\sqrt u)/\mathbb Q$ (trivial for a square).
\end{proposition}
\begin{proof}
The normalized canonical Ramanujan operator has coefficients
$2\sqrt{1-q}$ and $R_{-1/6}(1-2t)$, and value $1/(\pi\I z)$.
Hence $T_0=A/[2\pi\I z\sqrt{1-q}]$.
Equating this with $a_0|D|^{3/2}/\pi$ gives
\begin{align}
 \Delta_0(1-q)=D\left(\frac{A}{a_0|D|^2}\right)^2,
\end{align}
which proves \eqref{eq:cm-D-squareclass} without numerical
recognition. The displayed curve has $j(E_q)=1728/q$ by the formula
for $j$ of a short Weierstrass equation, and thus has CM by $K$.
The trace-free CM endomorphism line in
$\operatorname{End}(H^1_{\mathrm{\acute et}}(E_q,\mathbb Q_\ell))$
transforms by $\chi_K$: the Galois action on the CM endomorphism
algebra is its action on the quadratic field, as is seen on an
invariant differential. The Weil pairing identifies the determinant
of $H^1_{\mathrm{\acute et}}$ with $\mathbb Q_\ell(-1)$.
The trace-free endomorphism representation is its symmetric square
tensored by the inverse determinant. Twisting the CM line first by
the determinant and then by $\chi_{1-q}$ yields
$\mathbb Q_\ell(-1)\otimes\chi_K\chi_{1-q}=
 \mathbb Q_\ell(-1)\otimes\chi_D$.
\end{proof}

\begin{remark}
This rank-three representation has the expected period equation:
under the change $Y\mapsto 2Y$ in the Weierstrass equation,
$g_2=12(1-q)$. The usual lattice relation for $g_2$ shows that a
squared elliptic period is a constant multiple of
$\sqrt{E_4(z)}/\sqrt{1-q}$. After the square-root twist, the three
quadratic periods are therefore proportional to $Y(z)$,
$zY(z)$ and $z^2Y(z)$ with $Y(z)=\sqrt{E_4(z)}$ as above.
The proposition concerns the homogeneous period representation;
it does not identify the regulator or extension giving the
inhomogeneous solution $r_3$.\eor
\end{remark}

\begin{remark}[The arithmetic specialization]
All the $D$ in the level-1 portion of Table \ref{tab:Rama36}
are fundamental discriminants. The functional equation for the
primitive odd quadratic Dirichlet character gives
\begin{align}
 L_D'(-1)=\frac{|D|^{3/2}}{4\pi}L_D(2).
\end{align}
Thus the equality \eqref{eq:CM-period-Lvalue} can
equivalently be written as
\begin{align}
 \frac{\mathfrak P(z)}{4\pi^2}=a_3L_D'(-1).
\end{align}
Proposition \ref{prop:cm-character} explains the quadratic character
on the right, and points to the rank-one CM component as the
appropriate component on which to seek a regulator formula.
The identification and its integral normalization are established in
Theorem~\ref{thm:CMregulator}.
For Entry~7, the square class can also be seen from
\begin{align}
 640320^3+1728=163(2^3\cdot 3^3\cdot7\cdot11\cdot19\cdot127)^2,
 \qquad 640320=2^6\cdot3\cdot5\cdot23\cdot29.
\end{align}
Hence $-163(1-q)$ has square class $-10005$, with fundamental
discriminant $-40020$. Formula \eqref{eq:cm-fourier-period} reduces
the asserted value $a_3=1/1156$ to the single exponentially
convergent identity
\begin{align}
 &\frac{\pi^3 163^{3/2}}{3}-62\zeta(3)
 +\sum_{n=1}^{\infty}
  \frac{(-1)^n f_n(1+\pi n\sqrt{163})}{n^3}e^{-\pi n\sqrt{163}}
  =\frac{\pi\,40020^{3/2}}{1156}L_{-40020}(2).
 \label{eq:CM-period-entry7}
\end{align}
This is the form of the equality used in the  evaluation
below.\eor
\end{remark}

\begin{proposition}[A square-root obstruction]
\label{prop:sqrt-E4-obstruction}
There is no holomorphic function $Y$ on the upper half-plane satisfying
$Y(\tau)^2=E_4(\tau)$. Consequently, $E_6/\sqrt{E_4}$ cannot be a
single-valued holomorphic modular form on any finite-index subgroup of
$\operatorname{SL}_2(\mathbb Z)$. The branch used in
\eqref{eq:CM-period-def} is therefore a function on the simply connected
region $\{\operatorname{Im}\tau>\sqrt3/2\}$, and its continuation across
the elliptic points has to be understood on the corresponding double cover.
\end{proposition}
\begin{proof}
The weight-four Eisenstein series has a simple zero at
$\varrho=(1+\sqrt3 i)/2$. For example, the valence formula gives total
elliptic order $1/3$ at the order-three elliptic orbit, and the local
stabilizer of order three converts this to an ordinary simple zero of the
holomorphic function $E_4(\tau)$ on the upper half-plane. Equivalently,
$E_4'(\varrho)\ne0$, which also follows from Ramanujan's differential
equation and $E_6(\varrho)\ne0$.

If $Y^2=E_4$ were holomorphic near $\varrho$, then
$\operatorname{ord}_\varrho(E_4)=2\operatorname{ord}_\varrho(Y)$ would be
even, contradicting $\operatorname{ord}_\varrho(E_4)=1$. This proves the
first assertion. A modular form on a finite-index subgroup is, in
particular, a holomorphic function on the upper half-plane, so the second
assertion follows. On the half-plane above the horizontal line
$\operatorname{Im}\tau=\sqrt3/2$ there are no zeros of $E_4$, and the
normalization $Y(\tau)\to1$ at the cusp determines a holomorphic branch.
The simple zeros at the translates of this elliptic point give the
branch points of the square-root double cover.
\end{proof}

\begin{remark}
The square-root obstruction explains why the WZ transfer alone does
not give a classical modular-symbol evaluation. The next section
constructs a regulator on the actual rank-three period system.
\eor\end{remark}

\begin{remark}
For the classical two-parameter Bailey family, one may choose the
left denominator $(1+x)_n(1+2x)_n(1)_n$ when its upper parameters
are $1/6+x,1/2+x,5/6+x$. The termwise multiplier needed for the
Frobenius denominator $(1+x)_n^3$ is precisely
\begin{align}
 \frac{(1)_n(1+2x)_n}{(1+x)_n^2}
 =1-x^2\mathsf H_n^{(2)}+2x^3\mathsf H_n^{(3)}+O(x^4),
 \qquad \mathsf H_n^{(r)}=\sum_{j=1}^n \frac1{j^{r}}.
\end{align}
Thus the two normalized series agree to first order along this
parameter direction, but the multiplier cannot be dropped at orders
$2$ and $3$. The boundary terms in the WZ construction above retain the
full deformation without such a parameter restriction. In general,
\eqref{eq:cubic-transfer-all} and \eqref{eq:cubic-gamma} also give
coefficient formulae at every higher order; a reduction of the residual
double sums to CMZVs is a separate question.
\eor\end{remark}

\section{CM special values via a toric $K3$ regulator}\label{sec:CMregulator}
Let $q(\tau)=1728/j(\tau)$, $Y(\tau)=\sqrt{E_4(\tau)}$, and
$G(\tau)=E_6(\tau)/Y(\tau)$. The branch tends to $1$ at the cusp.
Write $\varrho=(1+i\sqrt3)/2$, $P_z(\tau)=(\tau-z)(\tau-\bar z)$,
and $\Pcal(z)$ as in \eqref{eq:CM-period-def}.
For the discriminant $D$ of the imaginary quadratic field in the next theorem (which forms the theme of this section), the functional equation gives
\begin{align}
 a(z):=\frac{\Pcal(z)}{\pi|D|^{3/2}L_D(2)}
     =\frac{\Pcal(z)}{4\pi^2 L_D'(-1)}.
\end{align}
All higher Chow groups in the construction have integral coefficients
unless otherwise specified. \begin{theorem}\label{thm:CMregulator}
Suppose $z$ is a CM point with $\I z>\sqrt3/2$,
$z+\bar z,z\bar z\in\Z$, and $q=q(z)\in\Q\setminus\{0,1\}$.
Let $F=\Q\big(\sqrt{(z-\bar z)^2(1-q)}\big)$ be an imaginary quadratic field with a
fundamental discriminant $D$. There exists
$\kappa_z\in\CH^2(F,3)$ whose weight-2 real regulator, in units of
$2\pi i$, is, up to the overall sign convention for the regulator,
\begin{align}
\mathcal R_F(\kappa_z)=-\frac{12}{\pi^2}\Pcal(z)
                       =-48a(z)L_D'(-1).
\end{align}
In particular, if $M_D=|K_2(\mathcal O_F)|$, then
\begin{align}
\boxed{\quad 48M_D a(z)\in\Z.\quad}
\end{align}
\end{theorem}

\subsection{A toric symbol and its trace}
Let
\begin{align}
\phi(X_1,X_2,X_3)=X_1+X_2+X_3+X_1^{-1}X_2^{-1}X_3^{-3}.
\end{align}
Consider the toric $K3$ pencil $1-t\phi=0$ over
$t\ne0,\ 1728t^6\ne1$, compactified in a smooth projective crepant
toric refinement. The Newton polytope has vertices
$e_1,e_2,e_3,(-1,-1,-3)$. The inward or outward signs of the supporting
normals can be chosen so that their primitive integral representatives
are
\begin{align}
(1,1,1),\quad(-5,1,1),\quad(1,-5,1),\quad(1,1,-1).
\end{align}
Each supporting hyperplane is at lattice distance one from the origin.
Consequently the polytope is reflexive. A maximal triangulation of the
dual boundary yields a smooth toric refinement in dimension three.
Every face polynomial is nondegenerate, since its vertex differences
are linearly independent. On the open torus a singular member requires
$X_1=X_2=W$, $X_3=3W$, where
$W=X_1^{-1}X_2^{-1}X_3^{-3}$, hence $W^6=1/27$ and
$1728t^6=1$. Thus the chosen family is smooth away from the stated
parameters. The toric compactifications are smooth $K3$ surfaces.

\begin{lemma}\label{lem:symbol}
The torus symbol $6\{X_1,X_2,X_3\}$ admits an integral extension to
the higher Chow group $\CH^3(\mathcal X_-,3)$ of the total toric
family over the affine parameter $\lambda=1/t$. In particular it
restricts to the smooth pencil.
\end{lemma}
\begin{proof}
Use the stratification by toric orbits. The total space over the affine
$\lambda$-line is smooth. On the open torus it is the graph of
$\phi$, and on boundary orbits smoothness follows from the nondegeneracy
of the face polynomials. In a unimodular local toric
coordinate system at a boundary component the tame residue of the
coordinate symbol is, up to sign and $2$-torsion, the symbol of the two
basis characters on the orbit. On a facet stratum, after dividing the
three monomials of the face polynomial by one of them, the equation is
$1+U+V=0$. Steinberg's relation applied to $-U,-V$ shows that
$2\{U,V\}=0$. The difference vectors defining $U,V$ have lattice index
$1,1,1,3$ on the four facets, respectively. This follows by taking the
gcd of the components of their cross products. Hence six times the
residue vanishes. On an orbit corresponding to an edge, the edge
difference is primitive and its character has value $-1$, so the
residue is killed by two. Strata over vertices have empty intersection
with the hypersurface.

More precisely, the open strata of boundary divisors are products of
the fixed smooth face strata with the parameter base. The residue
calculation is pulled back from the face stratum, where the
weight-2 higher Chow group in degree two injects into Milnor $K_2$ of
the function field (localization for a smooth curve and
$\CH^1(k,2)=0$ for a field $k$). It therefore proves vanishing in
the integral Chow group, not only after tensoring with $\Q$.
Remove the strata of codimension at least two and use the localization
sequence for the remaining disjoint smooth divisors. It yields an
extension of the symbol on that open total space. Restoring the
codimension-two strata introduces only the group $\CH^1(-,2)$ of
smooth zero-dimensional face strata pulled back to the base, and
restoring any codimension-three strata only $\CH^0(-,2)$.
Both vanish. For a regular scheme $H^0(-,\Z(1))=0$, and
$\CH^0(-,2)=0$. Equivalently this is the integral localization
argument underlying the $n=3$ case of \cite[Sect.~3.2]{DK}.
\end{proof}

Write $q=1728t^6$. By the torus translation $x=tX_1$, $y=tX_2$,
$u=tX_3$, the pencil descends to
\begin{equation}\label{eq:surface}
S_q:\quad xy u^3(1-x-y-u)=q/1728.
\end{equation}
Indeed the translation extends to the toric ambient space. Over
$t\ne0$ the descended family pulls back to the original one. Denote
the smooth compactified family over $B=\mathbb P^1\setminus\{0,1,\infty\}$
by $\mathcal S\to B$. Push the integral extension in
Lemma~\ref{lem:symbol} along the degree-six finite etale map to
$\mathcal S$. Call its trace $\mathcal X_0\in\CH^3(\mathcal S,3)$.
For each smooth fiber write $\eta_q$ for the descended relative
holomorphic two-form normalized by the toric fundamental period.
It descends because both $\bigwedge_i d\log X_i$ and $dt/t$ are
invariant under the simultaneous deck translation
$t\mapsto\zeta t$, $X_i\mapsto\zeta^{-1}X_i$.
The constant term formula is
\begin{align}
[\phi^m]_0=
\begin{cases}\frac{(6n)!}{(3n)!(n!)^3},&m=6n,\\0,&6\nmid m.
\end{cases}
\end{align}
In particular the integral toric vanishing cycle $\delta$ can be
oriented so that
\begin{equation}\label{eq:fundamental}
\int_\delta \eta_q=(2\pi i)^2\,{}_3F_2
 \left(\begin{array}{@{}c@{}}\frac16,\frac12,\frac56\\1,1\end{array}\middle|q\right)=(2\pi i)^2Y(\tau).
\end{equation}
One can obtain the integral cycle directly near $t=0$ by fixing
$|X_1|=|X_2|=1$ and taking the unique large
root in $X_3$ of the pencil, asymptotic to $t^{-1}$.
This gives a two-torus in the fiber. Take a small circle in $X_3$
around that root to form its tube. The integral of $(\bigwedge_i \D\log X_i)/(1-t\phi)$ on $|X_i|=1$ equals
up to sign its integral on this tube. Indeed the contour in $X_3$
can be moved outward past that root to infinity, where the integrand
is regular in $1/X_3$. The tube formula thus divides the constant-term
integral by exactly $2\pi i$.

The toric residue period formula and the regulator differential
formula are \cite[(4.1), Corollary 4.5]{DK}. For clarity, the latter
says that for the unscaled coordinate symbol its normal function has
covariant derivative $\eta_q\D t/t$. Accordingly, each of the six
branches in the trace contributes $6\eta_q\D t/t=\eta_q\D q/q$.
For a locally flat cycle $\gamma$, the regulator period of the trace is
therefore
\begin{equation}\label{eq:connection}
\D\big\langle\AJ(\mathcal X_{0,q}),\gamma\big\rangle
   =6\left(\int_\gamma\eta_q\right)\frac{\D q}{q}.
\end{equation}
The Abel--Jacobi period on a $K3$ surface takes values modulo
$\Q(3)=(2\pi i)^3\Q$. Its real part is unambiguous.

\subsection{The rank-three system and its CM algebraic class}
Here is the arithmetic structure of \eqref{eq:surface}.
Set $v=x/y$, $b=yu$, $X=-4(v+1)b$, $V=X(1-2u)$ and $U=X+1/3$.
Then
\begin{equation}\label{eq:elliptic}
V^2=U^3-\frac U3+
      \frac{2(1-q)-q(v+v^{-1})}{27}.
\end{equation}
Indeed $v b^2(u(1-u)-(v+1)b)=q/1728$. The indicated substitution is
birational and gives \eqref{eq:elliptic}.

The elliptic fibration in $v$ has fibers $II^*$ at $0,\infty$, an
$I_2$ at $-1$, and two $I_1$ at the two roots of
$v+v^{-1}=4/q-2$. This can be checked from the orders of the
Weierstrass coefficients at $0,\infty$ and the discriminant of
\eqref{eq:elliptic}. All the roots are separated as required since
$q\ne0,1$. The zero section and the fiber components generate the
lattice
\begin{align}
L=U_{\mathrm{hyp}}\oplus E_8(-1)^2\oplus A_1(-1),
\qquad |\det L|=2.
\end{align}
Here $U_{\mathrm{hyp}}$ is the hyperbolic plane. This lattice is
pointwise defined over the rational base. The component graphs of
$II^*$ and $I_2$, rooted at the component meeting the zero section,
have no non-trivial automorphism. It is primitive, since the square of
its saturation index must divide two. Its orthogonal complement
$\mathbb T=L^\perp_{\Q}$ in the homology local system has rank three.
Let $p_L$ denote orthogonal projection to $\mathbb T$. The adjugate
formula for the intersection matrix gives
\begin{align}
2p_L\big(H_2(S_q,\Z)\big)\subset H_2(S_q,\Z).
\end{align}

\begin{lemma}\label{lem:CMclass}
For $z$ as in Theorem~\ref{thm:CMregulator}, there is an integral flat cycle
$\gamma_z$ in $\mathbb T$ with
\begin{equation}\label{eq:polynomialperiod}
 \int_{\gamma_z(\tau)}\eta_{q(\tau)}
   =4(2\pi i)^2Y(\tau) P_z(\tau).
\end{equation}
At $\tau=z$ it is the homology class of a divisor $C_z$ on $S_q$
defined over $F$.
\end{lemma}
\begin{proof}
The integral cycle $\delta_0=2p_L\delta$ has period $2(2\pi i)^2Y$.
Continuing it along modular paths realizing
$\tau\mapsto-1/\tau$ and $\tau\mapsto-1/(\tau+1)$ gives integral
cycles $\delta_2,\delta_+$ with periods
$2(2\pi i)^2\tau^2Y$ and $2(2\pi i)^2(\tau+1)^2Y$, after changing
orientations if necessary. These paths avoid the elliptic points
and project to loops in $B$. The signs are the signs of the
square-root automorphy factor. Thus
$\delta_1=\delta_+-\delta_2-\delta_0$ has period
$4(2\pi i)^2\tau Y$. The integral combination
\begin{align}
\gamma_z=2\delta_2-(z+\bar z)\delta_1+2z\bar z\delta_0
\end{align}
has the asserted period. These periods also show that $\mathbb T$
has exactly the rank-three hypergeometric period system.
At $\tau=z$, the period of $\eta_q$ is zero and, since
$\gamma_z$ is a rational homology class, the conjugate period is zero.
By the Lefschetz $(1,1)$ theorem it is an integral divisor class.
It remains to establish its arithmetic descent.

Put $s=1-q$ and
\begin{align}
E_1: w^2=r^3-3sr+2s^2,\qquad
E_2: w^2=r^3-3s^3r+2s^5.
\end{align}
The latter is the twist of $E_1$ by $s$, and $j(E_1)=1728/q$. The curve $E_q$ in Proposition~\ref{prop:cm-character} differs from $E_1$ by the quadratic twist by $-1$, which does not change its symmetric square.
Their discriminants are $1728qs^3$ and $1728qs^9$.
The Inose equation of \cite[(2.6)]{KK}, with elliptic coefficients
$(a,b)=(-3s,2s^2)$ and $(c,d)=(-3s^3,2s^5)$, is
\begin{align}
Y_1^2=X_1^3-3acX_1+
 \frac{\Delta_1 T+864bd+\Delta_2/T}{64}.
\end{align}
Taking $X_1=9s^2 U$, $Y_1=27s^3 V$ and $T=-s^3v$ gives
\eqref{eq:elliptic} exactly. Thus the rational model, including its
quadratic twist, is fixed by this calculation.

We describe a correspondence over $\Q(q)$ from $E_1\times E_2$ to this
family. It suffices to use the intermediate $F^{(6)}$ of \cite[Sect.~2.1]{KK}. The Kummer pencil $f_2(r_2)=t_2^2 f_1(r_1)$, where $f_i$ is the
Weierstrass cubic of $E_i$, becomes a genus-one curve with a rational
point $(1:t_6^2:0)$ on setting $t_2=t_6^3$.
Its Weierstrass form is $F^{(6)}$. The base change $T=t_6^6$
maps it to the Inose surface. All these maps, including the
product-to-Kummer quotient, are defined over $\Q(q)$.
Use pullback to the common cover and pushforward to the Inose
surface, then project off $L$ (an algebraic projector with rational
coefficients since $L$ is algebraic and nondegenerate).
The resulting correspondence is nonzero on $(2,0)$ classes.
The intermediate surface is $K3$ and each generically finite map
pulls a nonzero holomorphic two-form to a generator of its
one-dimensional space of such forms. Pushforward composed with
pullback is multiplication by the degree.

The generic transcendental system of the product has rank three.
On identifying $E_2$ with $E_1$ over $\sqrt{s}$, it is the symmetric
square of $H^1(E_1)$ twisted by the quadratic character of $s$.
The other three classes of the product are the two factor classes
and the isogeny class coming from the identity of $E_1$.
The generic rank-three Hodge structure is simple. A proper rational
Hodge summand, or its orthogonal complement, would be of type $(1,1)$
and hence algebraic. The correspondence just described is therefore
an isomorphism on the rank-three rational systems. This holds also
at CM specializations. Both product and toric $K3$ are smooth proper
families over $B$, and the algebraic correspondence can be
specialized by taking the closure of its cycle over the local
discrete valuation ring. Its cohomology action is the specialization
of the flat action. The rank-three isomorphism persists.

At the CM point $E_1$ has CM by $K=\Q(z)$.
In the symmetric square the additional algebraic line is the
trace-zero CM endomorphism line, identified with a graph class in
$H^1(E_1)\otimes H^1(E_2)$ after taking out the two factor classes.
The action on the trace-zero endomorphism is the quadratic character
of $K$. This follows from the action on invariant differentials
(the derivative of an endomorphism identifies its CM scalar).
The twist isomorphism to $E_2$ contributes the character of $s$.
The line thus has character $\chi_K\chi_s=\chi_D$.
By the correspondence and the projection off $L$, this line maps
non-trivially to the one-dimensional extra algebraic line of
$\mathbb T$. The product has Picard number four, and the $K3$ Picard
number is twenty. The integral divisor class of $\gamma_z$ is
therefore invariant under $\operatorname{Gal}(\overline\Q/F)$.
The geometric Picard group of a $K3$ equals its N\'eron--Severi group.
The surface has an $F$-rational point, coming from its elliptic zero
section, so the usual Picard-to-Brauer descent obstruction for an
invariant line bundle is zero. It follows that the integral class
has a representative divisor $C_z$ over $F$.
\end{proof}

\subsection{The integration constant and the regulator identity}
Write $R_\gamma(q)=\langle\AJ(\mathcal X_{0,q}),\gamma\rangle$.
The periods on $\mathbb T$ satisfy the third-order hypergeometric
equation with upper parameters $1/6,1/2,5/6$ by
\eqref{eq:fundamental} and \eqref{eq:polynomialperiod}.
At $q=\infty$ its local basis has exponents $1/6,1/2,5/6$ in $1/q$.
In particular all period integrals of $\eta_q\D q/q$ have convergent
primitives with zero limit at infinity, and the monodromy $M_\infty$
on $\mathbb T$ has no eigenvalue one.

\begin{lemma}\label{lem:constant}
For every flat $\gamma\in\mathbb T$ on a cut neighbourhood of infinity,
\begin{align}
\RE  R_\gamma(q)=
 6\RE \int_\infty^q\left(\int_{\gamma(w)}\eta_w\right)\frac{\D w}{w}.
\end{align}
The identity continues along paths in $B$.
\end{lemma}
\begin{proof}
By \eqref{eq:connection}, the difference of the two sides is a constant,
linear real-valued functional of $\gamma$. Since the regulator
class is global modulo $\Q(3)$ and the integral on the right has
the monodromy of its zero-limit primitive, this functional is
$M_\infty$-invariant. It vanishes because $M_\infty-1$ is invertible
on $\mathbb T$. The identity then follows by continuation.
\end{proof}

For the cycle in Lemma~\ref{lem:CMclass},
$\D q/q=2\pi i E_6(\tau)/E_4(\tau)\D \tau$.
Thus Lemma~\ref{lem:constant} gives
\begin{align}
\RE  R_{\gamma_z}(q(z))
 &=24\RE \left[(2\pi i)^3
                \int_\varrho^z G(\tau)P_z(\tau)\D \tau\right]=48\Pcal(z).
\end{align}
This is the branch-dependent regulator identity. No
ordinary modular-symbol assumption on $G$ is involved.

Let $p:S_q\times_{\Q}F\longrightarrow\operatorname{Spec}F$ be the
structural map. Define the integral motivic class
\begin{align}
\kappa_z=p_*\big((\mathcal X_{0,q})_F\cdot C_z\big)\in\CH^2(F,3).
\end{align}
Compatibility of the Deligne cycle map with products and proper
pushforward gives the regulator of $\kappa_z$. Cup product with
the divisor introduces the factor $2\pi i$, and integration along
the two-dimensional fiber the factor $(2\pi i)^{-2}$. Hence its
Deligne regulator modulo $\Q(2)$ is
$R_{\gamma_z}/(2\pi i)$. Projecting onto $i\mathbb R$ and
dividing by $2\pi i$, as in the weight-2 real regulator
normalization of \cite[Theorem 2.1]{Burns}, gives
\begin{align}
\mathcal R_F(\kappa_z)
 =-\frac{\RE  R_{\gamma_z}}{4\pi^2}
 =-\frac{12}{\pi^2}\Pcal(z).
\end{align}
The sign has no bearing on the integral lattice. We detail the
comparison because an unspecified rational multiple of the regulator
would not give a denominator bound.

\begin{lemma}\label{lem:integral}
For a number field $F$, the real Deligne regulator of an integral
class of $\CH^2(F,3)$ belongs to the Beilinson regulator image of
$K_3(\mathcal O_F)$ in weight two.
\end{lemma}
\begin{proof}
Work over $F$ and denote the effective covers and slices of the
algebraic $K$-theory spectrum $\mathrm{KGL}$ by $f_j$ and $s_j$.
We use the homotopy coniveau description of the slice tower and its
cycle layers \cite[Sects.~6, 9--11]{Lev}. For a field these give
\begin{align}
 s_j\simeq\Sigma^{2j,j}H\Z,\qquad
 \pi_{n,0}s_j=\CH^j(F,n),\qquad \pi_{2,0}f_3=0 .
\end{align}
For the last vanishing one can use the coniveau model directly.
In simplicial degrees $0,1,2$ the algebraic simplices over $F$ have
no nonempty supports of codimension at least three. In higher
degrees the spectra of $K$-theory with supports are connective by
localization and devissage on the regular ambient simplex.
Their realization therefore has no homotopy in degree two.
The triangle $f_3\to f_2\to s_2$ now lifts an integral cycle class
to $\pi_{3,0}f_2$, hence gives a class in $K_3(F)$.

For precision, restrict the weight-2 component of the rational
Chern character \cite[Proposition~10.2]{NSO} to $f_2$.
It factors uniquely through $s_2$ because
$\Sigma^{4,2}H\Q$ is a two-slice, orthogonal to $f_3$ and its
shifts. The induced map $s_2\to\Sigma^{4,2}H\Q$ is rationalization
up to orientation. Indeed the unit identifies $s_0\mathbf1$ with
$s_0\mathrm{KGL}=H\Z$ (the rank on the cycle layer), and multiplication
by the Bott element twice identifies the shifted zero slice with
$s_2$. Thus a map from this slice into $\Sigma^{4,2}H\Q$ is determined
by its value on the shifted unit, since maps from $\mathbf1$ into
a zero-slice factor uniquely through $s_0\mathbf1$. This value is
one. On $\mathbb P^1\times\mathbb P^1$ the product of the two reduced
line bundle classes has degree-two Chern character equal to the
product of the two hyperplane classes. This also fixes the
normalization without choosing an abstract isomorphism of
rank-one groups.

The real cycle regulator composed with this Chern character is
the Beilinson regulator \cite[Sect.~3.2]{BF}. Here one uses the
real image of the Deligne cycle class, with divisor class
$2\pi i$ times its topological class. Finally $K_3(\mathcal O_F)\to
K_3(F)$ is surjective by localization and the vanishing of $K_2$
of finite fields. This proves the assertion.
\end{proof}

For imaginary quadratic $F$, the proven Lichtenbaum formula
\cite[Corollary~2.6 and Example~2.7]{Burns} gives the weight-2
regulator lattice at one complex embedding in units of $2\pi i$ as
\begin{align}
 \frac{L_D'(-1)}{|K_2(\mathcal O_F)|}\,\Z,
 \qquad \zeta_F'(-1)=-\frac{L_D'(-1)}{12}.
\end{align}
Together with Lemma~\ref{lem:integral} and the regulator evaluation
above, this proves Theorem~\ref{thm:CMregulator}.

\subsection{Reducing the tame kernel to 22 places}\label{sec:tate}
In the next two sections put $d=10005$, $\xi=\sqrt{-d}$,
$F=\Q(\xi)$ and $\mathcal O=\Z[\xi]$. For an integral element
$x+y\xi$ its norm is $x^2+dy^2$. Write $Nv$ for the norm of a
finite place. For a set $S$ of places let $U(S)$ denote the group
of elements of $F^\times$ with valuations zero outside $S$, and
$J(S)\subset K_2(F)$ the subgroup generated by $\{a,b\}$ with
$a,b\in U(S)$. Set $S_0=\{v:Nv\le61\}$.

\begin{proposition}\label{prop:reduce}
For this field $K_2(\mathcal O)\subset J(S_0)$.
\end{proposition}

By the theorem of Groenewegen in \cite[Theorem~2.1]{BG},
$K_2(\mathcal O)$ is contained in $J(\{v:Nv\le B_*\})$ for
\begin{align}
 B_*=32030000>4\cdot40020^{3/2}.
\end{align}
Here we identify $K_2(\mathcal O)$ with the kernel of all tame
symbols. We prove Proposition~\ref{prop:reduce} by removing places
in decreasing order of norm. These can be accomplished by finite checks,
without any assumption about zeros of
$L$-functions.

\subsubsection{A simultaneous version of Tate's criterion}
For each norm $N>61$ let $S_{<}$ and $S_{\le}$ be the sets of places
of norm $<N$ and $\le N$, respectively, and set $U=U(S_{<})$.
Call an integral ideal \emph{earlier} if all its prime divisors belong
to $S_{<}$. For each $v$ of norm $N$ choose an integral $\pi_v$ with
$(\pi_v)=v\mathfrak a$ and $\mathfrak a$ earlier. For two places
of this norm take conjugate choices and require
$\bar\pi_v-\pi_v\in U$. Put $k_v=\mathcal O/v$.
Define $H_v\subset U$ to be generated by ratios $x/y$ with
\begin{align}
 x,y\in U\cap\mathcal O,\qquad x\equiv y\pmod v,\qquad
 x=y\quad\text{or}\quad (x-y)/\pi_v\in U.
\end{align}
We call such a comparison a link. For distinct $x,y$ the last
test amounts to checking that $(x-y)/v$, as an ideal quotient, is
earlier. In particular $|x-y|<N$ suffices, since
$|x-y|^2/N<N$.

\begin{lemma}\label{lem:tate}
Suppose $W$ generates $U$. For each $v$ of norm $N$ let $C\subset U$
represent $k_v^\times$ bijectively, with $1\in C$. If some $G_v\subset U$
generating $k_v^\times$ by reduction satisfies
\begin{align}
 W\subset CH_v,\qquad CG_v\subset CH_v ,
\end{align}
then the tame symbols at norm $N$ inject
$J(S_{\le})/J(S_{<})$ into $\prod_{Nv=N} k_v^\times$.
\end{lemma}
\begin{proof}
In $U/H_v$ the image of $C$ is stable under multiplication by every
element of $G_v$ and hence, by finiteness, by their inverses.
The orbit of $1$ contains a representative of every residue, so the
image of $C$ is a subgroup. It contains $W$ modulo $H_v$. Therefore
$H_v$ is exactly the kernel of reduction on $U$.

The quotient in the lemma is generated by the images of the maps
$\alpha_v:u\mapsto\{u,\pi_v\}$ on $U$. Indeed the new uniformizers
together with $U$ generate $U(S_{\le})$, the diagonal symbols
reduce by $\{a,a\}=\{a,-1\}$, and the only possible mixed term
reduces by expanding
\begin{align}
 \{\pi_v/\bar\pi_v,(\bar\pi_v-\pi_v)/\bar\pi_v\}=0.
\end{align}
For a non-trivial link, the identity $\{x/y,1-x/y\}=0$ gives
$\alpha_v(x/y)=0$ in the quotient. The tame symbol of $\alpha_v(u)$
at $v$ is the residue of $u$, and the other new tame symbol, when
present, is trivial. This proves injectivity.
\end{proof}

\subsubsection{Generators and uniformizers}
We use the 388 generators $W_0$ of $U(S_0)$ certified in
the proof of Theorem \ref{thm:bound}. For a split $p=N$ choose a root $r$ of $-d$
modulo $p$, so reduction sends $\xi$ to $r$. For $p\ge32000$
the lattice $v$ in $\C$ has covolume $\sqrt d\,p$. The planar
Hermite bound gives a nonzero $\pi_v=x+y\xi$ of norm at most
$(2/\sqrt3)\sqrt d\,p<116p<p^2$. Thus $(\pi_v)/v$ is earlier,
$y\ne0$, and $2y\xi\in U$ since $y^2\le116p/d<p$ and the prime
divisors of $2\xi$ have norm at most 29.
For $61<p<32000$ split, the program searches $1\le y\le20$,
$x\equiv-yr\bmod p$, and checks that $|\pi_v|^2/p$ and $4dy^2$
are norms supported at earlier places, with
$|\pi_v|^2\le\max(62500,116p)$. Conjugation supplies the other choice.
For an inert $p$ take $\pi_v=p$. All ramified places are in $S_0$.
Adding the earlier uniformizers to $W_0$ gives generators $W$ by
induction on the valuations. When $N\ge4000$, every $w\in W$ satisfies
$|w|\le\sqrt{116N}$.

\subsubsection{Inert places with $p\ge233$}
Here $N=p^2$. For each line $L$ over $\mathbb F_p$ in $k_v$ take
a nonzero vector $r_L$ in its inverse image in $\mathcal O$ of norm
$<116p$, again by the planar bound. This vector has nonzero reduction
and belongs to $U$. Take $r_{\mathbb F_p}=1$. Use as $C$ all $a r_L$
with $0<|a|\le(p-1)/2$ integral. Every $w\in W$ links to its
representative since
\begin{align}
 \sqrt{116}\,p+p\sqrt{116p}/2<p^2 .
\end{align}
Modulo $H_v$ the centered rational representatives form a subgroup
by the bound $p^2/4+p/2<p^2$ on the difference for a product.
Each $r_Lr_M$ links to its representative by
$116p+p\sqrt{116p}/2<p^2$. Both inequalities hold already at $233$
and persist by division by $p^2$. Hence $C$ is closed under products
modulo $H_v$ and the lemma applies with $G_v=C$.

\subsubsection{A uniform test for split primes}
For every split $p\ge4000$ the program takes, for each prime
$\ell\mid p-1$, the first integer $h\ge2$ with
$h^{(p-1)/\ell}\ne1\bmod p$, using $-1$ instead for $\ell=2$ if
$p\equiv3\bmod4$. The residues generate since their joint order
contains every full prime power of $p-1$. Set $g=\max|h|$.
The program verifies $g^2<p$. We first treat
\begin{equation}\label{eq:high}
 p\ge2000000,\qquad p>80040g.
\end{equation}

For each $t\in\mathbb F_p^\times$ choose $c_t=a/b$, where
$a\in\mathcal O$, $|a|<\sqrt p$, $1\le b\le128$ is an integer,
and $a\equiv bt\bmod v$. Indeed the 129 disks of radius $\sqrt p/2$
at $0,t,\ldots,128t$ on $\C/v$ have total area
$129\pi p/4>\sqrt d\,p$. Each disk has embedded interior since
a nonzero vector in $v$ has norm at least $p$. Two interiors overlap,
which gives the assertion. Use $c_1=1$. Clearing denominators
links each $w\in W$ to its representative because
$|bw-a|\le(128\sqrt{116}+1)\sqrt p<p$.

For a chosen generator $h$ put $H=|h|$, $R=\sqrt{2dp}$,
$T=(R\sqrt H)^{1/2}$. The lattice of pairs
$(u,v')\in\mathcal O^2$ with $u\equiv tv'\bmod v$ has real
covolume $dp$. Applying the classical Hermite constant
$\gamma_4=\sqrt2$ after a determinant-one scaling yields a nonzero
pair with $\sqrt H|u|^2+|v'|^2/\sqrt H\le R$.
For $ht$ reverse the weights and obtain $(e,f)$. Then
\begin{align}
 |u|,|f|\le (R/\sqrt H)^{1/2},\qquad
 |v'|,|e|\le T,\qquad T^2<p/2 .
\end{align}
All four coordinates are nonzero because vanishing of either
coordinate would put the other in $v$. They are in $U$.
Both $u/v'$ and $e/f$ agree modulo $H_v$ with their respective
$c_t,c_{ht}$, since each cross difference has absolute value
at most $(\sqrt p+128)T<p$. Moreover
$|huf-v'e|\le2R\sqrt H<p$. Thus $hc_t/c_{ht}\in H_v$,
as required.

\subsubsection{Finite checks for the other places}
For an integer known to be an ideal norm, the test for being earlier
checks its rational prime factors $\ell$. The requirement is $\ell<N$
at split or ramified primes and $\ell^2<N$ at inert primes. After
removing all powers of any allowed factors, a positive remainder
below $N$ suffices since it is again an ideal norm.

For split primes failing \eqref{eq:high} with $p\ge4000$, group
the primes in ranges $A_*\le p<\lfloor3A_*/2\rfloor$, starting at
$A_*=4000$ and iterating this endpoint. For
$K=14,20,27,40,54,72,90$ put $X=\lfloor K\sqrt{A_*}\rfloor$,
$Y_*=\lfloor X/101\rfloor$, and $m=1+\lfloor\sqrt{2X^2}\rfloor$.
Skip $X>120000$. Sieve the box $|x|\le X$, $|y|\le Y_*$ for
nonzero $a=x+y\xi$ supported at places of norm $<A_*$. Every
marked element satisfies $|a|<m$. Write
\begin{align}
 k=\min\left\{
 \left\lfloor\frac{p-1}{(g+1)m}\right\rfloor,
 \left\lfloor\frac{p-1-m}{1+\lfloor\sqrt{116p}\rfloor}\right\rfloor,
 \lfloor\sqrt{p-1}\rfloor\right\}.
\end{align}
Accept if $k\ge1$ and every $t\ne0$ admits an integer $1\le b\le k$
with $bt$ represented by some marked $a$ modulo $v$.
Choose $c_t=a/b$ and $c_1=1$. The two needed cross differences
are bounded by $k\sqrt{116p}+m<p$ and $(g+1)mk<p$, respectively.
One first sieves norms in each horizontal row.
The bit for $x$ is shifted by $yr$ and reduced modulo $p$, including
the negative rows by reflection. A zero bit for $t\ne0$ requires
testing $bt$ for $2\le b\le k$. Bit padding is excluded from the test.

For the remaining cases, one constructs integral
representatives. Reduce a basis of $v$ by nearest-integer Gauss
reduction, express a lift of each residue in this basis, subtract
the rounded lattice vector, and try offsets $(i,j)$ with
$|i|,|j|\le60$ in order of $(i^2+4j^2,i,j)$. Keep the first element
of $U$, with $1$ prescribed for residue $1$. At inert places choose
generators from these representatives by increasing norm, testing
the prime divisors of $N-1$ as above. At split places use rational
generators and check their support. A prime divisor is skipped if the previously selected elements
already witness its full prime power.

Let $m_C$ be the largest absolute value of these representatives.
For $N\ge4000$ use $\sqrt{116N}+m_C<N$ when it holds to check $W$.
Otherwise test all of $W$ explicitly, with an enforced limit
$N\le32000$ for this alternative. For each generator $h$, use
$(|h|+1)m_C<N$ or check all products individually. The explicit
comparison of $x$ with the representative $y$ of its residue accepts
one of the following certificates.
\begin{enumerate}
\item There is a direct link between $x$ and $y$.
\item There is an integral $u\in U$ linked to both $x$ and $y$.
\item There are linked $u,v'\in U\cap\mathcal O$ such that $xu$ and
$yv'$ are linked. Then $(xu/yv')/(u/v')=x/y$ belongs to $H_v$.
\end{enumerate}
For the second test use the same offsets as for representatives.
The third test, used only for $N\le2000$, takes both auxiliary
elements from $|x'|\le1600$, $0\le y'\le18$ in coordinates
$x'+y'\xi$. All searches must succeed or the program fails.
Square roots used for bounds are checked by the two integer
inequalities defining their floors.

\begin{proof}[Completion of the proof of Proposition~\ref{prop:reduce}]
The sieve of rational primes up to $B_*$ finds 986922 split primes
in $[4000,B_*]$.
In addition, direct comparison treats the 277 cases consisting of
split $61<p<4000$ and inert $p<233$ with $p^2>61$.
The 1194 direct checks have zero failures. Conjugation transfers the
whole test for a split prime to its second place. This exhausts
the norms above $61$ up to $B_*$. At every step an element of the
tame kernel maps to zero in the injective map of
Lemma~\ref{lem:tate}. Descending to $S_0$ proves the proposition.
\end{proof}

\begin{theorem}[A multiple of the tame kernel order]\label{thm:bound}
For $F=\Q(\sqrt{-10005})$ one has
\begin{align}
 M_{-40020}=|K_2(\mathcal O)|\ \mid\
 B_7=39052063151244823899420949626224640000.
\end{align}
\end{theorem}
\begin{proof}

The rational primes underlying $S_0$ are
\begin{align}
 \mathcal P=\{2,3,5,7,11,17,23,29,31,41,43,47,59,61\}.
\end{align}
Here $2,3,5,23,29$ ramify, $7$ is inert and the others split, giving
22 places. Write $\nu:U(S_0)\to\Z^{22}$ for the valuations and
$\Lambda$ for its image. The kernel is $\{1,-1\}$.
The 64 reduced positive forms of fundamental discriminant $-40020$
are enumerated as $(a,2b,c)$ with
\begin{align}
 ac=b^2+d,\quad -a<2b\le a\le c,\quad
 b\ge0\ \text{if }a=c,\qquad a\le\sqrt{4d/3}.
\end{align}
Each form represents at a nonzero pair $(u,v')$ in $[-30,30]^2$
an integer supported on $\mathcal P$. Indeed this is a direct loop
in the certificate. The ideal $(a,b+\xi)$ has norm $a$, and
$(au+(b+\xi)v')$ divided by this ideal has norm the represented
integer. Thus the classes of $S_0$ generate the class group by
reduction of binary quadratic forms, and $[\Z^{22}:\Lambda]=64$.

Let $W_0$ consist of $x+y\xi$ with $y\ge0$, $0<x^2+dy^2\le62500$
and norm supported on $\mathcal P$. There are 388 such elements.
The column Hermite normal form of their valuation vectors has
determinant 64. Hence they generate $U(S_0)$ since they include $-1$.
For clarity, if $m$ is the exponent of $p$ in the norm, the valuation
is $m$ at a ramified prime and $m/2$ at an inert prime. In the split
case first remove $p^t$ common to both coordinates. Of the two roots
$r$ of $-d$, the one annihilating the reduced element gives valuation
$m-t$, and the other gives $t$. If neither annihilates it, both give
$t$. Reconstructing the entire norm checks the support.

Factor $J(S_0)$ by its subgroup generated by $\{-1,u\}$ for
$u\in U(S_0)$. This subgroup has order dividing $2^{23}$, since
$U(S_0)$ has rank 22 and one torsion generator. The quotient is
an image of $\bigwedge^2\Lambda$ by bilinearity and
$\{u,u\}=\{u,-1\}$. Each triple $(x,y,z)$   gives a  relation
\begin{align}
 \nu(t)\wedge\nu(1-t),\qquad t=(x+y\xi)/z,\qquad
 t,1-t\in U(S_0)
\end{align}
by Steinberg's identity. Let $T$ be the square matrix of their rows in
the ambient exterior basis indexed by $i<j$. Exact integer arithmetic
gives
\begin{align}
 B_0=\frac{2^{23}|\det T|}{64^{21}}
 =2^{73}\cdot3^8\cdot 5^8\cdot 7^4\cdot11\cdot17^2\cdot19\cdot23^2\cdot29^2
     \cdot1777\cdot33569.
\end{align}
Indeed $[\bigwedge^2\Z^{22}:\bigwedge^2\Lambda]=64^{21}$ by
Smith normal form. The matrix has full rank, so $|J(S_0)|$ divides $ B_0$.

Finally, for $\ell<p$ in $\mathcal P$ use the rational symbols
$\{\ell,p\}$. Their tame components above $p$ are the diagonal
values $\ell^{e_p}$ with $e_p$ the ramification index, and all
components above larger primes are trivial. For increasing $p$
the orders of the subgroups generated by these diagonal values are
\begin{align}
 1,1,2,6,10,16,11,14,30,40,42,46,58,60.
\end{align}
They are checked by taking least common multiples of multiplicative
orders in $\mathbb F_p^\times$. At each step the preceding subgroup
lies in the kernel of projection above $p$. Hence the order of the
tame image is divisible by the product $I=2385555701760000$.
By Proposition~\ref{prop:reduce} its kernel on $J(S_0)$ is precisely
$K_2(\mathcal O)$. Consequently $M_{-40020}\mid B_0/I=B_7$.
\end{proof}

\label{sec:CMcertificate}

\begin{theorem}\label{thm:CMvalues}
The eleven level-1 values of $a_3$ in Table~\ref{tab:Rama36} are
\begin{align}
 \frac12,\ 4,\ 2,\ \frac13,\ 12,\ \frac1{26},\
 \frac1{1156},\ \frac12,\ \frac32,\ \frac18,\ \frac1{12},
\end{align}
in that order. In particular,
\begin{align}
 [x^3]\mathcal T_7(x)=\frac{85461397344000}{289}L_{-40020}(2).
\end{align}
\end{theorem}
\begin{proof}
Write $z=(\epsilon+i\sqrt m)/2$, let $F=\Q(\sqrt D)$ be the
field determined by Proposition~\ref{prop:cm-character}, and put
\begin{align}
 a(z)=\frac{\Pcal(z)}{\pi |D|^{3/2} L_D(2)}.
\end{align}
Theorem~\ref{thm:CM-period-residual} identifies $a(z)$ with $a_3$.
Theorem~\ref{thm:CMregulator} gives $48M_Da(z)\in\Z$.
Here $B$ is a multiple of $M_D$ computed in Theorem~\ref{thm:bound} (cf.~\cite[Sect.~7.1]{BG}).
\begin{align}
\begin{array}{c|r|r|r|c|r}
\text{\No}&\epsilon&m&D&p/r&B\\\hline
1&1&7&-15&1/2&2\\
2&1&11&-8&4&1\\
3&1&19&-24&2&1\\
4&1&27&-120&1/3&6\\
5&1&43&-15&12&2\\
6&1&67&-1320&1/26&B_6\\
7&1&163&-40020&1/1156&B_7\\
8&0&8&-20&1/2&1\\
9&0&12&-15&3/2&2\\
10&0&16&-132&1/8&4\\
11&0&28&-255&1/12&12
\end{array}
\end{align}
For each row the interval computation verifies, with rational endpoints,
$|a(z)-p/r|<10^{-70}$ and $48Bp/r\in\Z$. Furthermore
$48B|a(z)-p/r|<1/2$. The integer $48B[a(z)-p/r]$ is zero, as required.
For Entry 7, $a_0=16/3$, $D=-40020$ and
$(16/3)40020^3/1156=85461397344000/289$.
\end{proof}

\begin{corollary}
For $F=\Q(\sqrt{-10005})$,
\begin{align}
  v_{17}(|K_2(\mathcal O_F)|)=2.
\end{align}
\end{corollary}
\begin{proof}
By Theorems~\ref{thm:CMregulator} and \ref{thm:CMvalues},
$48M_{-40020}/1156$ is an integer, so $17^2\mid M_{-40020}$.
The opposite bound follows from $v_{17}(B_7)=2$.
\end{proof}

\section{Cyclotomic multiple zeta values and higher-order Frobenius deformations\label{sec:anCMZV}}

In \S\ref{subsec:CMZVexpt}, we report some empirical evidence for representations of $a_4$ by cyclotomic multiple zeta values (CMZVs) of weight 3. In \S\ref{subsec:CMZV_2_34}, we prove that all the higher-order Frobenius deformations of Entries 2 and 34 in Table \ref{tab:Rama36} can be written as CMZVs of level 8.
\subsection{CMZV characterizations of certain fourth-order Frobenius deformations\label{subsec:CMZVexpt}}
We use $\mathsf H_0=0$ and $\mathsf H_n=\sum_{m=1}^n m^{-1}$ for $n\ge1$. For a negative fundamental discriminant $D$,   the corresponding Dirichlet character satisfies\begin{align} \left(\frac{D}{n}\right)\xlongequal{\text{\cite[\S52 and \S58]{Hecke1923}}}\frac{1}{\sqrt{-D}}\sum_{m=1}^{|D|-1}\left(\frac{D}{m}\right)\sin\frac{2\pi mn}{|D|}. \label{eq:DcFourier}\end{align} Accordingly,  we have  CMZV representations for all the Dirichlet $L$-values attached thereupon:\begin{align}
L_{D}(k)\colonequals \sum_{n=1}^\infty\left( \frac{D}{n} \right)\frac{1}{n^k}=\frac{1}{\sqrt{-D}}\sum_{m=1}^{|D|-1}\left(\frac{D}{m}\right)\I\Li_k\big(e^{2\pi im/|D|}\big)\in i\sqrt{|D|}\mathfrak Z_k(|D|).
\end{align}Therefore, when $ k\in\{1,2\}$,  the $(k+1)$st-order Frobenius   deformation of Ramanujan's $\frac1\pi $-series is related to $ i\sqrt{|D|}\mathfrak Z_k(|D|)$, as attested by Entries 1--36 in Table \ref{tab:Rama36}.\footnote{With the normalization given by \eqref{eq:GuilleraTaylor}, the first-order Frobenius   deformation vanishes for every  entry in  Table \ref{tab:Rama36}. Retroactively, this fits to the relation  $ (i\sqrt{|D|}\mathfrak Z_0(|D|))\cap \mathbb R=(i\sqrt{|D|}\mathbb Q)\cap\mathbb R=\{0\}$. } Furthermore, Theorem \ref{thm:GuilleraWZ4} shows that the  $ i\sqrt{|D|}\mathfrak Z_k(|D|)=i\mathfrak Z_k(4)$ characterization remains effective for arbitrarily large $k$, insofar as Entries 12, 33, 35, and 36 are concerned.

 Writing $a_4=[x^4]\mathcal T_j(x)/(a_0|D|)$ for the indicated entry, we may perform a numerical search for possible representation of a  fourth-order Frobenius deformation in   the $ \mathbb Q$-vector space $ i\sqrt{|D|}\mathfrak Z_3(M)$, where $|D|$ divides $M$.\footnote{For each  case listed in  Table \ref{tab:a4CMZVexpt}, the CMZV level  $M$ is the least common multiple of $|D|$,   the Hecke level $N$, and every prime factor of the rational number $ |4t(1-t)|$. Some fourth-order Frobenius deformations may be characterized by CMZVs of levels $ M>12$, but we cannot capture them with currently available technology (since Au's software accompanying \cite{Au2025a} supports analytic reductions and numerical computations in $ \mathfrak Z_3(M)$ only for $ M\in\{1,2,3,4,5,6,7,8,10,12\}$). } After some rounds of trial and error, we landed on a small collection of provable CMZV evaluations of infinite series inspired by Guillera's constants $c_1$ and $c_2$ in Table \ref{tab:AuCMZV}. Their $ \mathbb Q$-linear combinations cover all the conjectural values of $a_4$ listed in Table \ref{tab:a4CMZVexpt}.

Are these conjectures about  $a_4$   tractable by  WZ pairs? We do not know for sure at this moment. Au's WZ-based approach \cite{Au2025a,Au2025b} has led  to the representations of many challenging infinite series through the $ \mathbb Q(e^{2\pi i/M})$-vector space spanned by CMZVs of weight $k$ and level $M$:\footnote{To distinguish from members of $ \mathfrak Z_k(M)$ [defined in \eqref{eq:Zk(N)}], we may refer to a member of $ \mathfrak Z_k^*(M)$ as a CMZV$^*$ of weight $k$ and level $M$.}\begin{align}
 \mathfrak Z_{k}^{*}(M){\colonequals\Span_{\mathbb Q(e^{2\pi i/M})}\left\{\Li_{a_1,\dots,a_n}(z_1,\dots,z_n)\colonequals \smash[b]{\sum\limits_{\ell_{1}>\dots>\ell_{n}>0}\prod\limits_{j=1}^n\frac{\smash[t]{z_{j}^{\ell_{j}}}}{\ell_j^{a_j}}}\middle|\begin{smallmatrix}a_1,\dots,a_n\in\mathbb Z_{>0}\\z_{1}^{M}=\dots=z_n^M=1\\\sum _{j=1}^{n}a_{j}=k\\(a_1,z_1)\neq(1,1)\end{smallmatrix} \right\}}.\label{eq:Zkstar}
\end{align}In view of \eqref{eq:DcFourier} that applies to negative fundamental discriminants, we have $ i\sqrt{|D|}\in\mathbb Q(e^{2\pi i/M})$ when $ |D|$ divides $ M$, so there are embeddings of vector spaces\begin{align}
i\sqrt{3}\mathfrak Z_3^{}(6)\subseteq\mathfrak Z_{3}^*(6),\quad  i\sqrt{2}\mathfrak Z_3^{}(8)\subseteq\mathfrak Z_{3}^*(8),\quad i\mathfrak Z_3^{}(12)\subseteq\mathfrak Z_3^*(12).
\end{align}The CMZV$^*$ levels here ($6 $, $8$, and $12$) may incur prohibitive  costs in the  search for usable WZ seeds (if eventually successful). The search may also fail due to certain limitations  in the currently available forms of WZ seeds (say, being incompatible with  tricky rates of convergence). In fact, Au \cite[p.12]{Au2025b} has singled out \begin{align}
\sum_{k=0}^\infty\frac{\big(\frac12\big)_k\big(\frac16\big)_k\big(\frac56\big)_k}{(1)_k^3}\frac{5418k+263}{(-2^{12}\cdot5^3)^{k}}=\frac{640\sqrt{15}}{3\pi }
\end{align}(corresponding to the coefficient $ a_0$ in Entry 5 of Table \ref{tab:Rama36}) as a known identity that is inaccessible to the state-of-the-art  algorithms based on WZ pairs.

For the harmonic sums used below, a direct finite Fourier
reduction gives short expressions and also proves their CMZV levels.
Write $\mu_M\colonequals e^{2\pi i/M}$, $\omega\colonequals \mu_3$ and $\theta\colonequals \mu_8$.
For a periodic sequence $c_n$ of period $M$, let
$\widehat c_r=\sum_{u=0}^{M-1}c_u\mu_M^{-ru}$.
\begin{lemma}\label{lem:periodicCMZV}
One has
\begin{align}
\sum_{n=1}^{\infty}\frac{c_n\mathsf H_{n-1}}{n^2}
 =\frac1M\sum_{r=0}^{M-1}\widehat c_r\Li_{2,1}(\mu_M^r,1).
 \label{eq:periodicCMZV}
\end{align}
If $c_n$ vanishes for even $n$, the analogous identity for
$\mathsf H_{(n-1)/2}$ is obtained by replacing
$\Li_{2,1}(\mu_M^r,1)$ on the right by
$\Li_{2,1}(\mu_M^r,1)+\Li_{2,1}(\mu_M^r,-1)$.
\end{lemma}
\begin{proof}
Expand the harmonic sum and insert the discrete Fourier
expansion of $c_n$. For the second formula use
$\mathsf H_{(n-1)/2}=2\sum_{0<j<n,\,2\mid j}j^{-1}$ for odd $n$.
All these double series converge absolutely.
\end{proof}

For convenience put
\begin{align}
 \mathcal J(v)=\I\Li_{2,1}(v,1),\qquad
 \mathcal K(v)=\I\big[\Li_{2,1}(v,1)+\Li_{2,1}(v,-1)\big].
\end{align}
Write $\chi_d(n)=\big(\frac dn\big)$ for the Kronecker symbol.
The notation in Table~\ref{tab:AuCMZV} defines five real numbers;
when the character is zero at an even index, that term is
omitted before forming the harmonic number with half-integer index.

\begin{table}[ht]
\caption{Exact cyclotomic reductions of the harmonic sums}
\label{tab:AuCMZV}
{\footnotesize
\begin{align*}
\begin{array}{l|l}
\hline\hline
\text{Series}&\text{Evaluation and CMZV inclusion}\\ \hline
U_3=\sum\limits_{n=1}^{\infty}\left(\frac{-3}{n}\right)
 \frac{\mathsf H_{n-1}}{n^2}
 &\frac{2\mathcal J(\omega)}{\sqrt3}
       \in i\sqrt3\mathfrak Z_3(3)\\ [6pt]
U_4=\sum\limits_{\substack{n\ge1\\n\text{ odd}}}
 \left(\frac{-4}{n}\right)\frac{\mathsf H_{(n-1)/2}}{n^2}
 &\mathcal K(i)\in i\mathfrak Z_3(4)\\ [6pt]
U_{12}=\sum\limits_{\substack{n\ge1\\n\text{ odd}}}
 \left(\frac{-12}{n}\right)\frac{\mathsf H_{(n-1)/2}}{n^2}
 &\frac{\mathcal K(\omega)-\mathcal K(-\omega)}{\sqrt3}
       \in i\sqrt3\mathfrak Z_3(6)\\ [6pt]
U_8=\sum\limits_{\substack{n\ge1\\n\text{ odd}}}
 \left(\frac{-8}{n}\right)\frac{\mathsf H_{(n-1)/2}}{n^2}
 &\frac{\mathcal K(\theta)+\mathcal K(\theta^3)}{\sqrt2}
       \in i\sqrt2\mathfrak Z_3(8)\\ [6pt]
V_4=\sum\limits_{n=1}^{\infty}\left(\frac{-4}{n}\right)
 \frac{\mathsf H_{n-1-\lfloor n/4\rfloor}}{n^2}
 &-3\I\sum\limits_{r=0}^2\sum\limits_{s=0}^3
     \Li_{2,1}(i\varrho^r,i^s)\in i\mathfrak Z_3(12)\\ [4pt]
\hline\hline
\end{array}
\end{align*}}
\end{table}

The first four evaluations are the lemma with the elementary
character formulae
\begin{align}
 \chi_{-3}(n)=\frac2{\sqrt3}\I\omega^n,\quad
 \chi_{-4}(n)=\I i^n,\quad
 \chi_{-12}(n)=\frac{1-(-1)^n}{2}\chi_{-3}(n),\quad
 \chi_{-8}(n)=\frac1{\sqrt2}\I(\theta^n+\theta^{3n}).
\end{align}
For the last one, $n$ is odd and
$n-1-\lfloor n/4\rfloor=\lfloor3n/4\rfloor$.
Change the larger index to $m=3n$ and the smaller one to
$j=4k$. This gives
\begin{align}
 V_4=-36\sum_{\substack{m>j>0\\3\mid m,\ 4\mid j}}
 \frac{\chi_{-4}(m)}{m^2j},
\end{align}
since $\chi_{-4}(3)=-1$. Applying the two residue-class
filters gives exactly the last row. Taking imaginary parts
of CMZVs at roots of unity introduces a factor $1/(2i)$ via
complex conjugation, which proves the asserted inclusions.

     The next table records numerical proposals. The exact reductions in Table~\ref{tab:AuCMZV}
prove the CMZV membership of the proposed right-hand sides
but do not establish equality with the Frobenius coefficients.

\begin{table}[ht]
\caption{Conjectural fourth-order coefficients
($\lambda=\log 2$) suggested by numerical experiments}
\label{tab:a4CMZVexpt}
{\footnotesize
\begin{align*}
\begin{array}{c|c|c|c|l}
\hline\hline
\text{\No}&N&D&4t(1-t)&\text{Proposed value of }a_4\\ \hline
14&2&-3&-\frac{1}{2^4\cdot3}&-864U_{12}+1440U_3-2160L_{-3}(2)\lambda
 +\frac{2845\pi^3}{72\sqrt3}\in i\sqrt{3}\mathfrak Z_3(6)\\ [5pt]
15&2&-4&-\frac{1}{2^2\cdot3^4}&256V_4-6272U_4-11776L_{-4}(2)\lambda
 +\frac{2093\pi^3}{12}\in i\mathfrak Z_3(12)\\ [5pt]
18&2&-4&\frac{2^5}{3^4}&32V_4-504U_4-912L_{-4}(2)\lambda
 +\frac{73\pi^3}{6}\in i\mathfrak Z_3(12)\\ [5pt]
19&2&-3&\frac{1}{3^2}&-288U_{12}+720U_3-720L_{-3}(2)\lambda
 +\frac{94\pi^3}{9\sqrt3}\in i\sqrt{3}\mathfrak Z_3(6)\\ [5pt]\hline
24&3&-3&-\frac{3^2}{2^4}&-72U_{12}+150U_3-180L_{-3}(2)\lambda
 +\frac{407\pi^3}{216\sqrt3}\in i\sqrt{3}\mathfrak Z_3(6)\\ [5pt]
25&3&-3&-\frac{1}{2^4}&-216U_{12}+810U_3-540L_{-3}(2)\lambda
 +\frac{69\pi^3}{8\sqrt3}\in i\sqrt{3}\mathfrak Z_3(6)\\ [5pt]
27&3&-3&-\frac1{2^{10}}&-1728U_{12}+4320U_3-4320L_{-3}(2)\lambda
 +\frac{2239\pi^3}{24\sqrt3}\in i\sqrt{3}\mathfrak Z_3(6)\\ [5pt]
30&3&-3&\frac12&-27U_{12}+\dfrac{675}{4}U_3-\dfrac{135}{2}L_{-3}(2)\lambda
 +\frac{\pi^3}{6\sqrt3}\in i\sqrt{3}\mathfrak Z_3(6)\\ [5pt]
31&3&-4&\frac{2}{3^3}&96V_4-1232U_4-2176L_{-4}(2)\lambda
 +\frac{97\pi^3}{3}\in i\mathfrak Z_3(12)\\ [5pt]\hline
34&4&-8&-\frac{1}{2^3}&-384U_8-768L_{-8}(2)\lambda
 +\frac{31\pi^3}{2\sqrt2}\in i\sqrt{2}\mathfrak Z_3(8)\\ [3pt]
\hline\hline
\end{array}
\end{align*}}
\end{table}
\subsection{An all-order cyclotomic description for Entries 2 and 34\label{subsec:CMZV_2_34}}
The transformation in Proposition \ref{prop:entry2} also permits
an all-order result for the WZ shears. We use the spaces
$\mathfrak Z_k^*(8)$ defined in \eqref{eq:Zkstar}, with
$\mathfrak Z_0^*(8)=\mathbb Q(e^{\pi i/4})$.

\begin{proposition}\label{prop:level1-cmzv}
For every non-negative rational $m$ and integer $k\geq0$,
\begin{align}
\pi[x^k]\mathcal H(x,mx)\in\mathfrak Z_k^*(8).
\label{eq:level1-cmzv}
\end{align}
In particular, this holds with $\mathcal H(x,mx)$ replaced by
$\mathcal T_2(x)$ or $\mathcal T_{34}(x)$.
\end{proposition}

\begin{proof}
Set $h=m+1$, $r=h x$, and use $\mathsf P_m$ from the proof of
Proposition \ref{prop:entry2}. By the duplication formula for
Pochhammer symbols, the hypergeometric factor in
\eqref{eq:entry2-master} has the beta-integral representation
\begin{align}
\begin{split}
&{}_3F_2\left(\begin{matrix}x,r,r\\r+1/4+x/2,r+3/4+x/2\end{matrix}\middle|1\right)\\
={}&1+\frac{1}{\mathrm B(2r,\frac12+x)}
\int_0^1 \frac{u^{2r}(1-u)^x}{u\sqrt{1-u}}
\left[{}_2F_1\left(\begin{matrix}x,r\\r+1/2\end{matrix}\middle|u^2\right)-1\right]\D u,
\end{split}\end{align}
where $\mathrm B$ is Euler's beta function. The equality first
holds for real $x>0$; the integral after the subtraction of $1$
is holomorphic near $x=0$. At $u=0$ the expression in square
brackets is $O(u^2)$, locally uniformly in $x$, and at $u=1$
the Gauss series has parametric excess $1/2-x$ and is locally
uniformly bounded. These facts also justify termwise Taylor
expansion of the integral near $x=0$.

Put $u=\sin y$, $0\leq y\leq\pi/2$, and
\begin{align}
g(y,x)={}_2F_1\left(\begin{matrix}x,hx\\hx+1/2\end{matrix}\middle|\sin^2 y\right).
\end{align}
The Gauss differential equation in this variable is
\begin{align}
\frac{\partial^2 g}{\partial y^2}
+2x(h\cot y-\tan y)\frac{\partial g}{\partial y}
-4h x^2g=0.
\end{align}
Define the column vector
\begin{align}
Y(y,x)=\begin{pmatrix}g(y,x)\\ x^{-1}\partial g(y,x)/\partial y\end{pmatrix},
\qquad Y(0,x)=\begin{pmatrix}1\\0\end{pmatrix};
\end{align}
the apparent singularity at $x=0$ is removable. It satisfies
the first-order system
\begin{align}
\D Y=x
\begin{pmatrix}
0 & \D y\\
4h\,\D y & -2h\cot y\,\D y+2\tan y\,\D y
\end{pmatrix}Y .
\label{eq:level1-epsilon-system}
\end{align}
Writing $z=e^{iy/2}$, the forms $\D y$, $\cot y\,\D y$ and
$\tan y\,\D y$ are linear combinations, over
$\mathbb Q(e^{\pi i/4})$, of
\begin{align}
\frac{\D z}{z},\qquad
\frac{\D z}{z-\xi}\quad(\xi^8=1).
\end{align}
Indeed, $\D y=2\D z/(iz)$ and
$\cot y=i(z^4+1)/(z^4-1)$,
$\tan y=(z^4-1)/(i(z^4+1))$.
Thus the successive Taylor coefficients of $Y$ are iterated
integrals in these forms based at $z=1$, of length equal to
the Taylor degree. This follows directly by collecting powers
of $x$ in \eqref{eq:level1-epsilon-system} and integrating
with the given initial value. At $y=0$ the singular matrix
entry multiplies a component which vanishes there; one may
equivalently use shuffle regularization of individual iterated
integrals.

To handle the remaining beta integral, note that
\begin{align}
u=\frac{z^4-1}{2iz^2},\qquad
1-u=-\frac{(z^2-i)^2}{2iz^2},\qquad
\frac{\D u}{u\sqrt{1-u}}
=\frac{2[(1-i)z^2+1+i]}{z^4-1}\D z .
\end{align}
The middle expression has zeros only at eighth roots of unity,
and the one-form on the right has only simple poles at fourth
roots of unity. The logarithms of $u$ and $1-u$ are therefore
iterated integrals of length one in the same alphabet, up to
constants of weight one (rational combinations of $\log 2$
and $i\pi$). For example the regularized constant of $\log u$
at $z=1$, using $z-1$ as local parameter, is $\log(-2i)$;
$\log(1-u)$ vanishes there. Branches are chosen along the arc
$z=e^{iy/2}$ for $0<y<\pi/2$, so $u\in(0,1)$.

By the shuffle product of iterated integrals, the coefficient
of $x^j$ in the integrand after removal of the beta normalization
has weight $j$, before integration in the outer variable.
Integrating the displayed rational one-form adds one to the
weight. The resulting definite integrals from $1$ to
$e^{\pi i/4}$ are in $\mathfrak Z_{j+1}^*(8)$.
To see this, deform the arc into radial paths via $0$ in the
unit disk, using tangential endpoints and the path composition
formula for iterated integrals. Each radial path, after rotation
by an eighth root of unity, has endpoints $0,1$ and the same
alphabet. Its shuffle-regularized values reduce to the
convergent multiple polylogarithms in \eqref{eq:Zkstar};
changes of tangential direction contribute powers of a rational
multiple of $i\pi$. The endpoint logarithms cancel in the
convergent combinations in the beta integral.

Finally, the prefactors are
\begin{align}
\pi \mathsf P_m(x)&=2\sqrt2\,(\tfrac12)_x^2
\frac{\Gamma(\frac12+(2m+1)x)}{\Gamma(\frac12+(2m+3)x)},\\
\frac1{\mathrm B(2r,\frac12+x)}
&=2r\,\frac{\Gamma(\frac12+2r+x)}
{\Gamma(1+2r)\Gamma(\frac12+x)}.
\end{align}
After removal of their constant factors and the single factor
$2r$ in the second line, the gamma quotients have Taylor
coefficients of degree $j$ in $\mathfrak Z_j^*(8)$.
Indeed, their logarithmic derivatives at zero involve $\log 2$
in degree one (Euler's constant cancels) and rational multiples
of $\zeta(j)$ in degrees $j\geq2$. The spaces are closed under
the weight-graded product by the shuffle and stuffle relations.
The extra degree from the outer integration is exactly balanced
by the factor $2r=2hx$. Multiplication of the expansions in
the beta-integral representation now proves
\eqref{eq:level1-cmzv}. The two table entries follow from
\eqref{eq:entry2-path}.
\end{proof}

\begin{remark}
Proposition \ref{prop:level1-cmzv} gives a level-8
characterization in weight $k$ after multiplication by $\pi$.
It does not assert the stronger inclusion of the unscaled
coefficient in weight $k-1$, which would require an additional
reduction (probably via \cite[Theorem 1]{Au2025a}).\eor
\end{remark}


\begin{thebibliography}{10}

\bibitem{Au2025a}
K.~C. Au.
\newblock Multiple zeta values, {WZ}-pairs and infinite sums computations.
\newblock {\em Ramanujan J.}, 66(1):Paper No. 3, 35 pages, 2025.

\bibitem{Au2025b}
K.~C. Au.
\newblock Wilf--{Z}eilberger seeds and non-trivial hypergeometric identities.
\newblock {\em J. Symbolic Comput.}, 130:Paper No. 102421, 34 pages, 2025.

\bibitem{Bailey1929}
W.~N. Bailey.
\newblock Transformations of generalized hypergeometric series.
\newblock {\em Proc. London Math.
Soc. (2)}, 29:495--502, 1929.

\bibitem{RN5}
B.~C. Berndt.
\newblock {\em Ramanujan's Notebooks (Part V)}.
\newblock Springer-Verlag, New York, NY, 1998.




\bibitem{BG} K. Belabas and H. Gangl.
\newblock Generators and relations for
$K_2\mathcal O_F$.
\newblock {\em K-Theory}, 31(3):195--231, 2004.

\bibitem{BF} J. I. Burgos Gil and E. Feliu.
\newblock Higher arithmetic
Chow groups.
\newblock {\em Comment. Math. Helv.} 87(3):521–587, 2012.

\bibitem{Burns} D. Burns, R. de Jeu, H. Gangl, A. D. Rahm, and
D. Yasaki.
\newblock  Hyperbolic tessellations and generators of $K_3$ for
imaginary quadratic fields.
\newblock {\em Forum Math. Sigma}, 9:Paper No. e40, 47 pp., 2021.

\bibitem{ChudnovskyChudnovsky1988}
D.~V. Chudnovsky and G.~V. Chudnovsky.
\newblock Approximations and complex multiplication according to {R}amanujan.
\newblock In {\em Ramanujan revisited ({U}rbana-{C}hampaign, {I}ll., 1987)},
  pages 375--472. Academic Press, Boston, MA, 1988.

\bibitem{CohenGuillera2021}
H.~Cohen and J.~Guillera.
\newblock Rational hypergeometric {R}amanujan identities for $ 1/\pi^c$: Survey
  and generalizations.
\newblock \url{arXiv:2101.12592v1} [math.NT], 2021.


\bibitem{DK} C. F. Doran and M. Kerr.
\newblock Algebraic $K$-theory of toric hypersurfaces.
\newblock{\em Commun. Number Theory Phys.}, 5(2):397--600, 2011.

\bibitem{GlasserZucker1980}
M.~L. Glasser and I.~J. Zucker.
\newblock Lattice sums.
\newblock In {\em Theoretical Chemistry: Advances and Perspectives}, pages
  67--139. Academic Press, New York, NY, 1980.


\bibitem{GolyshevZagier2016}
V.~V. Golyshev and D.~Zagier.
\newblock Proof of the gamma conjecture for {F}ano 3-folds of {P}icard rank
  $1$.
\newblock {\em Izv. Math.}, 80(1):24--49, 2016.
\newblock =\!= (A. V. Domrin's translation from English)
  \begin{otherlanguage*}{russian}\cyrins{В. В. Голышев, Д.
  Загир. Доказательство гамма-гипотезы для
  трехмерных многообразий Фано с решеткой
  Пикара ранга 1. \textit{Изв. РАН. Сер. Матем.},
  80(1):27--54, 2016}\end{otherlanguage*}.



\bibitem{Guillera2013}
J.~Guillera.
\newblock More hypergeometric identities related to {R}amanujan-type series.
\newblock {\em Ramanujan J.}, 32(1):5--22, 2013.


\bibitem{Guillera2025}
J.~Guillera.
\newblock Heuristic derivation of {Z}udilin's supercongruences for rational
  {R}amanujan series.
\newblock {\em Rev. Mat. Complut.}, 38(1):295--305, 2025.

\bibitem{Guillera2026}
J.~Guillera.
\newblock The {WZ} method and flawless {WZ} pairs.
\newblock {\em Bull. Aust. Math. Soc.}, 113(1):152--160, 2026.

\bibitem{GuilleraWZslides}
J.~Guillera.
\newblock Proofs of {R}amanujan series by the {WZ}-method.
\newblock Lecture slides, slide entitled From $s=1/2$ to $s=1/6$,
\url{https://sites.math.rutgers.edu/~my237/expmath/GuilleraSlides.pdf}.

\bibitem{GuilleraRogers2014}
J.~Guillera and M.~Rogers.
\newblock Ramanujan series upside-down.
\newblock {\em J. Aust. Math. Soc.}, 97(1):78--106, 2014.

\bibitem{Hecke1923}
E.~Hecke.
\newblock {\em \begin{otherlanguage*}{german}Vorlesungen \"uber die {T}heorie
  der algebraischen {Z}ahlen\end{otherlanguage*}}.
\newblock \begin{otherlanguage*}{german}Akademische
  {V}erlagsgesellschaft\end{otherlanguage*}, Leipzig, Germany, 1923.

\bibitem{KK} A. Kumar and M. Kuwata.
\newblock Elliptic $K3$ surfaces associated with the product of two elliptic curves:
Mordell--Weil lattices and their fields of definition.
\newblock {\em Nagoya Math. J.} 228:124--185, 2017.



\bibitem{Lev} M. Levine.
\newblock The homotopy coniveau tower.
\newblock {\em J. Topol.}, 1(1):217–267, 2008.



\bibitem{NSO} N. Naumann, M. Spitzweck, and P. A. {\O}stv{\ae}r.
\newblock Motivic Landweber exactness.
\newblock {\em Documenta Math.} 14:551--593, 2009.

\bibitem{Ramanujan1914}
S.~Ramanujan.
\newblock Modular equations and approximations to $\pi$.
\newblock {\em Quart. J. Math.}, 45:350--372, 1914.


\bibitem{Siegel1980}
C.~L. Siegel.
\newblock {\em Advanced analytic number theory}, volume~9 of {\em Tata
  Institute of Fundamental Research Studies in Mathematics}.
\newblock Tata Institute of Fundamental Research, Bombay, second edition, 1980.


\bibitem{Slater}
L.~J. Slater.
\newblock {\em Generalized Hypergeometric Functions}.
\newblock Cambridge University Press, Cambridge, UK, 1966.

\bibitem{MOpost2}
Z.-W. Sun.
\newblock Conjectural series arising from {R}amanujan's series for $
  \frac1\pi$.
\newblock \url{https://mathoverflow.net/questions/508786}, Mar. 5, 2026.
\newblock Question 508786 on MathOverflow.

\bibitem{SunZhou2025}
Z.-W. Sun and Y.~Zhou.
\newblock Fast converging irrational series for $ {L}(2,(\frac d\cdot))$.
\newblock \url{arXiv:2506.01865v3} [math.NT], 2025.

\bibitem{SunZhou2026H2H3}
Z.-W. Sun and Y.~Zhou.
\newblock Series involving central binomial coefficients and higher-order
  harmonic numbers.
\newblock \url{arXiv:2602.12091v2} [math.NT], 2026.

\bibitem{WZ1990}
H.~S. Wilf and D.~Zeilberger.
\newblock Rational functions certify combinatorial identities.
\newblock {\em J. Amer. Math. Soc.}, 3(1):147--158, 1990.

\bibitem{Zagier2008Mod123}
D.~Zagier.
\newblock Elliptic modular forms and their applications.
\newblock In K.~Ranestad, editor, {\em The 1-2-3 of Modular Forms, Lectures at
  a Summer School in Nordfjordeid, Norway}, pages 1--103. Springer-Verlag,
  Berlin, Germany, 2008.

\bibitem{AGF_PartI}
Y.~Zhou.
\newblock {K}ontsevich--{Z}agier integrals for automorphic {G}reen's functions.
  {I}.
\newblock {\em Ramanujan J.}, 38(2):227--329, 2015.
\newblock \url{arXiv:1312.6352v4} [math.CA].


\bibitem{AGF2}
Y.~Zhou.
\newblock {K}ontsevich--{Z}agier integrals for automorphic {G}reen's functions.
  {II}.
\newblock {\em Ramanujan J.}, 42(3):623--688, 2017.


\bibitem{Zhou2025NotesBHS}
Y.~Zhou.
\newblock Notes on certain binomial harmonic sums of {S}un's type.
\newblock {\em Ramanujan J.}, 69(4):Article 83, 64 pages, 2026.
\newblock \url{arXiv:2503.05599v2} [math.NT].

\bibitem{ZuckerRobertson1984}
I.~J. Zucker and M.~M. Robertson.
\newblock Further aspects of the evaluation of {$\sum
  _{(m.n\not=0,0)}(am^{2}+bnm+cn^{2})^{-s}$}.
\newblock {\em Math. Proc. Cambridge Philos. Soc.}, 95(1):5--13, 1984.




\end{thebibliography}
\end{document}